\documentclass[12pt,reqno,letterpaper]{amsart}
\usepackage[margin=.92in,headheight=15pt]{geometry}
\usepackage[T1]{fontenc}
\usepackage{lmodern,amssymb,mathtools,enumitem}
\usepackage[expansion=false]{microtype}
\usepackage[hidelinks]{hyperref}
\newtheorem{theorem}{Theorem}[section]
\newtheorem{lemma}[theorem]{Lemma}
\newtheorem{proposition}[theorem]{Proposition}
\newtheorem{corollary}[theorem]{Corollary}
\newcommand{\Aut}{\operatorname{Aut}}
\newcommand{\Soc}{\operatorname{Soc}}
\newcommand{\PSL}{\operatorname{PSL}}
\newcommand{\PGL}{\operatorname{PGL}}
\newcommand{\GL}{\operatorname{GL}}

\newcommand{\F}{\mathbb F}
\newcommand{\rank}{\operatorname{rank}}

\allowdisplaybreaks
\hypersetup{pdfauthor={Qian Yang, Yong Yang, and Linfeng Zhong},pdftitle={Intersections of conjugates of five solvable subgroups},pdfsubject={Problem 21.4 of the Kourovka Notebook}}
\title[Five solvable subgroups]{Intersections of conjugates of five solvable subgroups}
\author[Q. Yang]{Qian Yang}
\address{College of Mathematics and Statistics, Yili Normal University, Yining 835000, Xinjiang, China}
\address{Institute of Applied Mathematics, Yili Normal University, Yining 835000, Xinjiang, China}
\email{yangqian886@hotmail.com}
\author[Y. Yang]{Yong Yang}
\address{Department of Mathematics, Texas State University, 601 University Drive, San Marcos, TX 78666, USA}
\email{yang@txstate.edu}
\author[L. Zhong]{Linfeng Zhong}
\address{College of Mathematics and Statistics, Yili Normal University, Yining 835000, China}
\email{zhonglf22@hotmail.com}
\date{December 22, 2026}
\begin{document}
\raggedbottom
\begin{abstract}
We prove the conjecture of Anagnostopoulou-Merkouri and Burness
on intersections of conjugates of five solvable subgroups, stated
as Problem~21.4 in the Kourovka Notebook. Let $G$ be a finite
group with trivial solvable radical and let $H_1,\ldots,H_5$
be solvable subgroups of $G$. Then there exist
$g_1,\ldots,g_5$ in the socle $\Soc(G)$, with $g_1=1$, such that
$\bigcap_{i=1}^5 g_iH_i g_i^{-1}=1$. Moreover, if $G\ne1$,
the diagonal action of $G$ on $\prod_{i=1}^5 G/H_i$ has at
least five regular orbits (orbits with trivial point stabilizers)
with representatives $(g_iH_i)_{i=1}^5$ of this form.
\end{abstract}
\maketitle
\setcounter{tocdepth}{1}
\tableofcontents
\section{Introduction}
Let $G$ be a finite group and $H$ a subgroup of $G$. The core of
$H$ in $G$ is the intersection of all its conjugates, or equivalently
the largest normal subgroup of $G$ contained in $H$. When this
intersection is trivial, $H$ is called core-free. For such a subgroup,
how many conjugates suffice to have trivial intersection? We are
interested in bounds independent of the orders of $G$ and $H$.

For nilpotent subgroups this question has a long history, going
back to work of Passman \cite{pass}. Write $F(G)$ for the Fitting
subgroup of $G$. Zenkov \cite{zen} proved that if $H$ is a nilpotent
subgroup of $G$, then there exist $x,y\in G$ such that
\[
              H\cap xHx^{-1}\cap yHy^{-1}\le F(G).
\]
In particular, three conjugates suffice when $F(G)=1$.
For nonabelian simple groups, Burness and Huang \cite[Corollary~G]{bh} proved
the stronger result that any two nilpotent subgroups have conjugates
with trivial intersection.

For solvable subgroups the corresponding normal subgroup is the
solvable radical $R(G)$, the largest solvable normal subgroup of $G$.
It suffices to consider groups with $R(G)=1$. Indeed, if $H$ is
solvable, then so is $HR(G)/R(G)$, and a trivial intersection in
the quotient gives an intersection contained in $R(G)$ in $G$.
Every solvable subgroup of a group with trivial
solvable radical is core-free.

Suppose then that $R(G)=1$ and that $H$ is a solvable subgroup of
$G$. Babai, Goodman and Pyber asked whether seven conjugates of $H$
always have trivial intersection for a suitable choice of the
conjugating elements. Vdovin asked whether five suffice. These are
parts (a) and (b), respectively, of Problem~17.41 in the Kourovka
Notebook \cite{kn} (see also \cite[Problem~1]{vd}).
The bound proposed by Vdovin is best possible. In the action of
$S_8$ on the partitions of eight letters into two sets of size four,
a point stabilizer is $S_4\wr S_2$, and any four conjugates of this
subgroup have nontrivial intersection \cite[Theorem~2]{prim}.

The connection with permutation groups is immediate. A base for a
permutation group is a set of points whose pointwise stabilizer is
trivial. In the action of $G$ by left multiplication on $G/H$, the
stabilizer of $gH$ is $gHg^{-1}$. Thus the least number of conjugates
of $H$ with trivial intersection is the minimum size of a base for
this action. Seress \cite[Theorem~1.1]{ser} proved that a primitive
solvable permutation group has a base of size at most four.
Burness \cite[Theorem~1]{prim} proved that a primitive permutation group with
a solvable point stabilizer has a base of size at most five.
The latter result settles Vdovin's question when $H$ is a maximal
subgroup of $G$. A maximal solvable subgroup, however, need not
be a maximal subgroup.

For arbitrary transitive actions, Vdovin
\cite[Theorem~1, revised version]{vd}
reduced the problem to almost simple groups, namely groups $L$
with $T\le L\le\Aut(T)$ for a nonabelian simple group $T$ identified
with its inner automorphism group.
His reduction requires information about the number of regular
orbits, that is, orbits with trivial point stabilizers. In the
almost simple case one seeks at least five regular orbits in the
diagonal action of $G$ on $(G/H)^5$. This bound was established
by Baykalov \cite[Theorem~1]{bayalt} for alternating socles, by Burness
\cite[Theorem~1]{bsp} for sporadic socles, and by Baykalov
\cite[Theorem~1.1]{baylin} for socles isomorphic to the projective special linear group $\PSL_n(q)$.

Anagnostopoulou-Merkouri and Burness \cite{amb} considered the
more general situation in which the point stabilizers may vary.
They call a tuple $(H_1,\ldots,H_k)$ of core-free subgroups
\emph{regular} if $G$ has a regular orbit on $\prod_{i=1}^k G/H_i$
under diagonal left multiplication. The regularity number of $G$
is the least $k$ for which every such tuple is regular.
Since the stabilizer of $(g_iH_i)_i$ is
$\bigcap_i g_iH_i g_i^{-1}$, their conjecture for solvable
subgroups \cite[Conjecture~1(iii)]{amb} takes the following form
in the Kourovka Notebook \cite{kn}.

\medskip
\noindent\textbf{Problem 21.4.}
\emph{Suppose that $R(G)=1$ and that $H_1,\ldots,H_5$ are solvable
subgroups of $G$. Are there $g_1,\ldots,g_5\in G$ such that}
\[
             \bigcap_{i=1}^5 g_iH_i g_i^{-1}=1\;?
\]
The subgroups may coincide. If they are all conjugate, the five
coset actions are permutation isomorphic and we recover Vdovin's
question. In general, even if each action admits a base of size
five, we must choose just one point from each of the five actions.
A base in one action alone does not provide such a
choice.

For almost simple groups with sporadic socle,
Anagnostopoulou-Merkouri and Burness \cite[Proposition~4.12]{amb}
proved that every triple of solvable subgroups is regular. For
almost simple groups with socle $A_n$, $5\le n\le11$, they verified
the assertion of Problem~21.4 by computation. In this range the
only nonregular quadruple of solvable subgroups, up to conjugacy
in each coordinate, consists of four copies of $S_4\wr S_2$ in
$S_8$ \cite[discussion preceding Conjecture~2]{amb}.

Our main result strengthens the conjecture by allowing the
conjugating elements to be chosen in the socle $\Soc(G)$, the subgroup
generated by the minimal normal subgroups of $G$.

\begin{theorem}\label{main}
Let $G$ be a finite group with $R(G)=1$ and let $H_1,\ldots,H_5$
be solvable subgroups of $G$. There are $g_1,\ldots,g_5\in\Soc(G)$
with $g_1=1$
such that $\bigcap_{i=1}^5g_iH_ig_i^{-1}=1$.
If $G\ne1$, at least five regular $G$-orbits on $\prod_iG/H_i$
have representatives of this form.
\end{theorem}

Taking $H_1=\cdots=H_5$ in Theorem~\ref{main} answers both parts
of Problem~17.41. The normalization $g_1=1$ is immediate by common
left multiplication. The assertion about the socle means that,
even when $G$ induces outer automorphisms on its simple factors,
we may choose all the conjugating elements in their direct product.

The number five occurs twice in Theorem~\ref{main}. The example
in $S_8$ explains why we need five subgroups. To understand the
number of regular orbits, suppose that $G$ permutes isomorphic
simple factors of its socle. Choosing a regular tuple on each
factor rules out a nontrivial stabilizer acting separately on the
factors. A permutation of the factors may still preserve the
resulting tuple. We distinguish the factors by assigning to them
tuples from different regular orbits. Five such orbits suffice, since every solvable permutation group
admits a coloring with five colors for which only the identity
preserves every color class.

The same group $S_4\wr S_2$ explains why five colors are necessary
in general. In its natural action on two blocks of four letters,
a coloring preserved only by the identity must use four different
colors on each block. If only four colors are available, an
interchange of the blocks preserves the coloring after a suitable
permutation within each block. This observation gives the converse
in the following reduction. We allow the number of subgroups to
vary, so that the role of the five regular orbits is independent
of that number.

Let $h$ be a positive integer. For a nonabelian simple group $T$,
consider the following condition.
\begin{quote}
$(*)_h$ For every $T\le L\le\Aut(T)$ and every choice of solvable
subgroups $B_1,\ldots,B_h\le L$ with $TB_i=L$ for all $i$, the action of $L$ on
$\prod_{i=1}^h L/B_i$ has at least five regular orbits.
\end{quote}
Write $(*)$ for $(*)_5$. The restriction $TB_i=L$ makes it possible to choose all coset
representatives in $T$.

\begin{theorem}\label{reduction}
Let $h$ be a positive integer and let $\mathcal S$ be any collection
of nonabelian simple groups. The following statements are equivalent.
\begin{enumerate}[label=\textup{(\roman*)}]
\item Any $h$ solvable subgroups $H_1,\ldots,H_h$ have conjugates with trivial intersection in every group $G$ with
$R(G)=1$ whose socle is a direct product of members of $\mathcal S$.
\item Every member of $\mathcal S$ satisfies $(*)_h$.
\end{enumerate}
If these conditions hold and $G\ne1$, there are at least five regular
$G$-orbits on $\prod_i G/H_i$ with representatives $(g_iH_i)_i$ for
which all $g_i$ belong to $\Soc(G)$.
\end{theorem}

We prove Theorem~\ref{reduction} in Section~\ref{soclered}.
To establish $(*)$, we use two methods. When four subgroups have
conjugates with trivial intersection, varying the fifth coset gives
distinct regular orbits. Otherwise we bound the proportion of tuples
fixed by some element of prime order. For the classical groups the
main estimates concern conjugacy class sizes and intersections of
these classes with solvable subgroups, studied through their action
on the natural module. The computational supplement contains the
programs cited in the proofs, their outputs and instructions for
reproducing the calculations.

We write $\F_q$ for the field of order $q$, where $q$ is a prime
power, and use the standard notation for the finite classical
groups.

\begin{proof}[Proof of Theorem~\ref{main}]
Suppose that some nonabelian simple group fails $(*)$, and choose
such a group $T$ of least order. Every nonabelian simple section
of a proper subgroup of $T$ then satisfies $(*)$.

Proposition~\ref{families} excludes the alternating and sporadic
groups and all classical groups except $\mathrm P\Omega_8^\pm(3)$.
Proposition~\ref{finalternary} establishes $(*)$ for the two
remaining classical groups by choosing four conjugates with common
stabilizer of order at most three and then choosing the fifth.

For the exceptional groups outside Proposition~\ref{families}
apply Propositions~\ref{leastexc} and~\ref{ranktwo}. The choice of $T$ gives the required
hypothesis on smaller sections. This exhausts the classification
of finite simple groups.

Thus Theorem~\ref{reduction} gives five regular orbits if $G\ne1$.
Replacing $(g_iH_i)_i$ by $(g_1^{-1}g_iH_i)_i$ preserves its orbit
and gives the desired normalization.
The case $G=1$ is immediate.
\end{proof}

\section{From the socle to almost simple groups}\label{soclered}
A coloring of a permutation domain is distinguishing if the only
group element preserving every color class is the identity. Two
colorings are equivalent if some group element carries one to the
other, preserving the color labels. Every solvable permutation
group on a nonempty finite set has at least five inequivalent
distinguishing colorings with five colors
(cf.\ \cite[Lemma~7]{vd}).

We prove this by induction on the degree. For an intransitive group,
choose five inequivalent distinguishing colorings on one orbit
and a distinguishing coloring on each other orbit, using the
induced groups. The resulting five colorings are distinguishing
and inequivalent. Suppose instead that the group is transitive and
imprimitive. Identify the blocks using elements of the group. By
induction choose five inequivalent distinguishing colorings for the
group induced on a block by its stabilizer, and five inequivalent
distinguishing colorings of the block system for the induced
permutation group. Assign to each block the coloring corresponding
to its color in the block system. Any element carrying one resulting
coloring to another must preserve the equivalence classes of the
colorings assigned to the blocks. Thus it induces a map between the
corresponding colorings of the block system. In particular, an
element preserving the resulting coloring fixes every block
setwise, and hence fixes each block pointwise. The five resulting
colorings are also inequivalent.

For a primitive group of degree greater than one, a minimal
normal subgroup is elementary abelian, transitive and regular.
Thus the group acts by affine maps. For a basis $v_1,\ldots,v_d$
give separate colors to zero, $v_1$, the other basis vectors,
the sums $v_i+v_{i+1}$ and the remaining points. A stabilizer is
linear and preserves the path on the basis with first vertex
fixed. Thus it is trivial. The five color sizes are not all equal,
since all five classes have the same positive size only if
the degree is five, as the class containing zero has size one.
But then $d=1$, so the class of the other basis vectors is empty.
Cyclically shifting the five color labels gives five distinct
vectors of color class sizes.
Degree one is immediate.

\begin{proof}[Proof of Theorem~\ref{reduction}]
Assume (i) and take $T,L,B_i$ as in $(*)_h$.
As seen in the introduction, $D=S_4\wr S_2$ on eight letters
requires five colors. Let $G=L\wr D$ and
$H_i=B_i\wr D$. The normal subgroup $T^8$ is minimal normal in $G$
and has trivial centralizer. Thus $\Soc(G)=T^8$ and $R(G)=1$.
In the product action on $(L/B_i)^8$ the stabilizer of the constant
point is $H_i$. A point of $\prod_iG/H_i$ with trivial stabilizer
can therefore be written as an array with $h$ rows and eight columns.
Each column belongs to $\prod_iL/B_i$ and has trivial $L$-stabilizer,
since the eight copies of $L$ act independently. Coloring the columns
by their $L$-orbits must distinguish $D$, since any permutation preserving the colors can be
corrected in each column by an element of $L$. This proves (ii).

Conversely, suppose (ii) holds. Let $R(G)=1$ and $G\ne1$ with
$N=\Soc(G)=\prod_{j\in J}T_j$, where the $T_j$ belong to $\mathcal S$.
Let $H_1,\ldots,H_h$ be solvable subgroups of $G$.
Since $R(G)=1$, the $T_j$ are nonabelian simple and $C_G(N)=1$.
Let
\[
            K=\bigcap_i NH_i,\qquad S_i=K\cap H_i.
\]
Then $K=NS_i$ for every $i$. It suffices to find five regular
$K$-orbits on $\prod_i K/S_i$. Indeed $n_iS_i\mapsto n_iH_i$
embeds each factor. A transporter between two tuples is an element
of the group carrying the first tuple to the second. Every
transporter between image tuples belongs to $\bigcap_i n'_iH_i n_i^{-1}\subseteq K$ for
$n_i,n'_i\in N$.

The group $P$ induced by $K$ on $J$ is solvable since each $S_i$
induces $P$. On each orbit choose $o$ and $k_j\in K$ taking $o$
to $j$ for each index $j$ in that orbit. Write $T=T_o$ and let
$L,B_i$ be induced on $T$ by $N_K(T),N_{S_i}(T)$, respectively.
Since $N$ fixes every index, $L=TB_i$.

Map each coset $xS_i$ to a row of an array. In column $j$
choose $y\in xS_i$ taking $o$ to $j$ and take the corresponding
coordinate to be $aB_i$, where $a$ is the automorphism of $T$
induced by $k_j^{-1}y$. This is well defined since the
choices differ on the right by elements of $N_{S_i}(T)$.
If $g\in K$ takes $j$ to $\ell$, using $gy$ for $gxS_i$ shows
that $g$ carries the whole column by the element of $L$ induced
by $k_\ell^{-1}gk_j$. The map onto arrays is surjective, since in each row
$T_j$ acts transitively on $L/B_i$ in column $j$ and trivially
elsewhere.

On each orbit of $P$ represent the five colors by points in
distinct regular $L$-orbits on $\prod_i L/B_i$. A transporter
must carry one coloring to the other. For a distinguishing
coloring a stabilizer thus fixes every index and, by column
regularity, centralizes every $T_j$. Hence it is trivial.
Five inequivalent distinguishing colorings give the assertion.
\end{proof}

\subsection*{Lifting through a solvable radical}
For nonalternating $T$, any cyclic subgroup of $L$ has trivial
intersection with a suitable conjugate of any $B_i$. Indeed a
maximal overgroup of $B_i$ is core-free since $TB_i=L$. In the
resulting primitive action a generator has a regular cycle by
\cite[Theorem~1.1]{gs}, since the exceptional actions have socle
a product of alternating groups.

\begin{proposition}\label{minimal}
Take $T,L,B_i$ as in $(*)$. After independent conjugation and
reordering choose $B_i\le M_i<L$ for $1\le i\le k\le4$.
Write $K=\bigcap_{i=1}^k M_i$, $R=R(K)$ and use bars modulo $R$.
Suppose every simple factor of $\Soc(\overline K)$ satisfies $(*)$.

If $K$ is nonsolvable, choose $X\le K$ with
$\Soc(\overline K)\le\overline X$. Five regular orbits follow if
\begin{equation}\label{spfour-rad}
 R\cap\bigcap_{i>k} x_i B_i x_i^{-1}=1
 \quad\text{for all }x_i\in X.
\end{equation}
In particular, if five regular orbits do not exist, $R$ meets
every conjugate of $B_{k+1}$ nontrivially, provided $K$ is
nonsolvable, $k\le3$ or $\prod_{i\le k}[M_i:B_i]\ge5$.
In these cases $R$ is noncyclic for nonalternating $T$.
\end{proposition}
\begin{proof}
Suppose first that $K$ is nonsolvable and write $D_i=K\cap B_i$. By
Theorem~\ref{reduction} there are five distinct regular orbits
on $\prod_i\overline K/\overline D_i$. Lift representatives to
$(x_iB_i)_i$ with $x_i\in X$, using the socle representatives
in that theorem. A transporter to $(y_iB_i)_i$
lies in $y_iB_ix_i^{-1}\subseteq M_i$
for each $i\le k$, hence belongs to $K$ and descends to a
transporter modulo $R$. Thus the lifts are inequivalent,
and their stabilizers lie in $R$, proving the first assertion.

If $R\cap B_{k+1}=1$, normality of $R$ in $K$ gives
\eqref{spfour-rad}. If $K$ is nonsolvable, the first assertion
therefore applies. If $K=R$, the first $k+1$ subgroups already have
trivial intersection. For $k\le3$, varying one of the remaining
cosets gives at least five regular orbits, since $[L:B_i]\ge5$
by nonsolvability and core-freeness. When $k=4$, vary the first
four cosets inside $M_i/B_i$ and keep $B_5$ fixed. Every
transporter lies in $K\cap B_5=1$, so there are at least
$\prod_{i\le4}[M_i:B_i]$ regular orbits.
The assertion on cyclic radicals follows from the regular cycle argument.
\end{proof}

The hypothesis on simple factors holds for a least-order failure
of $(*)$, since $L/T$ is solvable and $K\cap T<T$.
Indeed, none of the proper overgroups $M_i$ can contain $T$,
as $TB_i=L$.

When $X$ centralizes $R$, it suffices to check \eqref{spfour-rad}
with all $x_i=1$.

\begin{corollary}\label{perfectlift}
Use the notation of Proposition~\ref{minimal}. Suppose $S\unlhd K$
is perfect, $K/S$ is solvable and $S/Z(S)$ is a nonempty direct
product of nonabelian simple groups satisfying $(*)$. Then five
regular orbits follow if
\begin{equation}\label{central-lift}
                    R\cap\bigcap_{i>k} B_i=1.
\end{equation}
For nonalternating $T$ it suffices that $R$ have a subnormal
series with at most $5-k$ cyclic factors.
\end{corollary}
\begin{proof}
Since $R\cap S=Z(S)$, the products of the simple factors of
$\overline S$ over the $\overline K$-orbits are minimal normal
in $\overline K$. They exhaust the socle since $K/S$ is solvable.
Also $[R,S]\le Z(S)$, so $[R,S]=1$ by perfectness. Take $X=S$
in Proposition~\ref{minimal}.

For the last assertion, choose conjugates of the remaining subgroups
in succession along the subnormal series of $R$, starting at the
identity. If their common intersection meets one term trivially,
its intersection with the next term embeds in the cyclic factor.
A further conjugate intersects this cyclic subgroup trivially
by the regular cycle argument.
\end{proof}

\section{Counting regular orbits}\label{count}
If four of the subgroups in $(*)$ have conjugates with trivial
intersection in $L$, fix a corresponding point in the four factors
and vary the fifth coset. Any element taking one of these tuples
to another fixes the four prescribed cosets and is therefore the
identity. This gives at least five regular orbits, since every
solvable subgroup of $L$ has index at least five.
Indeed, the corresponding coset action is faithful and $S_4$ is solvable.

We now bound the probability that a tuple has nontrivial stabilizer.
Write $A=\Aut(T)$ and let $\mathcal C$ be the set of $T$-conjugacy
classes of elements of prime order in $A$. For $H\le A$ and a positive
integer $h$ define
\[
        M_{T,h}(H)=\sum_{C\in\mathcal C}\frac{|C\cap H|^h}{|C|^{h-1}},
        \qquad M_T(H)=M_{T,5}(H).
\]
Let $H_1,\ldots,H_5\le A$ and choose $t_1,\ldots,t_5$ independently
and uniformly from $T$. The probability that
$\bigcap_i t_iH_i t_i^{-1}\ne1$ is at most
\begin{equation}\label{holder}
 \sum_{C\in\mathcal C}\frac{\prod_i |C\cap H_i|}{|C|^4}
 \le \prod_i M_T(H_i)^{1/5}.
\end{equation}
Indeed, if $x\in C$, every element of $C$ has exactly
$|C_T(x)|$ preimages under the map $t\mapsto t^{-1}xt$ on $T$.
Hence the probability that $x\in t_iH_it_i^{-1}$
is $|C\cap H_i|/|C|$. Independence gives the product of these
probabilities. Every nontrivial intersection contains an element
of prime order. Summing first over each class and then applying
H\"older's inequality gives \eqref{holder}. Write $p_C$ for the
order of an element of $C$ and define
\[
 W_{T,h}(H)=\sum_{C\in\mathcal C}
 \frac{|C\cap H|^h}{(p_C-1)|C|^{h-1}}.
\]
For $h$ subgroups the same argument gives the bound
$\prod_{i=1}^h W_{T,h}(H_i)^{1/h}$. Indeed, weighting
each summand by $1/(p_C-1)$ before applying H\"older counts
each subgroup of prime order once, even if its generators
belong to different classes. If $H_i=B_i$ as in $(*)$ and the
probability of nontrivial stabilizer is at most $\epsilon$, the
number of regular orbits is at least
\begin{equation}\label{number}
            (1-\epsilon)\frac{\prod_i[L:B_i]}{|L|}
\end{equation}
since $T$ is transitive on each coset space and each regular
orbit has size $|L|$. Both \eqref{holder} and \eqref{number}
apply with $h$ factors and the corresponding exponents.

In particular, along any family in which $|T|\to\infty$, it suffices
to have $M_T(H)=o(1)$ uniformly for solvable $H\le A$ and
$\prod_i[L:B_i]/|L|\to\infty$. These estimates apply separately
to each subgroup, so that no common system of invariant subspaces
is required.

\section{Alternating socles}\label{sec:alt}
We first prove a four-subgroup bound. In particular, the conjugating
permutations may all be chosen even.

\begin{proposition}\label{prop:alt-four}
Let $n\ge12$ and let $H_1,\ldots,H_4$ be solvable subgroups of $S_n$.
For independent uniform $g_i\in A_n$, the probability that
$\bigcap_{i=1}^4 g_i H_i g_i^{-1}=1$ is greater than $1/2$.
\end{proposition}

\begin{proof}
For a prime $r$ and $1\le j\le n/r$, let $u_{r,j}(H)$ count the elements
of $H$ that are products of exactly $j$ disjoint $r$-cycles and fix all
remaining letters. The corresponding $S_n$-class has size
\[
 c_{n,r,j}=\frac{n!}{(n-rj)!r^j j!}.
\]
The cyclic subgroups generated by these elements form a single
$A_n$-orbit. Indeed, their normalizer in $S_n$ contains an odd permutation.
For $r=2$ one can use a single transposition from the cycle decomposition.
For odd $r$ one can interchange two cycles, interchange two fixed letters,
or, in the remaining case, multiply the labels of the unique cycle in
$\mathbb F_r$ by a generator of $\mathbb F_r^\times$.
A nontrivial intersection contains a subgroup of prime order. Hence the
probability of failure is at most
\begin{equation}\label{eq:alt-sum}
 \sum_{r,j}\frac{\prod_{i=1}^4 u_{r,j}(H_i)}{(r-1)c_{n,r,j}^3}.
\end{equation}

We use two elementary facts about solvable permutation groups. A primitive
solvable group of degree $b>1$ has a regular elementary abelian minimal
normal subgroup, so $b=p^a$ for some prime $p$ and the group embeds in
$\mathrm{AGL}_a(p)$. A nonidentity element has either no fixed points
or $p^i$ fixed points for some $0\le i<a$. Also, every solvable
$H\le S_n$ has order at most $3^{n-1}$. To see this for a primitive
group, use
\[
 |\mathrm{AGL}_a(p)|=b\prod_{i=0}^{a-1}(b-p^i)
 \le b^{1+\log_2 b}\le 3^{b-1}\qquad (b\ge16),
\]
where the last inequality follows by differentiation. The smaller prime
powers follow directly from the order formula. For an intransitive group,
take the product of the induced groups on its orbits. A transitive
imprimitive group embeds in $B\wr D$, where $B$ is the primitive group
induced by a block stabilizer on a minimal nontrivial block of size $b$
and $D$ is the group induced on the $d=n/b$ blocks.
The order bound follows by induction since $(3^{b-1})^d3^{d-1}=3^{n-1}$.

\smallskip
\noindent\emph{Degrees $12\le n<256$.}
For each prime $r$, we bound the coefficients of
$1+\sum_{j\ge1}u_{r,j}(H)z^j$ by a polynomial $U_n(z)$, suppressing $r$
from the notation. The following recursion involves only integers.
For primitive groups use a polynomial $P_b$ with constant coefficient
one. If $b$ is not a prime power, take $P_b=1$. Otherwise, for $b=p^a$,
bound its coefficient of $z^j$, $1\le j\le b/r$, by
\[
 [z^j]P_b=\min\{c_{b,r,j},3^{b-1}-1,|\mathrm{AGL}_a(p)|-1\}
\]
when $b-rj$ is of the form $p^i$ with $0\le i<a$, or when $b=rj$
and $r=p$. All other positive-degree coefficients are zero. Indeed, an
element of order $r$ without fixed points requires $r\mid b$.

For involutions in degrees $8$ and $16$ use the sharper bounds
\[
 P_8=1+42z^2+49z^4,\qquad
 P_{16}=1+210z^4+840z^6+645z^8.
\]
An affine map $x\mapsto (I+N)x+v$ in characteristic two has square
one precisely when $N^2=0$ and $v\in\ker N$. For rank $k$, choose
$\operatorname{im}N\subseteq\ker N$ of dimensions $k,a-k$, then an
isomorphism from the quotient by the kernel onto the image.
For $a=3$ this gives $21$ maps $N$ of rank one. For $a=4$ it gives
$105$ of rank one and $210$ of rank two. Exactly $2^k$ of the
$2^{a-k}$ translations give fixed points, in which case their number
is $2^{a-k}$. Including the nonidentity translations with $N=0$ gives
the displayed polynomials.

Let $V_1=U_1=1$. For transitive groups take $V_n$ to be the
coefficientwise maximum of $P_n$ and the polynomials
\[
 \sum_{j=0}^{\lfloor d/r\rfloor}
 ([z^j]U_d)\,\min\{b!,3^{b-1}\}^{(r-1)j} z^{bj} P_b(z)^{d-rj}
\]
for $n=bd$ with $b,d\ge2$ and $b$ a prime power.
Take $U_n$ to be the coefficientwise maximum of $V_n$
and $U_iU_{n-i}$ for $1\le i\le n/2$, by separating one orbit.
Indeed, on a cycle of $r$ blocks the product of the $r$ maps in $B$
must be the identity, leaving $r-1$ free choices. This cycle contributes
$b$ cycles of length $r$ on the letters. The remaining blocks are
fixed setwise. These observations and the orbit decomposition justify
the recursion. By H\"older it suffices to bound the sum
\[
 \sum_{r,j}\frac{u_{r,j}(H)^4}{(r-1)c_{n,r,j}^3}
\]
for one subgroup $H$. Substitution of the coefficients of
$U_n$ gives less than $0.332$ for $13\le n<256$.
At $n=12$ retain the orbit lengths $b_1,\ldots,b_s$ of $H$
and use the coefficients of $\prod_i V_{b_i}$ instead.
Over the partitions of $12$ the largest bound is less than
$0.481$ and occurs at $4+8$.
The accompanying file \texttt{large.py} verifies this and
the finite sum below using rational arithmetic.

\smallskip
\noindent\emph{Degrees $n\ge256$.}
Write $s(h)$ for the number of letters moved by $h$ and set
$F_H(x)=\sum_{h\in H}x^{s(h)}$. We claim that
\begin{equation}\label{eq:alt-generating}
 F_H(x)\le \exp(3nx^2)\qquad (0<x\le1/10).
\end{equation}
For a primitive group $B$ of degree $b=p^a$, even
$F_B(x)\le1+2bx^2$ holds. For $b\le4$ this follows by counting in $S_b$.
For $b\ge5$ use
\[
 F_B(x)-1\le (|B|-1)x^{b-b/p}.
\]
For $b\ge16$ we have $3^{b-1}10^{2-b/2}\le2b$, since this holds at
$16$ and $3/\sqrt{10}<1$. For the remaining prime powers
$5,7,8,9,11,13$ the affine order formula gives the assertion directly.
The bound \eqref{eq:alt-generating} is multiplicative on disjoint orbits.
In the imprimitive case, with $B,D,b,d$ as above, the contribution of a
moved block is $|B|x^b$. Thus, by induction,
\[
 F_H(x)\le F_B(x)^d F_D(|B|x^b)
 \le \exp\bigl(2nx^2+3dx^2(3x)^{2b-2}\bigr)\le \exp(3nx^2).
\]
This proves \eqref{eq:alt-generating}.

Let $m=rj$, $N=256$ and $w_m=\min\{1/100,m/(6N)\}$.
The transpositions of $H$ generate a product of symmetric
groups on the connected components of their graph. Each
component has size at most four by solvability, so there are
at most $3n/2$ transpositions. They contribute at most
$(3n/2)^4/\binom n2^3<0.001$. For $3\le m<128$ take $x^2=Nw_m/n$ in \eqref{eq:alt-generating}.
Since $c_{n,r,j}/c_{N,r,j}\ge(n/N)^m$, the contribution to
\eqref{eq:alt-sum} from these supports is at most
\[
 \sum_{3\le rj=m<128}
 \frac{(11/4)^{\lceil 12Nw_m\rceil}}
 {(r-1)w_m^{2m}c_{N,r,j}^3}<0.034.
\]
Here $e<11/4$ and the sum ranges over all primes $r$ and positive $j$
with $3\le m=rj<128$.

For $m\ge128$, write $y=n/m$. Integrating $\log t$ gives
\[
 \frac{n!}{(n-m)!}\ge (m/e)^m
 \exp\bigl(m(y\log y-(y-1)\log(y-1))\bigr).
\]
For $1\le y\le2$, concavity bounds the exponential below by
$4^{n-m}$, with $0\log0=0$. For $y\ge2$, comparison with $n=2m$
gives the lower bound $(m/e)^m4^m(y/2)^m$ for the factorial ratio.
Also $r^jj!\le ej(m/e)^j\le em(m/e)^{m/2}$ by the upper integral
estimate for $\log(j!)$. For $y\le2$ use $u_{r,j}(H)\le 3^n$.
For $y\ge2$, taking $x^2=2/(100y)$ in \eqref{eq:alt-generating} gives
$u_{r,j}(H)\le (10e^{0.06}\sqrt{y/2})^m$. In either case
\[
 \frac{u_{r,j}(H)^4}{c_{n,r,j}^3}
 \le (3m)^3\left(\frac{1000}{m^{3/2}}\right)^m.
\]
Indeed, the constants in the two ranges are at most
$3^8e^{3/2}/4^3$ and $10^4e^{1.74}/4^3$, respectively.
There are at most $m$ possible primes for each $m$, so the remaining
contribution is at most
$27\sum_{m\ge128}m^4(7/10)^m<1/1000$ by comparison with a geometric
series. Thus \eqref{eq:alt-sum} is less than $1/2$ in every degree.
\end{proof}

\begin{corollary}\label{prop:alt-five}
Every alternating simple group satisfies \textup{$(*)$}.
\end{corollary}
\begin{proof}
Let $T=A_n$, $n\ge5$, and take $L,B_i$ as in $(*)$.
If any four of the $B_i$ have conjugates in $L$ with trivial
intersection, the observation at the start of Section~\ref{count}
applies. This proves the assertion for $n\ge12$ by Proposition~\ref{prop:alt-four}.
For $5\le n\le11$ the computation in
\cite[immediately before Conjecture~2]{amb} gives the same conclusion
unless $L=S_8$ and every $B_i$ is conjugate to $S_4\wr S_2$.
For an independent check using solvable overgroups see
\texttt{cover.py} and \texttt{six.py}.

In the exceptional case take the four unordered bipartitions
with parts $3568,4578,4678,5678$, respectively. Only letters
$1,2$ have the same membership pattern. Thus every stabilizer
element preserves $\{1,2\}$, hence fixes the part containing
this pair in each partition. It follows that the stabilizer is
$\langle(1\,2)\rangle$. The $\binom63=20$ fifth partitions
separating $1,2$ give ten distinct regular orbits.
\end{proof}

\section{The projective line and some exceptional groups}
For $H\le\operatorname{Aut}(T)$
with $T\nleq H$, write
$\rho_H(x)=|x^T\cap H|/|x^T|$. This is the probability that a
uniform $T$-conjugate of $H$ contains $x$. It is zero outside $TH$.
For $x\in TH$ it is the fixed point ratio of $x$ on $TH/H$, since
$T$ is transitive on this set. The action is faithful. When applying
bounds for primitive actions, we may enlarge $H$ to a maximal
subgroup of $TH$ containing $H$, which still does not contain $T$.

It is often useful to fix the first coset and choose the remaining
cosets independently. For each subgroup of prime order in the
first point stabilizer, the probability that it fixes the tuple
is the product of the fixed point ratios of a generator on the
remaining coset spaces.

\begin{proposition}\label{psl2}
Every nonabelian simple group $T=\PSL_2(q)$ satisfies \textup{$(*)$}.
\end{proposition}
\begin{proof}
The cases $q=4,5,9$ are alternating groups. Let $q=p^f\ge7$,
$q\ne9$, and write $A=\mathrm{P}\Gamma\mathrm L_2(q)$,
$Y=\PGL_2(q)$. Thus $A=\Aut(T)$ by \cite[Appendix~A]{gz}.
If all five subgroups fix rational points, prescribe
$\infty,0,1,a$ for the first four, where $\F_p(a)=\F_q$.
Their common stabilizer is trivial, so varying the fifth coset
gives the required regular orbits.

For any solvable $H\le A$ with $J=H\cap Y\ne1$ take a minimal
nontrivial normal subgroup $E$ of $H$ in $J$. It is elementary
abelian. If $E$ is a $p$-group its unique fixed point
is fixed by $H$. In the other case $E$ preserves the eigenline pair of any of its nonidentity elements.
The pointwise stabilizer in $Y$ is cyclic, of order $q\pm1$,
and interchanging the lines induces inversion. Thus in this case $H$ preserves
a pair unless $q$ is odd and $E$ is a four-group.

For a point or pair stabilizer, $\rho_H(x)$ is bounded by the
fixed point ratio on these objects. Indeed $T$ is transitive
on each kind of pair since the split and nonsplit tori in $Y$
have all determinant classes. For $1\ne x\in Y$ the bound is
$2/(q+1)$. At most one pair is fixed pointwise and at most
$(q+1)/2$ are interchanged internally, out of $q(q\pm1)/2$.
For conjugate pairs use the equation $x(z)=z^q$ of degree at
most $q+1$.

For each prime $r\mid f$ take just the generator with field
part $z\mapsto z^u$, $u=q^{1/r}$, of each order-$r$ subgroup
outside $Y$. By descent it is $Y$-conjugate to this field map
\cite[Appendix~A]{gz}. The point ratio $(u+1)/(q+1)$ bounds
both pair ratios. For odd $r$ the fixed pairs have entries
in $\F_{u^2}$ and number $u(u\pm1)/2$. For $r=2$ the counts
are $q$ and zero, since squaring the map exchanges the entries
of each nonrational pair.

For a four-group $E$ we have $C_Y(E)=E$ by the torus
description, so $J/E\le S_3$. There are at most nine involutions
in $J$, three in $E$ and at most two above each transposition
since two lifts differ by a fixed element of $E$. At most eight
elements have order three. Every nonidentity $T$-class in $Y$
has size at least $q(q-1)/2$, since semisimple
centralizers contain a torus with all determinant classes and the
unipotent centralizer in $Y$ has order $q$. Thus the linear ratio
is at most $18/(q(q-1))$. In a chosen field coset at most
$4\cdot4=16$ elements have order $r$, by their action on $E$.
Their $T$-classes have size at least
$|Y|/(2|\PGL_2(u)|)>q^{3/2}/2$. Hence for this case the field
ratio is at most $32/q^{3/2}$, with $q\ge25$ when $f>1$.
The bounds for points also suffice if $J=1$, by the same
field class size bound.

Fix a first entry without a fixed point. Its linear part has
order at most $b=2(q+1)$ except at $q=7$ where we allow $24$.
At $q=7$ the failure probability is at most $24(3/7)^4$,
and at $q=8$ it is at most $18((2/9)^4+(1/3)^4)$.
For $q\ge11$ the linear ratio is at most $2/(q+1)$ and
the field ratio at most $4/(3\sqrt q)$. Each chosen coset
contains at most $b$ elements of the first subgroup. Thus
for $q\ge16$ the bound is
\[
 2(q+1)\left((2/(q+1))^4+
    \tfrac12(\log_2 q)(4/3)^4/q^2\right)<0.85,
\]
by monotonicity and the value at sixteen, since $f$ has at most
$f/2$ distinct prime divisors. For $11,13$ only the first term
occurs. All indices are at least $q$ by the same subgroup orders,
and at least nine at $q=8$. Thus \eqref{number} exceeds
$0.15q^2/f>5$ except at $q=8$, where
$0.15\cdot9^5/(3\cdot504)>5$.
\end{proof}

\subsection*{Suzuki and Ree groups}
We show that the regularity number is three for the Suzuki
and small Ree groups and at most four for the large Ree groups.
These bounds improve the upper bound of six in
\cite[Theorem~7.1 and Propositions~10.1--10.3]{am26}.

\begin{proposition}\label{prop:sz}
Let $T={}^2B_2(2^f)$ or $ {}^2G_2(3^f)$, where $f\ge3$ is odd.
If $H_1,H_2,H_3\le\operatorname{Aut}(T)$ and none contains $T$, then
there exist $t_1,t_2,t_3\in T$ such that
$\bigcap_{i=1}^3 t_iH_it_i^{-1}=1$. In particular, every almost
simple group with socle $T$ has regularity number three.
\end{proposition}

\begin{proof}
Write $q=p^f$, where $p$ is the defining characteristic. Consider
the natural doubly transitive action of $T$ of degree $q^p+1$,
which extends to $\operatorname{Aut}(T)$. If each $H_i$ fixes a point,
the result follows from \cite[Lemma~5.10]{prim}, since the full
automorphism group has a base of size three and $T$ is transitive.

We may therefore assume that $H_1$ fixes no point. Let $J=H_1\cap T$.
If $J$ lies in a point stabilizer, then $|J|$ divides $q-1$.
Indeed, a two-point stabilizer in $T$ has order $q-1$, so if
$p\mid |J|$, the unique point fixed by $J$ is also fixed by $H_1$.
The maximal subgroup lists in the proofs of
\cite[Lemmas~6.2 and~6.3]{lls} now give
\[
 |J|\le
 \begin{cases}
 \max\{4(q+\sqrt{2q}+1),q^{5/3}\}&\text{if }p=2,\\
 q^3&\text{if }p=3.
 \end{cases}
\]
Here the subfield groups have order less than $q^{5/3}$ and
$q^{7/3}$, respectively, since $f$ is odd. The other possibilities
are torus normalizers and, for $p=3$, an involution centralizer
of order $q(q^2-1)$.

Fix $t_1=1$ and choose $t_2,t_3$ independently and uniformly in $T$.
By \cite[Theorem~1]{lls}, for $x\ne1$ and $i=2,3$ we have
\[
 \rho_{H_i}(x)\le c,\qquad
 c=\begin{cases}
 (q^{2/3}+1)/(q^2+1)&\text{if }p=2,\\
 1/(q^2-q+1)&\text{if }p=3.
 \end{cases}
\]
Summing over $1\ne x\in H_1$, the probability of a nontrivial
intersection is at most $|H_1|c^2\le f|J|c^2$.
For $q=8$ this is at most $156/169$. For $p=2$ and $q\ge32$
it is at most $25f/(16q)$, since $|J|\le q^{5/3}$ and
$c\le 5/(4q^{4/3})$. For $p=3$ it is at most
$(27/26)^2 f/q$. These bounds are less than one.
Finally, the two-point stabilizer in $T$ is nontrivial, so two
subgroups do not suffice.
\end{proof}

\begin{proposition}\label{prop:ree}
Let $T={}^2F_4(2^f)'$, where $f\ge1$ is odd. If
$H_1,\ldots,H_4\le\operatorname{Aut}(T)$ and none contains $T$, then
$\bigcap_{i=1}^4 t_iH_it_i^{-1}=1$ for some $t_1,\ldots,t_4\in T$.
\end{proposition}

\begin{proof}
Let $q=2^f$ and $J_i=H_i\cap T$. For $x\ne1$ we have
$\rho_{H_i}(x)\le q^{-4}$ by \cite[Theorem~1]{lls}.
Suppose first that $q\ge8$. By \cite[Theorem~4.5]{wilbook}
every nonparabolic maximal subgroup of $T$ has order below
$2q^{10}$. Indeed the subfield groups have order less than
$q^{26/3}$, the torus normalizers have order below $384q^2$,
and the largest remaining possibilities are
$\operatorname{Sz}(q)\wr S_2$ and $\operatorname{Sp}_4(q).2$.
If $J_1$ lies in such a subgroup, fix the first entry.
The probability that the other three conjugates meet $H_1$
nontrivially in common is at most $2fq^{10}q^{-12}<1$.

Otherwise, after allowing reordering, all $J_i$ lie in
parabolics. Two lie in maximal parabolics of the same type.
Make these opposite by $T$-conjugation, since the relative
Weyl group is dihedral of order $16$. Their common Levi has
order $(q-1)|\operatorname{Sz}(q)|$ or $|\GL_2(q)|$.
The two corresponding conjugates of $H_i$ therefore intersect
in a group of order below $fq^6$. With two entries left the
failure probability is below $fq^6q^{-8}<1$.

At two there are $1755+11700$ involutions in $\Aut(T)$
by \cite[proof of Lemma~6.2]{lls}. Odd prime order subgroups
of $H_1$ lie in $J_1$ and number at most $3072$. Indeed only
three maximal subgroup orders exceed $6144$ by \cite[p.~74]{atlas}.
At $10240$ only the odd prime five occurs. At $11232$ odd order
elements lie in $\PSL_3(3)$ of order $5616$. In $\PSL_2(25)$
each subgroup of order three determines a pair of fixed points
with cyclic pointwise stabilizer, giving at most $26\cdot25/2$
such subgroups and at most $7800/4$ more for larger primes.
Summing over involutions and conditioning on the first coordinate
for odd primes gives $13455/16^4+3072/16^3<1$.
\end{proof}

In particular, the observations in Section~\ref{count} show that all
Suzuki and Ree simple groups, including the Tits group, satisfy $(*)$.

\section{The projective plane}\label{sec:plane}
\begin{proposition}\label{psl3}
Every nonabelian simple group $T=\PSL_3(q)$ satisfies \textup{$(*)$}.
\end{proposition}
\begin{proof}
Since $\PSL_3(2)\cong\PSL_2(7)$, let $q=p^f\ge3$.
Write $d=(3,q-1)$, $v=q^2+q+1$, and
$y(q)=q^3(q^3-1)(q^2-1)$. Thus $Y=\PGL_3(q)$ has order $y(q)$.
The group $A=\Aut(T)$ is generated by $Y$, the field automorphisms
and inverse transpose. Indeed the centers of the Sylow
$p$-subgroups are the transvection groups indexed by incident
point-line pairs, as is seen in the upper unitriangular group.
Two distinct such groups commute precisely when the pairs share
a point or line, by multiplying the rank-one matrices. The
maximal families of commuting groups thus recover the points
and lines, and their intersections recover incidence. This
action of $A$ is faithful since its kernel centralizes $T$.
After duality a type-preserving automorphism is semilinear.
Indeed, after fixing a coordinate frame it preserves parallel
classes in the affine plane. The axes and diagonal give a map
$(x,y)\mapsto(s(x),s(y))$ fixing $(1,1)$, and the lines
$y=ax+b$ give $s(ax+b)=s(a)s(x)+s(b)$. Call an incident pair a flag and a
nonincident pair an antiflag. Correlations interchange the roles
of points and lines.

\smallskip\noindent
\emph{The subgroups.}
Let $H$ be solvable in $A$ and let $J=H\cap Y$. We give a short
description of the possibilities. Either $H$ preserves a point, a
line, a flag or an antiflag, or one of the following holds:
\begin{enumerate}[label=\textup{(\alph*)}]
\item $J=1$.
\item $H$ preserves a decomposition into three rational eigenlines
(or its dual under a correlation), or normalizes an irreducible torus of $Y$.
The corresponding bounds on $|J|$ are $6(q-1)^2$ and $3v$.
\item $3\mid q-1$ and $H$ normalizes an elementary abelian subgroup
$E$ of $Y$ of order nine with $C_Y(E)=E$ and
$N_Y(E)/E\le\mathrm{SL}_2(3)$. In particular, $|J|\le216$.
\end{enumerate}
We refer to (a)--(c) as the small cases.

Indeed, if $J\ne1$, choose a minimal nontrivial normal subgroup $E$
of $H$ in $J$. If $E$ is a $p$-group, its unipotent lifts form a subgroup
(the unique Sylow $p$-subgroup over $E$) and have a
nonzero proper fixed space, invariant under the collineations in $H$.
Its orbit under $H$ gives a point, a line or a pair as above.
Otherwise $E$ is elementary abelian of order prime to $p$.
If its lifts commute, take their common eigenspaces over the algebraic
closure. A decomposition of dimensions $1+2$ or three lines of
which exactly one is rational gives an antiflag by taking the unique
distinguished line and the sum of the others. The remaining
decompositions give (b), since the three eigenlines are all rational
or conjugate under Frobenius. Correlations carry these decompositions
to their duals, so the split case is understood as stabilizing the decomposition and its dual.
The respective stabilizers in $Y$ are the monomial group modulo scalars and
$\mathrm{GL}_1(q^3)\rtimes C_3$ modulo $\F_q^*$, respectively.

If two lifts commute only up to a nonidentity scalar, this scalar
has order three by determinants. One lift has three distinct
eigenlines, cyclically permuted by the other. Thus their common
linear centralizer consists of scalars. Their images generate a
group of order nine equal to its projective centralizer, since
conjugation of each lift by a projective centralizer element can
only multiply it by a cube root of unity. This gives (c), with
the determinant-one condition coming from the nondegenerate
commutator pairing on $E$.

\smallskip\noindent
\emph{Geometric entries.}
Suppose first that every $B_i$ preserves a point, line, flag
or antiflag. We can prescribe any object of the same type by
$T$-conjugation, since the linear stabilizers contain all
determinants. If $L$ acts by collineations, choose one point
or line per entry. After duality and reordering take the first
three to be the coordinate points. Prescribe coordinates
$(1,1,1)$ and $(1,a,0)$ for the last two objects, using line
coefficients when appropriate, where $\F_p(a)=\F_q$.
Only field automorphisms survive the fourth choice and only
the identity survives the fifth. If $f=1$ we can vary the fifth
entry freely. Otherwise the first point stabilizer contains
$\operatorname{SL}_2(q)$ and $B_1$ has index
at least five in the point stabilizer. The resulting lifts in this case are inequivalent since any
transporter fixes all prescribed objects.

If $L$ contains a correlation, so does every $B_i$ since
$TB_i=L$. All entries then preserve pairs. Use the five points
above and choose the first two lines so that the first point
lies on the second line but the second point misses the first
line. Either prescribed incidence at each entry permits this.
No correlation can preserve these two pairs. Vary the third and
fourth lines independently, respecting their types. Any
transporter would be a collineation fixing all five points,
hence trivial. This gives at least $(q+1)^2$ regular orbits.

\smallskip\noindent
\emph{One small entry.}
Fix $B_1$ in a small case. For any of the five subgroups $H$
in a small case we have $|J|\le b=\max\{6(q-1)^2,3v,216\}$,
omitting $216$ unless $d=3$. Thus $\rho_H(x)\le b/|x^T|$
since the class lies in a single coset of $Y$. For prime order
elements the following are lower bounds on $|x^T|$:
\[
\begin{array}{c|c}
 \text{linear}&m=(q^2-1)v\\
 \text{field of order }r,\ u=q^{1/r}&y(q)/(d\,y(u))\\
 \text{graph}&q^2(q^3-1)/d\\
 \text{graph--field},\ q=u^2&u^3(u^3-1)(q+1)/d .
\end{array}
\]
Indeed transvections and homologies have class sizes $m$ and
$q^2v$, by choosing their center and axis and fixing the
eigenvalue ratio in the second case. Their centralizers have
all determinants. Regular unipotent and regular semisimple
centralizers in $Y$ have orders $q^2$ and at most $dv$,
respectively, allowing multiplication by cube roots of unity
in the latter case. Both give $y(q)/(d|C_Y(x)|)\ge m$.

Here field, graph and graph--field refer to the coset modulo
$Y$. A field element of prime order descends to the pure field action. Scale its
semilinear lift to have $r$th power one by norm surjectivity.
The sums of the translates of vectors span, by independence of
the field powers applied to scalar multiples of each vector.
This gives a fixed basis. Involutory correlations are given by
nonsingular symmetric or Hermitian forms up to scalar, since
the transpose or conjugate transpose is proportional to the
form and in the Hermitian case one can rescale by Hilbert~90.
The projective isometry groups have orders $q(q^2-1)$ and
$u^3(u^3+1)(u^2-1)$, respectively. In even characteristic the
isometry group of the symmetric form fixes the vector representing the square root
of the norm and gives a symplectic plane on its perpendicular.
Dividing $y(q)$ by these orders and then by $d$ gives the
stated bounds. At $q=4$ the Hermitian class has size $280$
without division by $d$, since unitary determinants fill $\F_4^*$.

For geometric entries use fixed point ratios on the prescribed
objects. A nonidentity linear element fixes at most $q+2$ points or lines,
and a field element at most $u^2+u+1$. These ratios also bound
those on pairs by projection. A correlation fixes at most $v$
pairs of either type, since the point determines the line.
Its ratio is at most $1/(q+1)$.

For $q\ge5$ set $w$ equal to the largest of $q+2$ and the
numbers $u^2+u+1$ for primes $r\mid f$. All applicable class bounds are at least
$q^4/d_0$, where $d_0=d$ if $f>1$ and $d_0=1$ otherwise,
since $m$ and the graph bound exceed $q^4$.
Thus the failure probability is at most
\[
 2fb\max\{bd_0/q^4,w/v\}^4<0.9 .
\]
For $5,7,8,9,11,13$ direct substitution gives less than $0.65$.
For $q\ge16$ we have $b=6(q-1)^2$, $bd\le q^3$ and
$w/v\le5/(4q)$, giving at most $12(5/4)^4(\log_2 q)/q^2$.

At $q=3$ the linear and graph ratios are at most $5/13$ and
$1/4$. The first entry contains at most $24$ linear subgroups
of prime order, since the torus normalizer of order $39$ has
odd order. Thus the bound is $24(5/13)^4+39/4^4<0.9$.

At $q=4$, in the order linear, field, graph, graph--field, the
class bounds are $315,120,336,280$. In a small entry the
numbers of elements of prime order are at most
\[
\begin{array}{c|rrrr}
 \text{split}&54&36&54&54\\
 \text{irreducible}&63&3&63&63\\
 \text{case (c)}&90&36&36&10 .
\end{array}
\]
In the split row a field involution permutes the lines in at most four
ways with nine possible lifts each. In the irreducible case
a semilinear involution on $\F_{64}$ modulo $\F_4^*$ acts as
$z\mapsto az^8$ with $a^9\in\F_4^*$, giving three choices.
In (c) the commutator pairing gives determinant $-1$ on $E$
for field and graph involutions and $1$ for their product type.
Each of the twelve reflections has at most three involutory
lifts in a given coset, since two lifts differ by a vector in
the negative eigenspace. The images $I,-I$ give at most one
and nine lifts. In $J$ at most $8+8\cdot9$ elements have order
three by projection to $\operatorname{SL}_2(3)$.

There are at most $49$ linear subgroups of prime order in each
row. Indeed the split group has at most nine involutions from
scaled transpositions, the irreducible group has odd order,
and (c) gives $9+80/2$. The linear ratio is at most $2/7$.
Without correlations the bound is $49(2/7)^4+36/3^4<0.9$.
Otherwise the field ratio on geometric entries is at most
$21/105$, since the fixed pairs lie over $\F_2$ and there
are $21$ flags and $28$ antiflags there. Hence the bound is
\[
 49(2/7)^4+36(3/10)^4+63(1/5)^4+63(63/280)^4<0.9 .
\]
Finally $[L:B_1]\ge y(q)/(db)$ and all indices are at least
$v$. Thus \eqref{number} exceeds $v^4/(20fdb)>5$, using
$b\le6q^2$ and $f\le q/2$ for $q\ge5$ and direct substitution
at three and four.
\end{proof}

\section{The three-dimensional unitary groups}\label{sec:threeunitary}

\begin{proposition}\label{prop:threeunitary}
Every nonabelian simple group $T=\mathrm{PSU}_3(q)$ satisfies
\textup{$(*)$}. More precisely, $M_T(H)<3/4$ for every solvable
subgroup $H\le\Aut(T)$.
\end{proposition}

Write $q=p^f\ge3$ and let $V$ be the natural Hermitian space over
$\F_{q^2}$. By \cite[Table~8.5, p.~379]{bhrd} and the unitary order formula,
\[
 A=\Aut(T)=\mathrm{P}\Gamma\mathrm U_3(q),\quad
 Y=\mathrm{PGU}_3(q),\quad
 y=|Y|=q^3(q^3+1)(q^2-1).
\]
We have $[Y:T]=d=(3,q+1)$ and $A/Y$ is cyclic of order $2f$,
acting through field automorphisms. Set $D=q^2-q+1$.
The isotropic and nonisotropic lines form two $T$-orbits of sizes
$q^3+1$ and $q^2D$, respectively. Indeed, Witt's lemma gives
transitivity for the unitary group, and the determinant can be adjusted
on a nonisotropic line perpendicular to the given line.

\begin{lemma}\label{lem:threeunitarysmall}
Let $H\le A$ be solvable and set $J=H\cap Y$. If $H$ does not
stabilize a line in $V$, then $|J|\le 6(q+1)^2$. More precisely,
at least one of the following holds.
\begin{enumerate}[label=\textup{(\roman*)}]
\item $|J|\le3D$, and all its nonidentity elements have lifts with
one-dimensional eigenspaces over the algebraic closure.
\item $H$ preserves an orthogonal decomposition into three
nonisotropic lines.
\item $3\mid q+1$, and $J$ has a normal elementary abelian subgroup
$E$ of order nine with $J/E\le\mathrm{SL}_2(3)$.
\end{enumerate}
\end{lemma}

\begin{proof}
View $H$ as a group of collineations over $\F_{q^2}$ and apply
the subgroup argument of Proposition~\ref{psl3}. An invariant
plane gives an invariant line by perpendicularity. If $J=1$
we have (i). Noncommuting lifts give (iii), since their scalar
commutators have norm one. In the remaining case the common eigenlines
of the abelian lifts are rational or cyclically permuted by
Frobenius over $\F_{q^2}$.

In the rational case each weight $\chi$ pairs only with
$\chi^{-q}$. The resulting involution on the three lines is
preserved by $H$. A transposition would single out a unique
nonisotropic line, so the lines are orthogonal and (ii) holds.

It remains that Frobenius permutes the three lines cyclically.
The induced permutation group of $J$ then has order at most three.
A unitary matrix fixing all three lines has eigenvalues
$z,z^{q^2},z^{q^4}$. If they are distinct, the permutation
$z\mapsto z^{-q}$ of this set has square the indicated three-cycle,
so its cube is the identity. Thus $z^{q^3+1}=1$, as also holds for
scalar matrices. Dividing by the $q+1$ scalars gives at most $D$
projective elements fixing all three lines. Each matrix permuting the
lines cyclically is cyclic as a linear operator, and every nonscalar
matrix fixing the lines has distinct eigenvalues. This proves (i).
The order bound follows since the monomial subgroup in $Y$ has
order $6(q+1)^2$ and (iii) requires $q\ge5$.
\end{proof}

\begin{proof}[Proof of Proposition~\ref{prop:threeunitary}]
First consider a prime order element $x\in A\setminus Y$ with field
part $\sigma$ of order $r$. By the descent argument in
Proposition~\ref{psl3} choose coordinates in which $x$ acts
as $\sigma$. The Gram matrix is proportional to its
$\sigma$-image, so scaling a nonzero entry to one gives a
matrix over the fixed field. There it is Hermitian up to
scalar for odd $r$ by Hilbert~90. For $r=2$ it is symmetric
since a skew-symmetric matrix in odd characteristic would
be singular.

For $r=2$ the fixed projective plane has $q+1$ isotropic lines
and $q^2$ nonisotropic lines of $V$. The isotropic points form a
conic in odd characteristic and a line in characteristic two.
Also $|C_Y(x)|\le q(q^2-1)$, since projective centralizer elements
are represented over the fixed field and preserve the symmetric
form up to scalar. In odd characteristic this is the order of
$\mathrm{PGO}_3(q)$. In even characteristic, after normalization
to isometries, they fix the nonisotropic line perpendicular to the
alternating plane and act faithfully on that plane as a subgroup
of $\mathrm{Sp}_2(q)$. For odd $r$ define $u=q^{1/r}$. The corresponding
fixed line counts are $u^3+1$ and $u^2(u^2-u+1)$, and
\[
 |C_Y(x)|\le |\mathrm{PGU}_3(u)|=u^3(u^3+1)(u^2-1)
 \le q(q^2-1).
\]
In particular $|x^T|\ge g:=y/(dq(q^2-1))$ in either case.

Suppose $H$ stabilizes a line. The fixed point ratio of $x$ on
either line orbit is at most $1/D$ by the preceding counts.
The same bound holds for $1\ne x\in Y$. Indeed, a two-dimensional
eigenspace is either nondegenerate, with $q+1$ isotropic lines and
$q^2-q$ nonisotropic lines, or degenerate, with one isotropic line
and $q^2$ nonisotropic lines. In the second case a unitary lift has
no eigenline outside the plane, since a semisimple repeated
eigenspace must be nondegenerate. In all other cases there are at
most three eigenlines. Thus $|x^T\cap H|/|x^T|\le 1/D$ for every
prime order $x$, giving
\[
 M_T(H)\le 2fy/D^5<3/4 .
\]
For $q=3$ this follows by substitution. For $q\ge4$ use $y<q^8$
and the decreasing upper bound
$2(\log_2 q)q^{-2}(q^2/D)^5$, which is less than $3/4$ at $q=4$.

Suppose now that $H$ stabilizes no line, and write $h=6(q+1)^2$.
We need two bounds on linear classes. A lift of a projective
element of prime order is semisimple or a scalar multiple of a
unipotent element, according as the order differs from $p$ or
equals $p$. In the second case we may take a unipotent lift, since
the scalar is of norm one. For an element with a
two-dimensional eigenspace,
\[
 |x^T|\ge m:=(q-1)(q^3+1).
\]
Indeed, a semisimple such element determines a nonisotropic line,
giving at least $q^2D>m$ conjugates. A unipotent lift of type
$(2,1)$ is a transvection. For each isotropic center there are
$q-1$ nonidentity transvections, all conjugate under its stabilizer
in $T$. In a hyperbolic basis one can scale the two paired vectors
by $a,a^{-q}$ and adjust the determinant on their perpendicular,
so the parameter is multiplied by the arbitrary norm $a^{q+1}$.

For every remaining nonidentity linear element of prime order we have
\[
 |x^T|\ge b:=y/(d^2(q+1)^2).
\]
For a semisimple lift the eigenvalues are distinct. Its unitary
centralizer has order at most $(q+1)^3$. Indeed, every commuting
unitary matrix acts by scalars $a_z$ on the eigenlines indexed by
the eigenvalues $z$. The Hermitian pairing, extended by the same
$q$-power formula to the algebraic closure, gives
$a_{z^{-q}}=a_z^{-q}$. Thus a cycle of length $j$ of
$z\mapsto z^{-q}$ contributes at most $q^j-(-1)^j$ choices. Passing to the projective centralizer
divides by $q+1$ and allows at most $d$ scalar multiples of the lift
by determinants. For a unipotent lift $I+N$ with a single Jordan
block, commuting matrices are polynomials in $N$. Modulo scalars a
commuting unitary matrix is $I+aN+cN^2$, where $a\in\F_q$ and
$c+c^q=a^2-a$, by taking adjoints using $N^*=-N+N^2$. This gives
$q^2$ possibilities.

For $q\ge7$ both linear class bounds are at least $m$, and
$g/m=q^2/(d(q-1))\ge q/3$. Since every coset of $Y$ meets $H$ in
at most $h$ elements, we obtain
\[
 M_T(H)\le\frac{h^5}{m^4}\left(1+2(\log_2 q)(3/q)^4\right)<3/4 .
\]
Both factors decrease for $q\ge7$ and the product is less than $0.55$
at $q=7$.

For the three smaller fields let $h_0$ bound the number of linear
prime order elements of $H$ with a two-dimensional eigenspace and
let $h_2$ bound its semilinear involutions outside $Y$. These are
the only possible prime order elements outside $Y$ since $2f$ is
a power of two. We use
\[
\begin{array}{c|rr|c}
 q& h_0 & h_2 & h_0^5/m^4+h^5/b^4+h_2^5/g^4\\ \hline
 3&15&28&<0.481\\
 4&27&150&<0.077\\
 5&90&216&<0.733
\end{array}
\]
The last column bounds $M_T(H)$. For the bounds on $h_0$ and $h_2$, case
\textup{(i)} of Lemma~\ref{lem:threeunitarysmall} gives $h_0=0$
and permits $h_2=3D$. In case \textup{(ii)}, use an orthonormal basis on the three
lines. At most $3q$ nonidentity diagonal elements have a repeated
eigenvalue. For $q=3$ only three of these have prime order. Above each transposition are at most
$q+1$ projective involutions, by scaling the fixed coordinate to
one, and a three-cycle has one-dimensional eigenspaces. For $q=3$
a semilinear involution in the monomial group has either trivial
permutation part, giving at most $(q+1)^2$ choices, or a transposition,
giving $q+1$ choices per transposition since the two interchanged
coefficients must coincide after the same normalization.
Finally case \textup{(iii)} arises only at $q=5$ in this table.
There the only possible prime orders in $J$ are two and three,
since $|J|$ divides $216$. The group
$\mathrm{SL}_2(3)$ has one involution and eight elements of order
three, so at most $9(1+1+8)=90$ elements of $J$ need be counted.
This proves the moment bound in all cases.

Every index $[T:T\cap H]$ is at least $q^3+1$, by the two line
orbits and the bound $|J|\le h$ in the remaining cases. By
\eqref{holder} and \eqref{number} the number of regular orbits
in \textup{$(*)$} exceeds $(q^3+1)^5/(8fy)>5$.
\end{proof}

\section{Symplectic groups in dimension four}\label{sec:spfour}
An isometry supported on a nondegenerate subspace acts trivially
on its perpendicular.

\begin{lemma}\label{oddframe}
Let $d$ be an odd prime and $q$ odd. Let $B$ be a solvable
irreducible group of semilinear isometries of the form
$\sum_{j=1}^d x_j^2$ over $\F_q$, with
$B\cap\mathrm{SO}_d(q)\ne1$. Then $B$ permutes an orthogonal
frame of unit lines through a subgroup of $\mathrm{AGL}_1(d)$.
\end{lemma}
\begin{proof}
Take a minimal nontrivial $B$-normal subgroup in this intersection.
It is elementary abelian of order prime to the characteristic by
the fixed space argument. Its eigenspaces over the algebraic
closure form a single orbit under $B$ and Frobenius by descent.
There is more than one since the only scalar in $\mathrm{SO}_d(q)$
is the identity. Hence there are $d$ lines. Pairing inverse
characters gives an involution commuting with this transitive
action, hence trivial by oddness. The lines are rational and
orthogonal, with equal norm class, necessarily the square class
of one by the determinant. A solvable transitive group of prime
degree normalizes its regular cyclic minimal normal subgroup.
\end{proof}

We use one construction for the frames here and in
Sections~\ref{sec:psu5} and~\ref{sec:oddseven}.

\begin{lemma}\label{twoframes}
Let $T$ be $\Omega_5(q)$ for odd $q\ge5$, $\Omega_7(q)$ for
odd $q$, or $\mathrm{PSU}_5(q)$. Suppose two entries preserve
orthonormal frames and each induces a subgroup of
$\mathrm{AGL}_1(n)$ on its $n$ lines. After $T$-conjugation
their common projective linear subgroup is cyclic. Thus two
further entries suffice, leaving the fifth free.
\end{lemma}
\begin{proof}
Write $n=2m-1$. In dimension $m$ choose isometries $U,W$
whose last column and first row, respectively, have full
support. By Witt's lemma we need only a unit vector of full
support. In the unitary case take coordinate norms $1,1,-1$.
For $m=4$ take all coordinates $1/2$. In the remaining case
choose $z\ne0,\pm1$ and solve $x^2+y^2=1-z^2$.
For $q\ge7$ there are at least $q-1$ solutions by the split
or nonsplit norm formula, and at most four have a zero
coordinate. At five take $(1,1,2)$.

Use the first frame as coordinates and take the second as
the column lines of the following product with $D$ any
isometry of the last $m-1$ coordinates.
\[
                   (U\oplus D)(I_{m-1}\oplus W).
\]
In the orthogonal cases varying $D$ realizes both determinants
and both spinor
norms, by reflections of either norm class. In the unitary
case rescaling a column by a norm-one scalar adjusts the
determinant. Thus the prescribed position is available in $T$.

The first $m-1$ columns have support of size at most $m$,
with union the first $m$ positions by orthogonality to the
last column of $U$. Every other column uses all these positions
and at least one more. Hence a common linear element preserves
a proper nonempty subset of the first frame. The permutation
image of the intersection is cyclic since it meets the translations trivially.
In the kernel a diagonal element preserves the last column
line of $U$ by orthogonality, so the first $m$ scalars agree.
It fixes at least two lines of the second frame individually,
hence all by affinity. Each column then has the same eigenvalue.
This proves the assertion since the field quotient too is cyclic
and Section~\ref{soclered} applies.
\end{proof}

\begin{proposition}\label{spfour}
For every prime power $q\ge3$, the simple group $T=\mathrm{PSp}_4(q)$
satisfies \textup{$(*)$}.
\end{proposition}

\begin{proof}
Take $L,B_i$ as in \textup{$(*)$} and write $q=p^f$,
$Y=\mathrm{PGSp}_4(q)$. The quotient $\Aut(T)/Y$ is cyclic
of order $f$ for odd $q$ and $2f$ for even $q$
\cite[\S2.1]{kl}. If three entries have $M_{T,3}(B_i\cap Y)<1$,
\eqref{holder} gives a common stabilizer meeting $Y$ trivially.
It is cyclic, so a fourth entry removes it by Section~\ref{soclered}, leaving
the fifth free. For one or two prescribed objects we use
Corollary~\ref{perfectlift}, with the simple factors covered
by Proposition~\ref{psl2}.

\smallskip\noindent
\emph{Odd characteristic.}
Use $T=\Omega_5(q)$, $Y=\mathrm{SO}_5(q)$ and semilinear
isometries in an orthonormal basis \cite[Theorem~7.3]{cam}.
If $B\cap Y=1$ for some entry, then $B$ is cyclic, so another entry can avoid it. Otherwise every irreducible entry preserves
a frame by Lemma~\ref{oddframe}.

For a reducible entry take the radical of a degenerate invariant
subspace, or the smaller summand of an orthogonal splitting.
Thus we have singular lines and totally singular planes,
nonsingular lines and nondegenerate planes. Witt's lemma gives
transitivity in $T$ for each sign or norm class. Indeed the
stabilizers realize both determinants and spinor norms by
reflections in a nondegenerate summand or the remaining Witt
complement. For a maximal singular plane use also the diagonal
map scaling a hyperbolic pair by a nonsquare and its inverse,
of nonsquare spinor norm. At three we also have transitivity on unit frames, since
a coordinate reflection and a transposition have reflecting
vectors of norms $1,2$.

At three a nondegenerate plane either has a unique line of each
nonzero norm in split type, or admits an orthonormal basis in
minus type. In the latter case the complement also has identity
Gram matrix in a suitable basis. In dimensions two and three over
$\F_3$ the only lines of norm one in this model are the coordinate
lines. Thus a frame or a nonsingular line suffices.
Use in order frames, lines of norm two, singular lines, totally
singular planes and lines of norm one. Their degrees are
$27,36,40,40,45$.
The calculation in \texttt{five3.py} considers the $51840$
orthonormal bases modulo simultaneous negation. For each multiset
of four actions it chooses the four points successively to minimize
the order of their common stabilizer, resolving ties by lexicographic
order. The stabilizer has order one in $59$ cases and two in $11$. The maximum numbers of points fixed by an involution in
the five actions are $15,16,16,8,15$. Hence any fifth action
gives at least six free orbits. Transitivity of $T$ on each
object type allows these choices and distinct regular orbits
for the full group lift to distinct regular $L$-orbits.

Now let $q\ge5$. By Lemma~\ref{twoframes} we may assume
that at least four entries are reducible.

For a nonsingular line take $E=\Omega_4^\pm(q)$ on its complement.
For two singular lines or two singular planes take opposite spaces.
Use $\Omega_3(q)$ on the complementary three-space in the first
case and $\mathrm{SL}_2(q)$ acting naturally and dually in the
second. In each case $K/E$ is solvable and $C_K(E)$ is cyclic.
Indeed perfectness eliminates scalar factors in conjugation.
Traces exclude field parts, using all traces of $\mathrm{SL}_2(q)$
on the natural plane, or the traces $a^2-1$ of $\Omega_3(q)$
for $a\in\F_q$ on a three-space, more than half the field.
Absolute irreducibility leaves at most a sign on the four-space,
or inverse scalars on the opposite spaces by the form and determinant.

Only a nondegenerate plane $W$ need now be treated.
Take $E=\Omega(W^\perp)\cong\PSL_2(q)$. Again $K/E$ is solvable
and the same argument gives
\[
 R(K)\le\{b\perp(\det b)I_3:b\in\mathrm O(W)\}.
\]
The displayed group is dihedral, so two further entries suffice
by \eqref{central-lift}.

\smallskip\noindent
\emph{Even characteristic.}
Here $Y=T$. The exceptional automorphism $\tau$ interchanges
points and Lagrangians and squares to field squaring. Its module
is the kernel of contraction on the exterior square modulo the
invariant line \cite[pp.~79--81]{cam}. In particular weights
$a,a^{-1},b,b^{-1}$ become $(ab)^{\pm1},(a/b)^{\pm1}$.
Write $S$ for the semilinear subgroup of index two.

For an entry $B$ write $H=B\cap T$ and $B_0=B\cap S$.
If $O_2(H)\ne1$, its fixed space is nonzero and degenerate,
since otherwise the orthogonal complement also has a fixed vector.
Its radical is a point or a Lagrangian preserved by $B_0$. When $L\not\le S$,
so also $B\not\le S$, the object and its image under an element
of $B\setminus B_0$ form a $B$-invariant pair. If nonincident,
the unique path of length three between them in the incidence
graph gives an invariant middle flag. Indeed for point $v$
and plane $U$ the intermediate point is $U\cap v^\perp$.
Hence $B$ preserves a flag in either case.

Otherwise suppose $H\ne1$. A minimal nontrivial $B$-normal
subgroup in $H$ is elementary abelian of odd order. If its
weights are not all distinct, it has a nondegenerate fixed plane
or two double inverse weights. The weight formula interchanges
these alternatives, whereas semilinear conjugation preserves them.
Normality therefore forces $B\le S$, hence $L\le S$. Applying
$\tau$ to the entire tuple if necessary, we may assume that $B$
preserves the nondegenerate fixed plane.
Take $E=\mathrm{SL}_2(q)^2$ on the plane and its complement.
Then $K/E$ is solvable and $C_K(E)=1$, by traces and the absence
of nonidentity scalar isometries in characteristic two.

For four distinct weights $H$ permutes two inverse pairs of
lines. The diagonal kernel lies in a torus of order at most
$m^2$, where $m=q+1$. Indeed the two parameters are subject
to $q$-power Frobenius followed by a signed permutation, giving
two factors $q\pm1$ or one factor $q^2\pm1$. The group of signed
permutations of the parameters has order eight, so odd prime
orders occur only in the kernel. Over simultaneous inversion
there are at most $m^2$ involutions. Each has rank two after
subtracting the identity and the form $(v,(x-I)w)$ is nonalternating,
as seen on either paired plane. The other four possible involution
images give at most $4m$ elements. Indeed ratios of lifts of the
same involution image lie in the subtorus inverted by it.
This has one parameter, since the image inverts one coordinate
or interchanges the two with equal signs. Frobenius preserves
this subtorus and gives at most $q+1$ rational points.
These last involutions have rank one after subtracting the
identity or exchange the planes, in which case the form above
is alternating by pairing the two exchanged components.
Hence the two involution bounds concern disjoint classes.

Every prime order class in $T$ has size at least $q^4-1$.
For an involution $x$ the image of $x-I$ is perpendicular
to its kernel and contained in it. Hence it is a point or
Lagrangian, giving $(q+1)(q^2+1)$ choices. Scaling it by $t$
and a dual space by $t^{-1}$ multiplies $x-I$ by $t^2$, giving
another factor $q-1$. For odd order the centralizer has size
at most $q(q^2-1)(q+1)$ by pairing inverse eigenspaces.
Indeed a fixed plane leaves a plane torus, a double pair gives
$\mathrm{GL}_2(q)$ or $\mathrm{GU}_2(q)$, and distinct weights
give a torus. Consequently
\[
 M_{T,3}(H)\le\frac{2m^6+(4m)^3}{(q^4-1)^2}<2/3
\]
by substitution at four and monotonicity. This includes $H=1$.
The two cubic estimates are checked in \texttt{symp\_rank2.py}.

We are left with at least three entries with $O_2(H)\ne1$.
All points, Lagrangians and incident flags of the respective
types are available by Witt's lemma.
If $L\not\le S$, choose two opposite flags. Their common
stabilizer in $T$ is diagonal in a symplectic basis.
Choose a third flag with point having every coordinate nonzero.
The common stabilizer meets $T$ trivially and is therefore cyclic. If $L\le S$, two entries preserve objects of the same
type. Choose opposite points or complementary Lagrangians.
The linear stabilizers are respectively
$\F_q^\times\times\mathrm{SL}_2(q)$ and $\mathrm{GL}_2(q)$.
In each take $E=\mathrm{SL}_2(q)$. Traces exclude field parts
and its linear centralizer is cyclic. Thus the radical is cyclic,
and Proposition~\ref{minimal} applies.
\end{proof}

\section{The six-dimensional orthogonal models}\label{sec:fourlinear}

We first treat some configurations common to the linear and unitary
groups. Write $T=\mathrm P\Omega_6^\epsilon(q)$, where $q=p^f\ge3$
and $\epsilon=+1,-1$ correspond to $\PSL_4(q)$ and
$\mathrm{PSU}_4(q)$, respectively. Let $V$ be the quadratic space
with form $Q$. We use the classical isomorphisms and group orders
in \cite[Chapter~2]{kl}. The full automorphism group acts by
projective semilinear similarities. The linear similarities modulo
scalars form a group $A$ of index $f$. Its subgroup $Y$ in the
identity component has index two and is the inner-diagonal group.
Write $X,D,Z$ for a totally singular line, a totally singular
plane and a nondegenerate plane, respectively. The socle is
transitive on each type, separating the two signs for $Z$.
Indeed Witt's lemma gives transitivity for the isometry group,
and the stabilizer contains the isometries of a nondegenerate
plane in the complement of a Witt extension of the singular
space, or in $Z^\perp$. These give both spinor norms and both
determinants in odd characteristic, and both Dickson invariants
in even characteristic.

\subsection*{Three solvable subgroups}
For three entries we need only control the linear part of
their common stabilizer. The fourth entry will remove this part
and the fifth will remove the remaining field automorphisms.

Call a subgroup of $\Aut(T)$ of type $P$ if it preserves an
unordered orthogonal decomposition into three isometric planes,
either rational or permuted transitively by $q$-Frobenius.
For odd $q$ we also use type $C$, preserving an unordered
orthogonal pair of rational three-spaces. In type $C$ require
that neither projection of the linear subgroup preserving both
summands has a unique fixed singular line in its summand.

\begin{lemma}\label{sixmoment}
Suppose $q\ge4$. If each of three entries in \textup{$(*)$}
has type $P$ or $C$ or meets $T$ trivially, then there are
at least five regular orbits.
\end{lemma}
\begin{proof}
Let $J$ stabilize a uniformly chosen triple in the three factors.
We shall show that the expected number of subgroups of prime
order in $J\cap A$ is less than $5/2$. Thus for more than one
sixth of the triples there are at most two such subgroups.
They lie in a cyclic group. Indeed, two such subgroups
normalize each other since conjugation by either fixes it and
hence the other. They therefore commute, and equal primes would
give at least three subgroups.

For such a triple choose the fourth entry to avoid this cyclic
group by \cite[Theorem~1.1]{gs}, as in Section~\ref{soclered}.
The remaining stabilizer embeds in the cyclic field group, so
the fifth entry can eliminate it in the same way. Inequivalent
triples give inequivalent completions. Write $m=q+1$ and
$y=|Y|=q^6(q^2-1)(q^3-\epsilon)(q^4-1)>9q^{15}/10$.
For each of the three entries we shall also see that
$|B\cap T|\le24m^3$. Since $|T|\ge y/4$ and $[L:T]\le8f\le4q$,
the number of orbits obtained exceeds
\[
      \frac{|T|^2}{24q(24m^3)^3}>5.
\]

Here are upper bounds $n$ for the number of elements of
$B\cap A$ in each row and lower bounds $b$ for their $T$-class
sizes. Write $\delta=(2,q-1)$ and take $u=0$ for even $q$,
$u=\max(24,2m)$ otherwise. A symmetry is the nonidentity
isometry fixing the perpendicular of a nonsingular line pointwise.
\[
\begin{array}{l|c|c}
 &n&b\\\hline
 \text{involutions in }Y&\max(3\delta m^2+12\delta m+16,u^2+u)&3q^6/4\\
 \text{odd prime order}&\max(3(q^3+1),m^3+8m^2,u^2)&3q^6/4\\
 \text{symmetries}&\max(3m,2u)&q^2(q^3-1)/2\\
 \text{other involutions outside }Y&\max(m^3+6m^2+12m,u^2+u)&q^7
\end{array}
\]
For each row the expected number of elements is at most $n^3/b^2$
by \eqref{holder} with three factors. Count the second row with
weight $1/2$, since each odd prime subgroup has at least two
generators. The sum is below $2.34$ at four and $2.36$ at five.
Each term decreases within its parity, as is seen by dividing
each $n$ by $q^3$ and each $b$ by $q^5$. See \texttt{triple6.py}.

\smallskip\noindent
\emph{Class sizes.}
For the first two rows use the four-dimensional representation.
Transvections and semisimple elements with multiplicities $3,1$
have class sizes
\[
 (q^4-1)(q^3-\epsilon)/(q-\epsilon),\qquad
 q^3(q^4-1)/(q-\epsilon),
\]
by counting transvections and complementary eigenspaces.
Each isotropic line in the unitary case gives $q-1$ transvections.
The centralizers realize all determinants in both cases.

Otherwise the commuting algebra of a lift has dimension $d\le8$,
by summing the squared eigenvalue multiplicities or the squared
column lengths of the unipotent partition. At most $q^d$ elements
of the special linear or special unitary group lie in this algebra.
For the unitary assertion take an orthonormal basis and use $d$
independent matrix entries as coordinates on the algebra over
$\F_{q^2}$. On the special unitary group their $q$th powers
are cofactors, of degree three. Since $q>3$, reduction in total
degree shows that monomials with every exponent below $q$ span
all polynomial functions on the intersection. These include all
point indicators by interpolation, proving the bound. A projective
centralizer allows at most two scalar multiples of the lift,
since the scalar has fourth power one by determinants and its
order divides the prime projective order. Thus $|x^T|\ge
y/(2q^8)>3q^6/4$.

A symmetry has $q^2(q^3-\epsilon)/\delta$ conjugates,
counting nonsingular lines of the given norm class by Witt's
lemma. The perpendicular supplies both determinant and spinor
norm in odd characteristic. For any other improper involution
in odd characteristic the two eigenspaces have dimension three,
by the determinant condition. They are orthogonal, rational or
conjugate. The preimage of $C_T(x)$ in $\Omega(V)$ preserves
their unordered pair. For rational spaces its order is at most
$|\mathrm O_3(q)|^2$, since allowing interchange is offset by
requiring determinant one. For conjugate spaces one restriction
determines the other, giving at most $2|\mathrm O_3(q^2)|$.
Both bounds are below $4q^6$, whereas $|\Omega(V)|=y/2$. In even characteristic
the isometric lift has $\rank(x-I)=3$ by the Dickson invariant.
The image is isotropic for the polar form, but cannot be totally
singular since then $(u,(x-I)v)$ would be alternating of odd
rank. The singular vectors in the image form a plane. This
plane has $(q^2+1)(q^2+q+1)(q+1)$ or $(q^2+1)(q^3+1)$ translates,
respectively, by counting incident singular lines and planes.
For each such plane $D$ there are at least $q^2$ conjugates
yielding it. Indeed, write $N=x-I$, $U=\operatorname{im}N$
and define $b(Nv,Nw)=(v,Nw)$ on $U$. Since $N$ is self-adjoint
and $\ker N=U^\perp$, this is nonsingular symmetric with
$b(u,u)=Q(u)$. Its restriction to $D$ is alternating and
nondegenerate, since a totally isotropic plane for $b$ cannot fit
in dimension three. The isometries of $U$ fixing $D$ pointwise
and adding any vector of $D$ to a fixed complement vector extend
by Witt's lemma. They yield $q^2$ distinct forms $b$, hence
distinct conjugates. The isometry orbit equals the $T$-orbit
since $x$ itself is improper and centralizes $x$.

\smallskip\noindent
\emph{Counting in $B$.}
If $B\cap T=1$ then $|B\cap A|\le8$.
Otherwise we count in the linear stabilizer.
First consider rational planes.
Write $l=q-\epsilon$, the order of the rotation group of each
plane. For a prescribed multiplier there are $l$ maps of each
of the two kinds, preserving or interchanging the two singular
directions over the algebraic closure. Call them direct and
indirect. By the determinant or Dickson invariant, membership
in $Y$ requires an even number of indirect maps, after identifying
the three planes isometrically. Thus the linear stabilizer has
order $48l^3$, half in $Y$. A symmetry is supported on one
plane and there are at most $3l$.

Here a symmetry cannot exchange two planes as its deviation
from the identity has rank one. For a projective involution write $g^2=\lambda I$ and let $\mu$
be the multiplier, so $\lambda=\pm\mu$. Each indirect map squares
to $\mu I$. A direct map squaring to $\lambda I$ has at most
$\delta$ choices for a given $\mu,\lambda$, by the cyclic rotation
group. With three direct maps there are at most
$2\delta^3$ choices after summing over multipliers and dividing
by scalars. With two indirect maps the bound is $3\delta l^2$, with one
it is $3\delta^2 l$, and with three it is $l^3$. Here and below
summing over multipliers cancels division by scalars.
For a transposition of planes choose the exchanged pair and one
map in $2l$ ways after the pair is specified. Its partner is
determined by $\lambda$. An indirect third map gives at most
$6l^2$ possibilities in total. A direct third map gives at
most $12\delta l$ possibilities, allowing both values of $\lambda$.

An element of odd prime order has a unique isometric lift of that order
since its multiplier is trivial modulo squares and the isometric
lifts differ at most by sign. Such a lift fixes all three planes
with direct maps or cycles them. The first case gives at most
$l^3$ elements. The second gives at most $2(2l)^2$, since its
cube is one and the first two maps determine the third.

For three conjugate planes the permutation action commutes with
$q$-Frobenius, hence has order dividing three. In its linear
kernel a single plane map over $\F_{q^3}$ with rational multiplier
determines the other two. This gives at most $2(q^3+1)$ elements,
at most $q^3+1$ of them direct, the indirect ones being improper.
There are no symmetries. A direct map of prescribed multiplier and square has
at most $\delta$ choices, so there are at most $2\delta$
proper involutions. The odd order total is at most $3(q^3+1)$, by the index of
the direct kernel in the proper subgroup.

In type $C$ each projective projection of the subgroup fixing
the summands in $B\cap A$ has order at most $u$. Indeed in
$\mathrm{PGL}_2(q)$ a normal nontrivial $p$-subgroup would give
a unique fixed singular line on the conic. The minimal normal
subgroup argument in Proposition~\ref{psl2} leaves a torus
normalizer or the normalizer of a four-group.
The two projections determine a projective element up to a
relative sign, which changes component. Thus at most $u^2$
elements per component fix both summands, including at most
$2u$ symmetries. An involution exchanging summands has inverse
projective restrictions, giving at most $u$ choices per component
since the first restriction lies in a coset of a projection.
The whole linear group here has order at most $4u^2$, half
that bound in $Y$. This proves all the estimates.
\end{proof}

\begin{lemma}\label{ternsix}
For $q=3$ condition \textup{$(*)$} holds if all entries preserve
objects of type $X,D,Z$, decompositions into two orthogonal
three-spaces or decompositions into three isometric orthogonal
planes, all defined over $\F_3$.
\end{lemma}
\begin{proof}
Work with objects in their $T$-orbits. Witt's lemma applies
also to decompositions since one block supplies reflections
of both norms. For two three-spaces distinguish the determinant
pairs $\{1,2\}$ in plus type and $\{1,1\},\{2,2\}$ in minus
type. Choices lift to cosets, preserving regularity and inequivalence.

Every nonidentity element of $L$ moves at least ten choices
in each factor. Indeed on the $130$ or $112$ singular lines
at most two proper eigenspaces contribute, each in a hyperplane
with at most $49$ singular lines. All other objects have at
least $280$ translates by the order formulas. At most $25$
conjugates of the element generate a subgroup containing $T$,
since its normal closure contains $T$ and $|A|<2^{25}$.
Their supports cover the factor. Thus if $k$ entries remain
and the stabilizer has order at most $2^k$, we obtain at least
$10^k/2^k$ regular orbits for $k\ge1$. At each step at least
ten choices reduce a nontrivial stabilizer by a factor of at
least two, by moving a point under any fixed nonidentity element.

Two decompositions, or one decomposition and two $X$'s, can
be chosen with common stabilizer of order at most four in $A$.
For the fourteen choices, the calculation in \texttt{blocks34.py}
determines the common stabilizer by considering the block
permutations and maps of the first decomposition with common
multiplier, modulo simultaneous sign, that preserve the other
objects.

Three planes of types $D,Z$ also suffice. Use the block Gram matrix
\[
 \begin{pmatrix}R&I&I\\I&S&M\\I&M^t&U\end{pmatrix},
 \qquad M=\begin{pmatrix}a&0\\1&1+a\end{pmatrix},\quad a=0,1.
\]
Order the types as $D,Z^-,Z^+$, using respectively
$0,I,\operatorname{diag}(1,-1)$ up to independent signs
for $R,S,U$. Both nonzero determinants occur by substitution
(\texttt{blocks34.py}). The last two plane maps coincide,
say $g$, and determine the first since $g^tMg=\mu M$
forces $\mu=\det g$ by the alternating part. Thus $g$ preserves
the nonsingular symmetric part up to multiplier $\det g$,
giving at most $3+1$ choices modulo scalars by the binary
rotation orders.

There remain at least three $X$'s. Choose three pairwise
nonorthogonal singular lines spanning a nondegenerate three-space
$P$. Their pairings force the three eigenvalues to agree,
so we may normalize the stabilizer to fix $P$ pointwise.
If a plane occurs, take it spanned by $u_i+v_i$ for $i=1,2$
with orthogonal pairs in $P,P^\perp$ of prescribed nonzero
norms. Every pair of norms occurs in either three-space, and
their sums give the required plane type. Fixing the plane
forces both $v_i$ fixed, leaving order at most two.

For five lines choose the fourth so that the four span
a nondegenerate space with split perpendicular plane.
Indeed in $P^\perp$ take a nonzero vector perpendicular to a hyperbolic
plane and add a vector of opposite norm in $P$. The stabilizer
is now $\mathrm O_2^+(3)$ of order four, with two elements
in $Y$ by determinant. Adding a nonzero singular vector of
the four-space to a nonzero singular vector of the plane gives $64$ or $40$
free lines respectively, hence at least ten regular orbits.
\end{proof}

\section{The two groups in dimension four}\label{sec:unfour}
We call a one-dimensional subspace a point and a two-dimensional
subspace a plane. The centre of a transvection $x$ is the point
$\operatorname{im}(x-I)$.

\begin{lemma}\label{lem:primitive-space}
If $L\le\mathrm{GL}_d(q)$ is solvable, irreducible and primitive,
then every nonidentity element of $L$ fixes a space of dimension
at most $3d/4$. If the fixed space has dimension greater than $2d/3$,
the element is an involution and $q$ is odd.
For $d\ge3$ there are no transvections unless $d=3$ and
$q\ge4$ is even, in which case there are at most nine.
\end{lemma}
\begin{proof}
Choose a maximal abelian normal subgroup $A$ of $L$.
By Clifford theory and primitivity, the restriction to $A$ is
homogeneous. Hence no nonidentity element of $A$ fixes a nonzero
vector. Let $C=C_L(A)$ and let $F$ be the Fitting subgroup of $C$.
Every abelian characteristic subgroup of $F$ is normal in $L$ and
centralizes $A$, so it lies in $A\le Z(C)$. In particular
$Z(F)\le A$ and $F$ has class at most two. Indeed, if its class
were $k\ge3$, the penultimate term $\gamma_{k-1}(F)$ of its lower
central series would be abelian and hence central in $C$.

Suppose $1\ne x\in L$ and $r=\rank(x-I)<d/3$. Each $[x,a]$
with $a\in A$ has rank at most $2r$ after subtraction of $I$,
so $x\in C$. For $u,v\in F$ the elements $x,x^u,x^v$ have
a common nonzero fixed vector. Hence $[x,u]$ and $[x,v]$
commute, since their commutator lies in $A$ and fixes this vector.

Let $z=[x,u]$. Since $v^x$ differs from $v$ by an element
commuting with $z$,
\[
 [z^x,v^x]=[z,v]^x=[z,v]=[z,v^x].
\]
Thus $z^xz^{-1}\in Z(F)$, and it fixes every common fixed
vector of $x,x^u$, so $z^x=z$.

By homogeneity $\F_q[A]$ is a field. Over it $z$ and $z^v=z[z,v]$
are linear and $[z,v]$ is scalar. If this scalar has order
$m$, conjugation by the powers of $v$ gives $m$ distinct
eigenvalues of $z$, each with eigenspace of $\F_q$-dimension
at least $d-2r>d/3$. Thus $m\le2$, so $z^2\in Z(F)$
and $z^2=1$. Now $(x^2)^u=(xz)^2=x^2$, whence
$x^2\in C_C(F)=Z(F)$ and $x^2=1$. Some $[z,v]$ is
nontrivial, since otherwise all $z$ and then $x$ would
be trivial. Thus $q$ is odd and $2(d-2r)\le d$.

A transvection has order equal to the characteristic,
so only $d=3$ remains. Again $[x,a]$ fixes a nonzero vector
for $a\in A$, so $x\in C$. Now $A$ preserves the centre of
$x$ and hence is scalar by homogeneity. Thus $C=L$ and
$F$ is nonabelian since $C_C(F)=Z(F)$. Two noncommuting
elements of $F$ commute modulo scalars, so their projective
images generate a self-centralizing group of order nine as in
Proposition~\ref{psl3}. This is the projective image of $F$,
since $F/A$ is abelian. Thus $3\mid q-1$ and $L/F$ embeds
in $\mathrm{SL}_2(3)$. Every transvection therefore maps to
its unique involution, with at most one lift per scalar coset.
\end{proof}

\begin{lemma}\label{four-trans}
Suppose $q\ge3$ and $H\le\mathrm{P}\Gamma\mathrm L_4(q)$ is solvable.
If every point is the centre of a transvection in $H$, then $H$
preserves a plane.
\end{lemma}
\begin{proof}
Let $J$ be the linear inverse image of $H\cap\PGL_4(q)$.
On any irreducible quotient of the natural $J$-module every point is
again a transvection centre. Indeed, take a vector representing the
point and a transvection centred on its span before taking the quotient.
Write $d$ for the quotient dimension. Clearly $d\ne1$. An imprimitive
action is impossible. A transvection preserving all blocks has centre
in one block, and one moving blocks must interchange two lines by
the rank condition. In the latter block system no coordinate line
can be a centre.

By Lemma~\ref{lem:primitive-space}, for $d=3,4$ there
are at most nine centres, fewer than $q^2+q+1$.
Every maximal proper $J$-submodule is therefore a plane. Two distinct
ones would be complementary, forcing all centres into their union.
The unique one is invariant under $H$.
\end{proof}

\begin{proposition}\label{psl4}
Both $\PSL_4(q)$ and $\mathrm{PSU}_4(q)$ satisfy \textup{$(*)$}.
\end{proposition}
\begin{proof}
At two the groups are $A_8$ and $\mathrm{PSp}_4(3)$, respectively.
Let $q\ge3$ and take $T,L,B_i$ as in \textup{$(*)$}.
For one or two prescribed objects we apply
Corollary~\ref{perfectlift} with perfect normal subgroup $E$.
The simple factors are covered by Propositions~\ref{psl2},
\ref{psl3}, \ref{prop:threeunitary} and~\ref{spfour}. Both socles
are nonalternating, so a cyclic centralizer suffices. Centralization
of a perfect group lifts to matrices, since the scalar discrepancies
give a linear character.

\smallskip\noindent
\emph{Lines.}
For a nonsingular line in $V$ let $K$ be its stabilizer in $L$.
Take $E=\Omega_5(q)$ on the
complement for odd $q$, and the stabilizer in $T$ for even $q$.
In even characteristic $E\cong\mathrm{Sp}_4(q)$ acts naturally
on the quotient of the perpendicular hyperplane by the line.
Indeed each symplectic map on the quotient lifts uniquely to
an isometry on the hyperplane fixing a chosen generator of the
line, by correcting the quadratic values of basis vectors along
that line. Witt's lemma extends this map, and the symmetry
interchanges the two extensions, exactly one of which lies
in $\Omega(V)$. The same argument works in dimension four.
Here traces exclude a nonidentity field part. For odd $q$ the
subgroup $\Omega_3(q)$ on a nondegenerate three-space has traces
$a^2-1$ there for all $a\in\F_q$, by the adjoint representation
of $\mathrm{SL}_2(q)$. For even $q$ use $\mathrm{Sp}_2(q)$ on a
symplectic plane in the quotient. By absolute irreducibility the
linear centralizer is projectively of order at most two. Indeed
for odd $q$ it acts by a scalar on the complement and, after
rescaling, by a sign on the line. For even $q$ normalize to fix a
generator of the line. The resulting isometry acts trivially on the
quotient and hence on the hyperplane itself by preservation of
the quadratic form. Only the identity and the symmetry in the
line fix this hyperplane pointwise.

For two entries $X$ with $q\ge4$ take opposite lines and let $K$ stabilize both.
Then $E=\Omega_4^\epsilon(q)$ on the complement of their span has
central quotient $\PSL_2(q^2)$ or $\PSL_2(q)^2$. Its natural module is absolutely
irreducible. The trace argument just used applies also in
dimension four, using the stabilizer of a nonsingular vector for even $q$.
After making the action on this complement trivial, the two lines
have inverse scalar actions. This again gives a cyclic radical.
The quotients $K/E$ in these cases are solvable by the descriptions
of the stabilizers in the two natural representations.

\smallskip\noindent
\emph{Points and hyperplanes.}
In the exterior square model for plus type the totally singular three-spaces correspond to
points and hyperplanes. Indeed a two-vector is singular precisely
when it is decomposable, and orthogonal decomposable two-vectors
give intersecting projective lines. Pairwise intersecting lines
are concurrent or coplanar, as is seen by taking two of them and
their span. The two families are interchanged by correlations.
A plane of the original four-space corresponds to $X$.

If an entry preserves a totally singular three-space, we may thus assume after duality that $B_1$ fixes a point. Then $L=TB_1$ consists
of collineations. If any further subgroup, say $B_2$, misses a
transvection centre, take that centre as the first point. Its
stabilizer $P$ has translation group $U$ disjoint from $B_2$.
Choose also $U\not\le B_3$ by core-freeness.
The action of $P$ on the projective quotient by the point has
kernel $R$ consisting of translations in $U=\F_q^3$ extended
by scalars. The image is almost simple with socle $\PSL_3(q)$.
By Proposition~\ref{psl3} and Theorem~\ref{reduction} the images
of $P\cap B_i$ give five regular orbits in the quotient. Lift
as in \eqref{spfour-rad}. The first entry forces transporters
into $P$, so the lifts remain inequivalent.

For each lift let $D_i=R\cap x_iB_ix_i^{-1}$ with $x_i\in P$.
In the affine action on $U$, the nontranslations in $D_i$
fix points in a single coset of $D_i\cap U$. Indeed each has
a unique fixed point, and on the quotient by $D_i\cap U$ the
induced group is abelian, with each nontranslation still
having a unique fixed coset. Thus $D_2$ has at most one such
point since $D_2\cap U=1$. Translate it outside the proper
coset for $D_3$, if both exist. This preserves the projected
tuple and gives $D_2\cap D_3=1$, making each lift regular.

Otherwise all four remaining subgroups preserve planes by
Lemma~\ref{four-trans}. These give four entries $X$, so only $q=3$ remains.

Take the four planes as in the $XXXX$ case of
Lemma~\ref{ternsix}. Only one nonidentity element of their
stabilizer lies in $Y$, and there are no correlations in $L$.
A point moved by this element gives a regular tuple of objects.
Its point stabilizer contains the image of $\mathrm{SL}_3(3)$,
so the fiber over that point has at least five elements for
the solvable entry. These lifts are inequivalent.

\smallskip\noindent
\emph{The remaining subgroups.}
Consider any entry $B$. If it preserves a nonzero proper subspace,
take the radical of the polar form there when nonzero. Its singular
vectors form a subspace of codimension at most one in this radical.
Thus we obtain a totally singular subspace or a nonsingular line.
For a nondegenerate subspace take the smaller of its dimension
and codimension. This gives a nonsingular line, $Z$, or in odd
characteristic two orthogonal three-spaces.

Suppose $B$ is irreducible with $B\cap T\ne1$. Choose a minimal nontrivial
$B$-normal subgroup in $B\cap T$ and denote its inverse image in
$\Omega_6^\epsilon(q)$ by $N$. The projective image is elementary
abelian of order prime to $p$, since otherwise the unique Sylow
$p$-subgroup of $N$ has a nonzero proper invariant fixed space.
In fact $N$ is abelian. Otherwise some $a,b\in N$ anticommute in odd characteristic,
with $a^2,b^2=\pm I$. Neither can square to $I$, as the other would
exchange its eigenspaces, giving determinant $-1$. Thus $a,b,ab$
all square to $-I$ and are skew-adjoint. For a nonsingular vector
$v$, the vectors $v,av,bv,abv$ are mutually orthogonal of equal
nonzero norm. Their span is invariant under $a,b$, so repeating
the argument in its two-dimensional complement gives a contradiction.

The simultaneous eigenspaces of $N$ over the algebraic closure
are permuted transitively by the lifts of $B$ together with Frobenius,
by descent and irreducibility. There is more than one character,
as the projective image is nontrivial. Only inverse characters pair.
Self-inverse characters give rational orthogonal summands of equal
dimension. If these are six lines, the transitive solvable action
is imprimitive since six is not a prime power. Group the lines
according to a block system. Thus we have two three-spaces or
three planes.

Otherwise there are one or three inverse pairs. Three pairs
give three orthogonal planes. Frobenius fixes them all or cycles
them since it commutes with the semilinear lifts on the algebraic
closure and together they act transitively. In the rational case
the planes are isometric by transitivity. The same holds for
the three planes obtained from self-inverse characters.

A single inverse pair gives complementary totally singular
three-spaces. We describe their unordered stabilizer $K$ in $L$,
also for the alternating form in Section~\ref{sec:spsix}.
For rational spaces take $E=\mathrm{SL}_3(q)$ acting naturally
and dually. Then $K/E$ is solvable, since one restriction and
the multiplier determine the other for linear maps fixing both
spaces. A centralizer element cannot interchange them, as the
natural and dual modules are inequivalent even on
$\mathrm{SL}_3(p)$ by the elementary matrices. Traces exclude
field parts, leaving only relative scalars. This case also
works at two.

For conjugate spaces $U,U^\sigma$ over $\F_{q^2}$, where
$\sigma$ is the $q$-power map, use the Hermitian form
\[
 h(v,w)=c(v,w^\sigma)\quad(v,w\in U).
\]
Take $c=1$ for a symmetric pairing, and $c^q=-c\ne0$ for an
alternating pairing. Extend each semilinear representative
to preserve $U$, choosing between the two extensions of its
field automorphism. Its restriction determines it by descent
and acts by a semilinear similarity of $h$. Conversely
$E=\mathrm{SU}_3(q)$ acting on $U$ and dually on $U^\sigma$
descends for $q\ge3$ and lies in $T$ by perfectness. It is
normal in $K$ with solvable quotient by the field, multiplier
and determinant maps. A centralizer element fixes the traces
on $U$. These generate $\F_{q^2}$ since $\mathrm{SU}_2(q)$ gives
all traces in $\F_q$ and $2\zeta+\zeta^{-2}\notin\F_q$ for
$\zeta$ of order $q+1$. Indeed the difference from its conjugate
is $(\zeta-\zeta^{-1})(2-\zeta-\zeta^{-1})$. Thus only conjugate
scalars remain, giving a cyclic centralizer.

For two orthogonal three-spaces, a unique fixed singular line
of a projection as in type $C$ gives $X$ if the summands are
preserved, and $D$ by taking its span with its mate if interchanged,
since the projecting subgroup is normal. This leaves exactly the
types needed for Lemma~\ref{sixmoment} besides $X,D,Z$ when $q\ge4$.

For $q=3$ two cases precede Lemma~\ref{ternsix}.
If $B\cap T=1$, then $|B|\le8$, and three more entries can
reduce the intersection to one by core-freeness. For three
conjugate planes the permutation image has order dividing three.
One restriction over $\F_{27}$ determines the kernel element
up to projective normalization, since the other restrictions
are its Frobenius conjugates. The direct maps form a cyclic
group modulo $\{\pm I\}$ when the multiplier is restricted to
$\mu=\pm1$. Indeed in split type they are
$\operatorname{diag}(a,\mu/a)$, giving $C_{13}\times C_2$,
and in minus type they lie in $\F_{27^2}^*$ before projection.
Avoid the direct part of the kernel using a second entry. The remaining order divides six, so two more entries
suffice. Otherwise Lemma~\ref{ternsix} applies.

\smallskip\noindent
\emph{Planes for $q\ge4$.}
By Lemma~\ref{sixmoment} we may assume at most two entries
satisfy its hypotheses.
At least three entries therefore have type $X,D,Z$, and at most one
has type $X$. We can give priority to a geometric type whenever
there is a choice.

For an entry of type $Z$ let $K$ stabilize its plane $W$.
As for two opposite lines, $E=\Omega(W^\perp)$ is perfect with
solvable quotient in $K$, and its projective centralizer acts
linearly and by scalars on $W^\perp$. Normalize this scalar to one.
Thus $R(K)$ acts by isometries supported on $W$.
The group $\mathrm O(W)$ is dihedral, so two more entries
suffice by \eqref{central-lift}.

We may therefore assume there are two entries $D$.
Choose opposite planes with complement $W$ and let $K$ stabilize both. Take $E=\mathrm{SL}_2(q)$ acting naturally
on the first plane, dually on the second and trivially on $W$.
Again $K/E$ is solvable. Centralizing $E$ excludes field
automorphisms by traces. Relative to the two planes and $W$,
elements of $R(K)$ therefore have representatives
\[
                  \operatorname{diag}(I_2,\mu I_2,C)
\]
where $C$ is a similarity of $W$ of multiplier $\mu$.
The displayed group embeds in the similarity group of $W$.
This has a subgroup of index two isomorphic to
$\F_q^\times\times\F_q^\times$ in the split case and to
$\F_{q^2}^\times$ in the anisotropic case, by using the two
singular lines or the norm form. Thus three further entries
suffice by \eqref{central-lift}.
\end{proof}

\section{Linear groups in dimension at least five}\label{sec:large-linear}

We prove that $M_T(H)<12/25$ for every solvable subgroup $H$
of $\Aut(T)$ when $T=\PSL_n(q)$ and $n\ge5$. By \eqref{holder}
the five subgroups may preserve unrelated flags.

We begin with a bound on the number of tuples of diagonal blocks
of a matrix with a large fixed space. We use two order estimates. A solvable
completely reducible linear group of degree $d$ over $\mathbb F_q$
has order at most $q^{9d/4}/24^{1/3}$ by \cite[Theorem~3.1(a)]{wolf}. Here the exponent in the cited theorem is less than $9/4$,
since $(48^3\cdot24)^4<9^{27}$. A solvable permutation group of degree $k\ge1$
has order at most $24^{(k-1)/3}$ by \cite[Theorem~3]{dixon}.

\begin{lemma}\label{lem:diagonal-count}
Let $B\le\mathrm{GL}_n(q)$ be solvable and choose a basis adapted
to a composition series of its natural module. The number of distinct
tuples of diagonal blocks of elements $x\in B$ with
$\operatorname{rank}(x-I)\le s$ is at most
\[
 \min\left\{q^{9n/4},
 \left((n+1)q^9+(n+1)^2q^{9/2}\right)^s\right\}.
\]
\end{lemma}
\begin{proof}
The image on the direct sum of the composition factors is completely
reducible, giving the first bound. The sum of the ranks of the
diagonal blocks of $x-I$ is at most $s$.
On each composition factor choose a direct sum decomposition into
blocks of imprimitivity of minimal dimension, allowing the whole
factor as a single block. The induced group of a block stabilizer on
its block is irreducible and primitive. Indeed, a proper invariant
subspace would yield a proper submodule by summing its translates,
and an invariant decomposition would refine the block system.
Identify the blocks of each factor by elements of its induced group.
The maps between blocks then belong to the corresponding primitive
linear group.

Let $m$ be the total rank of $x-I$ on the sums of the blocks
moved by the diagonal action. A cycle of $\ell\ge2$ blocks of
dimension $d$ contributes at least $(\ell-1)d$ to $m$, since a
fixed vector is determined by its component in one block. Thus
the moved blocks have total dimension at most $2m$. Of the blocks
preserved individually, at most $s-m$ have nonidentity restriction,
and their dimensions sum to at most $4(s-m)$ by
Lemma~\ref{lem:primitive-space}.

There are at most $(n+1)^{2m}(n+1)^{s-m}$ choices for these two
sets of blocks, by listing their indices in increasing order and
padding with zeros. For a fixed choice let $k$ denote the total
number of selected blocks and $e$ their total dimension. The possible
permutations on these blocks belong to a solvable permutation group,
obtained by restricting the setwise stabilizer of their union.
If $k>0$, the two order estimates give at most
$24^{(k-1)/3}24^{-k/3}q^{9e/4}\le q^{9e/4}$ choices for the
permutation and the linear maps together. This last bound also
holds for $k=0$. Since $e\le 2m+4(s-m)$, summing over $m$ gives
at most
\[
 \sum_{m=0}^s \bigl((n+1)^2 q^{9/2}\bigr)^m
                   \bigl((n+1) q^9\bigr)^{s-m}
 \le \bigl((n+1)^2 q^{9/2}+(n+1)q^9\bigr)^s .
 \qedhere
\]
\end{proof}

For a matrix $x\in\mathrm{GL}_n(q)$ write $s(x)$ for the
codimension of its largest eigenspace over an algebraic closure, and
let $D(x)$ be the codimension of its centralizer in the full matrix
algebra. If $a_j$ are the column lengths of the Jordan partitions,
taken separately for each eigenvalue, then
\[
 D(x)=n^2-\sum_j a_j^2\ge
 \max\{ns(x),2s(x)(n-s(x))\}.
\]
Indeed, two Jordan blocks of sizes $b,c$ for the same eigenvalue
contribute $\min(b,c)$ to the centralizer dimension. The largest
column has length $n-s(x)$ and the others sum to $s(x)$.

\begin{lemma}\label{lem:upper-lifts}
Fix a decomposition into diagonal blocks and prescribe the matrix
on each diagonal block. If $x$ is semisimple or unipotent, the
number of block upper triangular matrices with these diagonal blocks
in the $\mathrm{GL}_n(q)$-class of $x$ is at most
$q^{D(x)/2} n^{s(x)}$.
\end{lemma}
\begin{proof}
For semisimple $x$, every extension of the prescribed diagonal
modules giving a semisimple module splits. When joining diagonal
parts $A,B$ of dimensions $u,v$, respectively, the upper right block
therefore lies in the image of $Y\mapsto AY-YB$. If the kernel has
dimension $h$, there are $q^{uv-h}$ choices. The two spaces of
intertwining maps have the same dimension $h$, as is seen after
extending scalars. Consequently
$D(A\oplus B)=D(A)+D(B)+2(uv-h)$.
Thus for diagonal blocks $A_i$ the count is
$q^{(D(x)-\sum_i D(A_i))/2}$.

For unipotent $x$, triangularize each prescribed diagonal block
separately, then allow all upper unitriangular matrices of the given
type. Subtract $I$. As the leading principal submatrix grows by
one row and column, the Jordan partition gains a box. Suppose the
old nilpotent matrix $N$ has size $a$ and the new box belongs to
column $j$, previously of length $b_j$. If $v$ is the added column
above the diagonal, then $N^{j-1}v\in\operatorname{im}N^j$,
since adjoining the box does not change the rank of the $j$th
power. This condition has codimension
$\operatorname{rank}N^{j-1}-\operatorname{rank}N^j=b_j$.
Thus there are at most $q^{a-b_j}$ choices, and $D$ increases by
$2(a-b_j)$. Each chain of partitions contributes at most $q^{D(x)/2}$
matrices. The chains correspond to standard tableaux of the final
shape. There are $s(x)$ boxes outside the first column, and the
entries in them determine the tableau. This gives the asserted bound.
\end{proof}

\begin{proposition}\label{nextlinear}
Let $T=\PSL_n(q)$ with $n\ge13$. Then $M_T(H)<9/50$
for every solvable $H\le\Aut(T)$, and $T$ satisfies $(*)$.
\end{proposition}

\begin{proof}
Write $P=\PGL_n(q)$
and let $B$ be the full linear inverse image of $H\cap P$ for a
solvable $H\le\mathrm{Aut}(T)$. Use a composition flag for $B$,
and let $J\le\mathrm{GL}_d(q)$ denote any one of its irreducible
diagonal images. We may enlarge the set of diagonal tuples to the
product of these groups.

We estimate $M_T(H)$ as defined in Section~\ref{count}. A union
of $T$-classes of size at least $l$ meeting $H$ in at most $h$
elements altogether contributes at most $h^5/l^4$.
For a $P$-class in $P$ choose a single linear class of lifts. Its
intersection with $B$ maps onto the relevant intersection with $H$,
since $B$ contains all scalar lifts. The projective elements of
prime order lift to unipotent or semisimple matrices according as
their order is or is not the characteristic.

\smallskip\noindent
\emph{Rank one.}
For a prescribed characteristic polynomial, the number of matrices
in $J$ with $\operatorname{rank}(x-I)=1$ is at most
$q^{2d-2}/(1-1/q)$. Indeed, write $x=I+uv^{\mathsf T}$ and
prescribe $v^{\mathsf T}u$, allowing for $q-1$ equivalent choices.
For $d\ge5$ the proof of Lemma~\ref{lem:diagonal-count} improves
this to
\[
                 (d/2)q^6+\binom d2(q-1).
\]
Indeed the rank is contributed either by one primitive block of
dimension $e\le4$, giving at most $(d/e)2q^{2e-2}$ choices, or
by interchanging two one-dimensional blocks with reciprocal scalars.

\smallskip\noindent
\emph{Unipotent classes.}
For a partition $\mu$ of $d$ let $C_\mu$ be the corresponding
unipotent class, $f_\mu$ its number of standard tableaux and
$K_\mu$ the number of upper unitriangular matrices in $C_\mu$.
Write $a=d-\mu'_1$ and $D_\mu=d^2-\sum_i(\mu'_i)^2$. Then
\[
 f_\mu(1-1/q)^a q^{D_\mu/2}\le K_\mu\le f_\mu q^{D_\mu/2}.
\]
Indeed in the column argument of Lemma~\ref{lem:upper-lifts},
for a nilpotent matrix of size $l$ with column lengths $b_i$,
the number of choices adding a box in column $j$ is
$q^{l-b_j}-q^{l-b_{j-1}}$, with the second term zero for $j=1$.
The second term excludes the preceding column condition, since
$\{v:N^{j-1}v\in\operatorname{im}N^j\}
=\operatorname{im}N+\ker N^{j-1}$.
Every admissible step with $j>1$ has $b_{j-1}>b_j$.

The weight $w_\mu=|J\cap C_\mu|/K_\mu$ satisfies
\[
          w_\mu\le q^{2a+d/4},\qquad w_\mu\le q^3\quad(a=1).
\]
For $a=0$ the weight is one. For $a=1$, counting the last nonzero
row of the rank-one part gives
$K_\mu=(d-1)q^{d-1}-(q^{d-1}-1)/(q-1)$.
The exact numerator bound $(q^d-1)(q^{d-1}-1)/(q-1)$ for $d=2,3,4$
gives the assertions directly (for $d=3$ separate $q=2$).
For $d\ge5$ use the improved rank-one estimate above and
$K_\mu\ge(d-2)q^{d-1}$.
If $a\ge2$, \cite[Theorem~3.1(a)]{wolf} and $(1-1/q)^{-a}/24^{1/3}\le q^{a-1}$ give
\[
 w_\mu\le q^{9d/4-\max(da/2,a(d-a))+a-1}/f_\mu .
\]
For $a\ge3$ this suffices since
$2d-\max(da/2,a(d-a))\le a+1$. For $a=2$ and $d\ge4$ use
$f_\mu\ge2$ and $(1-1/q)^{-2}/24^{1/3}\le2$ in the original
estimate. For $d=3$ the displayed bound already suffices.

Now fix a global unipotent class $C_\lambda$ of support $s$.
The number of upper block extensions of any prescribed tuple of
diagonal matrices of types $\mu_i$ is constant on the product of
their classes, by diagonal conjugation. Thus the count for this
tuple of types is bounded by the count with all diagonal matrices
upper unitriangular times $\prod_i w_{\mu_i}$. To sum over all
types, it suffices to use the maximum of these products, since the upper
unitriangular matrices obtained from distinct types are disjoint.
As the sum of the diagonal ranks is at most $s$, we obtain
\[
          |B\cap C_\lambda|\le f_\lambda q^{D_\lambda/2+u_s},
 \qquad u_1=3,\quad u_s=2s+n/4\quad(s\ge2).
\]

A unipotent class projects injectively. Every resulting $T$-class
has size at least $q^{D_\lambda}/2$ if $2s<n$ and
$q^{D_\lambda}/(2(q-1))$ otherwise. In fact the commuting algebra
maps onto the endomorphisms of the space of the size-one Jordan
summands, of dimension $m\ge n-2s$, by its action on
$\ker(x-I)/(\ker(x-I)\cap\operatorname{im}(x-I))$.
If $m>0$, its units therefore have proportion at most
$\prod_{j=1}^m(1-q^{-j})$, and determinants of the centralizer
cover the multiplicative group. The same proportion bound with
$m=1$ always holds by using the corresponding quotient for a
largest block size $l$, namely $\operatorname{im}(x-I)^{l-1}$.
Dividing the general linear order by this bound leaves a product
at least $1-1/(q^m(q-1))$. In particular for $q=2$ each class
has size at least $2^{D_\lambda}(1-2^{-\max(n-2s,1)})$.
Double this last bound when $2s<n$. Indeed only involutions
occur, and the size-one and size-two summands are both present.
The two matrix algebra quotients are independent since we can
act separately on the two multiplicity spaces. Requiring a unit
on the second space reduces the bound by a further factor of at least two.

\smallskip\noindent
\emph{Semisimple classes.}
Give a semisimple diagonal block $y$ in $J$ weight $q^{-D(y)/2}$.
The total weight is at most $q^{3d/2}$. This is immediate for
$d=1,2$ by separating scalars and using $|\GL_2(q)|<q^4-q^3$.
For $d\ge4$ use $q-1+q^{5d/4+1}/24^{1/3}$, since $D(y)\ge2d-2$
off the scalars. For $d=3$ a spectrum with exactly two roots is rational,
since their multiplicities differ.
Given the repeated root and the other root, choose the simple
eigenline and a complementary plane. Including scalars, the weight
for at most two roots is at most
\[
 q-1+(q-1)(q-2)(q^2+q+1)<q^4.
\]
Three distinct roots contribute at most $q^{15/4}/24^{1/3}$
by the order bound, giving the assertion.

Among blocks with
$\rank(y-I)=a$, the total weight is at most
\[
 V_q(d,0)=1,\qquad V_q(d,1)=q^{\min(4,d)},\qquad
 V_q(d,a)=q^{2a+\lceil d/4\rceil}\quad(a\ge2).
\]
Indeed, in rank one multiply the preceding count per polynomial
by $(q-2)q^{1-d}$, so we may take $V_2(d,1)=0$.
For $a\ge2$ use Wolf's bound and
$9d/4-D(y)/2\le9d/4-a(d-a)\le2a+d/4$.

If $2s<n$, the largest eigenspace is unique, so its eigenvalue
is rational and can be scaled to one. The diagonal ranks then sum
to $s$ by splitting. Summing over the rank on the first block gives
a bound for the total product weight, with $W_q(n,0)=1$ and
$W_q(n,s)=0$ for $s>n$,
\[
 W_q(n,s)=\max_{1\le d\le n}\sum_{a=0}^{\min(d,s)}
 V_q(d,a)W_q(n-d,s-a).
\]
For each semisimple $T$-class $C$ of support $s$ write $D_C$ for $D$ on its lifts.
By Lemma~\ref{lem:upper-lifts} each diagonal tuple determines
the polynomial and contributes at most its product weight to
\[
 \sum_C q^{-D_C/2}|H\cap C|\le q^{3n/2}.
\]
For $2s<n$ the sum is also at most $W_q(n,s)$.
For $s<n/2$ the scalar normalization makes
projection injective and the centralizer realizes every determinant.
Thus the $T$-class size is at least $q^D/4$. For larger supports
it is at least $q^D/(4(q-1)^2)\ge q^{D-3}$, and for $q=2$ the
first bound still holds.

Here $|\GL_n(q)|>q^{n^2}/4$, projection reduces a linear class
size by a factor of at most $q-1$, and $[P:T]\le q-1$. The order estimate follows by taking the
first two factors of $\prod_{j=1}^n(1-q^{-j})$ separately and
bounding the remaining product below by $1-\sum_{j\ge3}q^{-j}$.

\smallskip\noindent
\emph{Field automorphisms.}
Let $\sigma$ have prime order $r$ and fixed field of size
$q_0=q^{1/r}$. Write $b=1-1/r$. A lift $X$ of a prime order
element in $P\sigma$ satisfies $X^r=cI$, with $c$ fixed by
$\sigma$. The norm allows us to scale to $X^r=1$.
Such an $X$ acts as $\sigma$ in a suitable basis. Indeed the
images of $1+X+\cdots+X^{r-1}$ span the space over $\F_q$.
Otherwise applying a nonzero annihilating functional to the
images of all scalar multiples of each vector contradicts
independence of the field automorphisms. These images consist
of fixed vectors. Hence the linear centralizer is $\GL_n(q_0)$,
giving $T$-class size at least $q^{bn^2-3}$ after projection
and splitting.

The socle series of the natural $B$-module is preserved by its
semilinear normalizer. Fix the normalized actions on the successive
quotients of dimensions $d_i$. There are exactly
$q^{b(n^2-\sum_i d_i^2)/2}$ completions in the full flag stabilizer.
Indeed fixed bases of these quotients lift to a fixed basis adapted
to the flag, by the same descent on each subspace and dimension
over the fixed field. Thus the upper unitriangular block group
acts transitively by conjugation, with stabilizer its counterpart
over $\F_{q_0}$.
The unnormalized lifts in $H$ form a coset of $B$ when nonempty.
On each completely reducible quotient they give at most
$q^{\min(d_i^2,9d_i/4)}$ choices. Since
$\min(d^2,9d/4)-bd^2/2\le3d/2$, there are at most
$q^{bn^2/2+3n/2}$ normalized lifts in $H$.

\smallskip\noindent
\emph{Graph and graph-field automorphisms.}
Let $\tau$ act by inverse transpose followed by a field automorphism
$\sigma$ with $\sigma^2=1$, possibly the identity.
Prime order elements in $P\tau$ are involutions. Writing
$Y^*= (Y^\sigma)^{\mathsf T}$, their matrix representatives
$A$ satisfy $A=cA^*$ for some nonzero scalar $c$.
A lift $Y$ of a projective centralizer element satisfies
$YAY^*=bA$. For each $b$, once the first $j-1$ independent rows
of $Y$ are fixed, the first $j-1$ entries of row $j$ of this
identity impose $j-1$ independent linear conditions on row $j$ of
$Y$. Hence each $T$-class has size at least
$q^{n(n-1)/2}/(4(q-1)^2)\ge q^{n(n-1)/2-3}$.

In a basis adapted to a composition series for $B$, the matrices
representing $H\cap P\tau$ form a coset $B A_0$ when nonempty.
Fix $c$. Fill rows from bottom to top. The entries of row $j$
in columns greater than $j$ are then forced by $A=cA^*$.
For a diagonal block occupying rows $u+1,\ldots,v$, row $j$
of $A$ lies in an affine space of dimension at most $n-v$
if we prescribe this block of the factor in $B$, and at most
$n-u$ otherwise. Taking the better estimate on each block,
define $g_0=0$ and
\[
 g_v=\max_{0\le u<v}\left(g_u+\min\left\{
 \sum_{i=u+1}^v\min(i,n-u),\quad
 \frac{9(v-u)}4+\sum_{i=u+1}^v\min(i,n-v)\right\}\right).
\]
There are at most $q^{g_n+1}$ lifts and
$g_n\le9n/4+\sum_{i=1}^n\min(i,n-i)\le9n/4+n^2/4$.
The description of $\Aut(T)$ in \cite[Chapter~2]{kl} leaves no further
prime order elements. Allowing $q^2$ outer cosets, the combined
outer contribution is at most
\[
 q^{19+\max\{\lceil 5g_n\rceil-2n(n-1),
                    \lceil-3n^2/4+15n/2\rceil\}},
\]
where we have allowed an extra factor $q$ in the field count.

\smallskip\noindent
\emph{Summing the estimates.}
For support $s$ there are at most $2^s$ unipotent types by
deleting the first column, and at most $q^s$ semisimple types if
$2s<n$, or $q^n$ otherwise, by counting characteristic polynomials.
In particular $2q^{2s}$ types suffice.

For $n\ge32$ both intersection bounds are at most
$q^{D/2+3s+n/4}n^s$. Indeed $f_\lambda\le n^s$ and in the
semisimple recurrence the unrounded weights are at most
$q^{3a+d/4}$, including rank one. There are at most
$\binom ns$ rank allocations, by selecting initial segments of
the blocks. For $2s\ge n$ use $3n/2\le3s+n/4$ instead.
At $s=1$ replace $3s+n/4$ by $4$. Since $n\le q^{5n/32}$,
the contribution at $s\ge2$ is at most $q$ to the power
\[
 13+5n/4+(17+25n/32)s-\tfrac32\max\{ns,2s(n-s)\}.
\]
This is at most $-n$ at $2$ and $n/2$, hence throughout by
convexity up to $n/2$ and decrease thereafter. At one the exponent
is at most $35+25n/32-3(n-1)\le -n$. The outer bound is also
at most $q^{-n}$, giving $M_T(H)\le n q^{-n}$.

For $13\le n\le31$, \texttt{wide37.py} sums the unipotent bounds
by partitions and the semisimple bounds by support, using
$D\ge\max(ns,2s(n-s))$ and the better weight bound at each support.
Since $\sum x_i^5\le(\sum x_i)^5$ for $x_i\ge0$, we use the fifth
power of the total semisimple weight at support $s$ with the
factor $q^{-3\max(ns,2s(n-s))/2}$ and the class factors below. Round the exponents of the fifth powers upwards.
For the inverse fourth power of the unipotent class size use
the displayed estimate at two, and for $q\ge3$ allow a factor
$q^4$ if $2s<n$ and $q^6$ otherwise in addition to $q^{-4D}$.
For semisimple classes allow $q^8$ if $2s<n$ or $q=2$, and
$q^{12}$ otherwise. The resulting sums including the outer term
are below $0.178$ at two and $0.043$ at three.
For $q\ge3$ it suffices to evaluate at $3$. Indeed with
$z=\log_3 q$ one has $W_q(n,s)\le W_3(n,s)^z$ by induction using
$\sum a_i^z\le(\sum a_i)^z$ for nonnegative terms.
The same comparison holds for the whole sum, including integer
multiplicities. Thus $M_T(H)<9/50$ throughout. Since
$|T\cap H|\le q^{n(n-1)/2+9n/4}$, $\lvert T\rvert\ge q^{n^2-3}$ and $|\Aut(T)|\le q^{n^2+2}$, equations~\eqref{holder} and \eqref{number} give more
than five regular orbits even with success probability $1/2$.
\end{proof}

\subsection*{The remaining linear groups}
We need the following small-dimensional bounds also for the
groups preserving forms.

\begin{lemma}\label{orders56}
For $1\le d\le6$ let
\[
 (b_1,\ldots,b_6)=(1,2,6,24,20,72),\qquad
 (c_1,\ldots,c_6)=(1,24,216,1152,3000,5184).
\]
Define
\[
 P_d(q)=\max_{\substack{fe\mid d\\ \operatorname{rad}(e)\mid q^f-1}}
             f(q^f-1)c_e,\qquad
 J_d(q)=\max_{a\mid d} b_{d/a}P_a(q)^{d/a},
\]
where $\operatorname{rad}(e)$ is the product of the distinct prime
divisors of $e$. Omit $a=1$ from the second maximum when $q=2$ and
$d>1$. A solvable irreducible subgroup of $\GL_d(q)$ has order at
most $J_d(q)$, and at most $P_d(q)$ if primitive.
\end{lemma}
\begin{proof}
A solvable transitive group of degree $k\le6$ has order at most $b_k$.
Indeed in degree five it normalizes a regular cyclic group, and in
degree six it is imprimitive, since the degree of a solvable primitive
group is a prime power. In degree six the same bound holds for
intransitive groups by taking products on the orbits. Applying this
to a system of primitive blocks gives the second maximum. A system
of lines over $\F_2$ would give a fixed vector.

For a primitive group $L$, take $A,C,F$ from
Lemma~\ref{lem:primitive-space}. The algebra $\F_q[A]$ is a field
of order $q^f$ for some $f\mid d$, and $[L:C]\mid f$. Also
$A=Z(F)$, since $A\le Z(C)$ and $Z(F)\le A$.
For a Sylow $r$-subgroup of $F/A$ of exponent $r^u>1$, the preimage
in $F$ of its subgroup of $r^{u-1}$th powers is characteristic.
If $u>1$ this preimage is abelian by the commutator identities in
a group of class at most two, contradicting maximality of $A$.
Thus the Sylow subgroups of $F/A$ are elementary abelian. The
commutator on each is a nonsingular alternating pairing into the
subgroup of order $r$ of $A$, so its dimension is $2a_r$, say.
Write $e=\prod_r r^{a_r}$.

After extending scalars from $\F_{q^f}$ to its algebraic closure,
every irreducible constituent for $F$ has degree $e$. Indeed $F$ has order prime to the
characteristic and its center acts by the given faithful scalars.
On any such constituent the images of
representatives for $F/A$ are eigenvectors for conjugation by $F$
with distinct characters by nonsingularity of the pairing. They
are independent and span the full matrix algebra by irreducibility.
It follows that $ef\mid d$.

The group $C/F$ embeds in $\prod_r\mathrm{Sp}_{2a_r}(r)$.
Indeed every automorphism induced by $C$ acting trivially on
$F/A$ differs from the identity by a homomorphism $F/A\to A$.
All these homomorphisms arise by inner automorphisms by the same
pairing, and $C_C(F)\le F$. Using
$\mathrm{Sp}_4(2)\cong S_6$ and
$|\mathrm{Sp}_2(r)|=r(r^2-1)$ gives $[C:A]\le c_e$.
Since $|A|\mid q^f-1$, the primitive bound follows.

In any degree, $e=1$ forces $f=d$ and $L\le\Gamma\mathrm L_1(q^d)$.
Indeed $C=F=A$ acts by scalars over $E=\F_{q^f}$. If $gC$
generates $L/C$ of order $k$, then $g^k$ is a scalar fixed by
the field part of $g$. Surjectivity of the norm gives $b\in E^*$
with $(bg)^k=1$. For $v\ne0$,
$\sum_{i=0}^{k-1}(bg)^i(av)$ is nonzero for some $a\in E$
by independence of the distinct field automorphisms.
This fixed vector of $bg$ spans an $L$-invariant $E$-line.
\end{proof}

For $q\ge Q\ge2$, define
$P_d^*(Q)$ and $J_d^*(Q)$ by the same maxima, omitting the
condition on $\operatorname{rad}(e)$ and replacing $q^f-1$ by
$Q^f$. Then $J_d(q)\le J_d^*(Q)^{\log_Q q}$ by termwise
comparison, and similarly for $P_d$.

\begin{proposition}\label{linear2}
Let $T=\PSL_n(q)$ with $n\ge5$. Then $M_T(H)<12/25$
for every solvable $H\le\Aut(T)$, and $T$ satisfies $(*)$.
\end{proposition}

\begin{proof}
In view of Proposition~\ref{nextlinear} we need only treat
$5\le n\le12$. Retain the notation $P,H,B,J$ of that proof and define
\[
 \phi_d(q)=\prod_{j=1}^d(1-q^{-j}),\qquad
 R_d=\left\lfloor q^{9d/4}/24^{1/3}\right\rfloor .
\]
Let $U_d=\min(R_d,J_d(q))$ for $d\le6$ and $U_d=R_d$
otherwise.

\smallskip\noindent
\emph{Rank one in a diagonal group.}
Let $L_e=(q^e-1)/(q-1)$. On a primitive block of dimension $e$
we use $L_e(q^{e-1}-1)$ for the number of transvections if $e\le3$
and zero otherwise. For a prescribed nontrivial eigenvalue of
a semisimple rank-one perturbation of $I$, use $L_eq^{e-1}$ for
$e\le3$, $L_4$ for $e=4$, and zero otherwise.
Indeed, prescribing the image line of the perturbation leaves one
linear condition on its defining functional. In degree four two
distinct choices on the same line would have a transvection as
quotient. The remaining exclusions follow from
Lemma~\ref{lem:primitive-space}. Denote the relevant bound by $r_e$.
For $J$ of degree $d$ we therefore use
\[
     \max_{e\mid d}(d/e)r_e+\binom d2(q-1),
\]
where the last term allows a transposition of two lines, as in
Proposition~\ref{nextlinear}.

For $q=2$ we use $3\lfloor d/2\rfloor$ for transvections.
A system of lines would make the action a permutation action
with a fixed vector. By Lemma~\ref{lem:primitive-space}
a transvection can therefore arise only in a single
block of degree two.

\smallskip\noindent
\emph{Unipotent elements.}
Write $R(a,d,k)$ for the number of $a$ by $d$ matrices
of rank $k$. By factoring through a space of dimension $k$,
\[
 R(a,d,k)=\prod_{i=0}^{k-1}
 \frac{(q^a-q^i)(q^d-q^i)}{q^k-q^i}.
\]

After subtraction of the identity, a typical extension has the form
\[
 N=\begin{pmatrix} A&C\\0&B\end{pmatrix},
\]
where $A,B$ are nilpotent of sizes $a,d$ and ranks $i,j$.
Fix $A,B$. For $\rank N=i+j+k$ the number of choices for $C$ is
\[
 q^{aj+di-uij}R(a-ui,d-uj,k),
\]
where $u=1$ for unrestricted extensions and $u=2$ if we require
$N^2=0$ and have $A^2=B^2=0$. Indeed, $k$ is the rank of the
map induced by $C$ from $\ker B$ to $\F_q^a/\operatorname{im}A$,
giving the first formula. In the second case $AC=-CB$.
Choose the images under $C$ of the $j$ generators of the
length-two chains of $B$ arbitrarily. The images of their
partners are forced. The $d-2j$ remaining basis vectors must map
into $\ker A$, and their images modulo $\operatorname{im}A$
must have rank $k$. Each such image has $q^i$ lifts, proving
the second formula.

Write $Y_d(0)=1$ and $Y_d(j)=U_d/(q-1)$ for $j>0$,
taking the minimum with the transvection estimate when $j=1$.
Indeed all scalars occur and a projective element has at most
one unipotent lift. Starting with $F_u(0,0)=1$, define
\[
 F_u(n,s)=\max_{\substack{a+d=n\\d>0}}\sum_{i+j+k=s}
 F_u(a,i)Y_d(j)q^{aj+di-uij}R(a-ui,d-uj,k).
\]
Here $0\le j\le\min(d-1,\lfloor d/u\rfloor)$ and impossible
ranks contribute zero. Splitting off the last composition factor
shows that this bounds the count of rank $s$ after subtracting
the identity, with the square-zero condition for $u=2$.
For a nontrivial partition $\lambda$ use $s=n-\lambda'_1$
and $u=2$ if $\lambda_1=2$, otherwise $u=1$. Omit parts larger
than the characteristic in characteristics two and three for $q<16$.

Let $m_j$ be the number of parts of size $j$ in $\lambda$, and
$g=\gcd\{j:m_j>0\}$. A lower bound on each $T$-class size is
\[
 \frac{q^{D_\lambda}\phi_n(q)}
      {\gcd(q-1,g)\prod_j\phi_{m_j}(q)} .
\]
Indeed, for nilpotent part $N$, the commuting algebra maps onto
the product of the endomorphism algebras on
$\ker N^j/(\ker N^{j-1}+N\ker N^{j+1})$, by acting independently
on the multiplicity spaces of the Jordan blocks. Units map to
units, and scaling individual blocks realizes all $g$th powers
as determinants.

\smallskip\noindent
\emph{Semisimple elements.}
Describe the distinct irreducible factors of the characteristic
polynomial by a list $b=((e_i,a_i))$ of their degrees and
multiplicities. Set
\[
 d=\sum_i e_i a_i,\quad
 p=(d^2-\sum_i e_i a_i^2)/2,\quad
 f=\prod_i\phi_{a_i}(q^{e_i}),\quad
 c=\gcd\bigl(q-1,\ \sum_{i:a_i=j} e_i\ (j\ge1)\bigr).
\]
The general linear class has size $q^{2p}\phi_d(q)/f$ by the
centralizer formula. Its projective image has at least this size
divided by $c$, since scalars preserving the polynomial act freely
on the distinct eigenvalues of each multiplicity. The centralizer
realizes all determinants by the field norm, so this image is a
single special linear orbit.

For a fixed polynomial the diagonal weight is at most
\[
 u(b)=\min\{q^p\phi_d(q)/f,\ cU_d/((q-1)q^p)\}.
\]
Here each projective element admits at most $c$ lifts with that
polynomial. Use weight one for a scalar. For two linear factors
with multiplicities $d-1,1$, normalize the first eigenvalue to
one and also take the minimum with the preceding rank-one bound
divided by $q^p$. To sum the diagonal products set $W(\varnothing)=1$
and use
\[
 W(b)=\max_{1\le k\le d}\ \sum_{\sum_i e_i z_i=k}
        u((e_i,z_i)_i)\,W((e_i,a_i-z_i)_i).
\]
Here $0\le z_i\le a_i$, and zero multiplicities are discarded.
This allocates the labeled factors to the first block and then
to the remaining blocks. Thus for $d=n$ an intersection bound
is $q^pW(b)$ by the semisimple splitting argument of
Lemma~\ref{lem:upper-lifts}. We omit the scalar case.
If $N_e$ counts degree $e$ monic irreducibles with nonzero
constant term, then $\sum_{e\mid k} eN_e=q^k-1$.
For each degree choose the distinct factors in order, dividing
by the factorial of the number of occurrences of each identical
pair $(e,a)$. Multiply this polynomial count by $c/(q-1)$ to
bound the number of projective classes.
When $q=3$, a quadratic factor forces the polynomial to be
a power of $t^2+1$. Indeed the image of a quadratic root in
$\F_9^*/\F_3^*$ has nontrivial order dividing the projective
prime order, which is therefore two. The lift must square
to $-I$, since an involution over $\F_3$ splits. Thus we count
just one polynomial in this case.

\smallskip\noindent
\emph{Field automorphisms.}
Fix a field automorphism of prime order $r$, and define
$q_0=q^{1/r}$, $b=1-1/r$, $k=(q-1)/(q_0-1)$, $g=\gcd(n,k)$.
Normalize semilinear lifts to have $r$th power one by surjectivity
of the norm. Each projective element then has $k$ lifts.
All such lifts are linearly conjugate by descent, with centralizer
$\GL_n(q_0)$. Thus the projective class has size $S/k$, where
$S=q^{bn^2}\phi_n(q)/\phi_n(q_0)$, and splits into at most $g$
special linear orbits, since centralizer determinants on lifting
contain $\F_{q_0}^*$ and all $n$th powers.

Write $u=q/q_0$. On a socle layer of dimension $d$, descent
and complete reducibility bound the normalized choices by
\[
 A_d=\min\{R_d,u^{d^2}\phi_d(q)/\phi_d(q_0)\}.
\]
For $d\le6$ take
also the minimum with
\[
 \frac{R'_d}{q_0-1},\qquad
 R'_d=\max_{\sum d_i=d}\prod_i J_{d_i}(q).
\]
Indeed the induced coset contains full scalar orbits of matrices,
and normalization leaves $k$ lifts in each such orbit. By the
flag count of Proposition~\ref{nextlinear} there are at most
\[
 h=\max_{\sum d_i=n} u^{(n^2-\sum_i d_i^2)/2}\prod_i A_{d_i}
\]
normalized lifts. The contribution is at most $h^5g^4/(kS^4)$.

For $r\ge3$ we have $q\ge8$, $u\ge q_0^2$ and
$A_d\le 2^d u^{d(d+1)/2}$. For $d\ge7$ this follows from
$q^{9d/4}\le u^{27d/8}$. For $d\le6$, Lemma~\ref{orders56}
gives $R'_d\le a_d q^d$ with $(a_d)=(1,3,6,24,24,162)$,
by evaluating the starred bounds divided by $q^d$ at eight
(all exponents are nonpositive). Now
$a_d q_0^{2d-d^2}/(q_0-1)\le2^d$.
Since $S\ge u^{n^2}$ and $k\ge u$, the total over these cosets
is at most
\[
 q\,2^{5n}n^4(q^{2/3})^{-(3n-5)n/2-1}<1/1000,
\]
with maximum at $n=5$, $q=8$.

\smallskip\noindent
\emph{Graph involutions.}
For an involution represented by $A\tau$ as in
Proposition~\ref{nextlinear}, use $A^{-1}$ as the matrix
of a form. Up to scalars the forms are alternating, Hermitian,
or symmetric nonalternating, indexed respectively by $t=-1,0,1$.
In the Hermitian case scalar normalization follows from the
cyclicity of $\mathbb F_q^*$. Define $v=\sqrt q-1$ in this case
and $v=q-1$ otherwise. Each projective point of the given type
has $v$ form representatives. A class size lower bound is
\[
    q^{n(n+t)/2}\phi_n(q)/(a_t v\gcd(n,q-1)),\qquad
    a_{-1}=1,\quad a_0=a_1=2 .
\]
Indeed the similitude group has order at most $v$ times the
isometry group, whose order is at most $a_t q^{n(n-t)/2}$
by the classical order formulas \cite{kl}. For a nonalternating
symmetric form in even characteristic the isometries fix the
vector representing the linear functional $x\mapsto\sqrt{(x,x)}$.
If this vector is nonsingular, restrict to its symplectic
complement. Otherwise use its perpendicular modulo its span,
which is symplectic of dimension $n-2$. The kernel has order at
most $q^{n-1}$, since the image of one vector pairing to one
with the fixed vector determines it by preservation of pairings.

All these forms in one coset of $H\cap P$ differ by a factor
in $B$ on the right. Their adjoints preserve $B$, since $A\tau$
normalizes $H\cap P$. Thus perpendiculars of $B$-invariant
subspaces are invariant and independent of the chosen form.
Choose a maximal $B$-invariant totally isotropic subspace of
dimension $m$, a composition flag in it with steps $d_i$, and
the perpendicular flag. The middle quotient of dimension $w=n-2m$
has no nonzero invariant totally isotropic subspace. It is
an orthogonal sum of irreducible submodules of dimensions $e_j$:
the radical of any irreducible submodule is invariant, hence
zero, and one can continue on its perpendicular. This decomposition
works for every form, and the $e_j$ are even if $t=-1$.

An upper bound on the form count is
\[
 h=q^{m(m+t)/2+mw+(m^2-\sum_i d_i^2)/2}
 \prod_i\min\{|\mathrm{GL}_{d_i}(q)|,U_{d_i}\}
 \prod_j\min\{q^{e_j(e_j+t)/2},U_{e_j}\}.
\]
Indeed each perfect pairing of opposite flag factors varies
by the induced group on one irreducible factor, and the same
holds for each middle restriction. The free entries are a
form on the last $m$ coordinates, their pairings with the middle,
and the strictly triangular blocks in the pairing of the first
and last $m$ coordinates. The other entries are determined by
symmetry or vanish. Maximizing over the indicated partitions
we obtain a contribution at most
\[
 h^5\bigl(a_t\gcd(n,q-1)/\phi_n(q)\bigr)^4/
       (v q^{2n(n+t)}).
\]

For an alternating middle summand of dimension six over $\F_3$
we further bound its factor by $6q^9$. Indeed, on this summand
a primitive group has order at most $4368$. For systems of two
or six primitive blocks the bounds are $2\cdot78^2$ and
$72\cdot2^6$, respectively. These are all less than $6q^9$.

Suppose the induced group permutes three planes in a direct sum
decomposition. Fix one alternating form matrix $D$ arising in
the coset. All other matrices have the form $Dg$ with $g$ in this induced group.
For a fixed permutation of the planes the first four columns of
$g$ in an adapted basis have at most $q^8$ possibilities. These
determine the first four columns of $Dg$ and hence, by alternation,
the first four rows. The remaining alternating block of size two
has one free entry. Summing over the six permutations proves
the claim.

\smallskip\noindent
\emph{Verification.}
The rational sums in \texttt{linear.py}, excluding the odd order
field cosets, are below $0.475,0.473,0.009$ for $n=5$, $n=6$
and $7\le n\le12$, respectively.
We evaluate the bounds directly for prime powers below $16$.
For $q\ge Q=16$ the following conventions give bounds at $Q$
whose $z$th powers suffice, where $z=\log_Q q$.
Use $R_d=Q^{9d/4}$, use $J_d^*(Q)$, omit numerator factors $\phi$, and in each
gcd omit arguments $q-1$ or $k$. In the rank-one numerators
replace $Q^i-1$ by $Q^i$ after writing $L_e$ as a geometric sum.
Bound $R(a,d,k)$ by $Q^{k(a+d-k)}/\phi_k(Q)$ and use
$Q^{n^2/2}$ as a lower bound for $S$ in the involution case.
For semisimple types bound the polynomial count by
$Q^{\sum_i e_i}$, allowing all lists since $Q-1>n$.
For a field involution use $\sqrt Q$ in place of the denominator
$k$. These conventions work since $q-1\ge(Q-1)^z$, likewise
for square roots, and $\sum x_i^z\le(\sum x_i)^z$ for $x_i\ge0$.
Products, minima and maxima preserve the comparison as well.

Including the odd order field terms gives $M_T(H)<12/25$.
The order of each irreducible solvable diagonal group of degree $d$ is
at most $q^{d^2/2+5d/6}$. For $d\ge3$
this follows from the exponent $9d/4$ in Wolf's estimate, for
$d=2$ from Lemma~\ref{orders56}, and for $d=1$ it is immediate.
Using a composition flag therefore gives
$|T\cap H|\le q^{n^2/2+5n/6}$. Since
$|T|\ge q^{n^2-2}$ and $|\Aut(T)|\le q^{n^2}$, equations
\eqref{holder} and \eqref{number} give at least
\[
             \tfrac12 q^{3n^2/2-25n/6-10}>5
\]
regular orbits. Here we used $\phi_n(q)\ge(1-1/q)^2$,
by separating the first factor, and $2\log_p q\le q$ for
$q$ a power of the prime $p$.
\end{proof}

\section{Unitary groups in dimension five}\label{sec:psu5}
We use the following observation also in dimension six.
For $q=2,3$ let $R$ embed in the group of linear similarities
of a Hermitian plane over $\F_{q^2}$. In Corollary~\ref{perfectlift}
with nonalternating $T$, three free entries suffice to avoid
$R$ in common. Indeed, use the first to avoid the cyclic
subgroup of scalars in $R$. The remaining subgroup acts
faithfully on the $q+1$ isotropic lines, since three lines
determine a projectivity. Its order is at most six. For $q=3$
every larger subgroup of $S_4$ contains a four-group, whereas
two independent commuting involutions in dimension two in odd
characteristic generate a group containing $-I$, by simultaneous
diagonalization. Two further entries suffice by the regular
cycle argument, since groups of order at most six have a cyclic
normal subgroup with cyclic quotient.

\begin{proposition}\label{psu5}
Every $T=\mathrm{PSU}_5(q)$ satisfies \textup{$(*)$}.
\end{proposition}
\begin{proof}
Let $q=p^f$, $V=\F_{q^2}^5$ with its nondegenerate Hermitian
form and $Y=\mathrm{PGU}_5(q)$. We have
$\Aut(T)/Y\cong C_{2f}$. Take $L,B_i$ as in \textup{$(*)$}
and call an entry reducible if $B_i$ preserves a nonzero proper
subspace of $V$. Taking its radical or its perpendicular as needed,
we obtain a nondegenerate or totally isotropic line or plane.
Denote a nondegenerate plane by $Z$ and a totally isotropic
line or plane by $X$ or $D$, respectively. We can choose any
object of a specified type by Witt's lemma, adjusting the
determinant on a nondegenerate line in its perpendicular.

\smallskip\noindent
\emph{Irreducible entries.}
Let $B$ be an irreducible entry. If $B\cap Y=1$ then $B$ is cyclic
and the next entry removes it by \cite[Theorem~1.1]{gs}.
Assume $B\cap Y\ne1$. Choose a minimal nontrivial normal subgroup
$E$ of $B$ contained in $B\cap Y$. It is elementary abelian of
order prime to $p$, since otherwise the unipotent lifts have a
nonzero proper common fixed space invariant under $B$.

If the lifts do not commute, their scalar commutators give a
nondegenerate pairing by minimality. Thus $5\mid q+1$ by
determinants, and $|E|=25$ since $\sqrt{|E|}$ divides five
as in Lemma~\ref{orders56}. The lifts act absolutely irreducibly
and the projective linear centralizer is $E$ itself. Indeed
the scalar commutators of a centralizing lift give a character
of $E$, which can be cancelled using the pairing. Thus
$(B\cap Y)/E$ embeds in $\mathrm{SL}_2(5)$ by the pairing.
Its order is at most $24$ since it is solvable and
$\PSL_2(5)\cong A_5$. Thus $|B\cap Y|\le600$ and there
are at most $25$ involutions, all inducing $-I$ on $E$.

Suppose two entries have this form. Conjugate the second by a random
element of $T$ to avoid both $E$ of the first and its linear
involutions. Each nonidentity member of $E$ has five distinct
eigenvalues on lifting, since conjugation multiplies the lift
by all fifth roots of unity. Its projective centralizer has
order at most $120q^{10}$, by permuting the eigenlines and
using the five-dimensional commuting algebra over $\F_{q^2}$.
An involution in $Y$ has class size at least $q^7$ under $T$.
In even characteristic the image of the unipotent lift minus
one is a totally isotropic line or plane, with respective
orbit sizes $(q^5+1)(q^2+1)$ and $(q^5+1)(q^3+1)$.
In odd characteristic the smaller eigenspace is a nondegenerate
line or plane since the multiplicities differ. Their orbit
sizes $|\mathrm{GU}_5(q)|/(|\mathrm{GU}_i(q)|
|\mathrm{GU}_{5-i}(q)|)$ also exceed $q^7$ for $i=1,2$.
Since $q\ge4$ and $|T|>q^{25}/(5(q+1))$, the probability
of failure is at most
\[
 24\cdot600\cdot120q^{10}/|T|+25^2/q^7<1.
\]
The common linear subgroup now embeds in $\mathrm{SL}_2(5)$
with odd order, hence is cyclic since its order divides $15$.
Two more entries remove this subgroup and then the cyclic
field quotient, leaving the fifth free.

Now suppose the lifts commute. Their common eigenspaces are permuted
transitively by $B$ together with the $q^2$-Frobenius, since
an orbit sum is rational and invariant. There are five lines.
Frobenius commutes with the semilinear representatives, so it
either cycles the lines or fixes them all. In the former case
the linear permutation image centralizes a five-cycle and the
diagonal kernel embeds projectively in $\F_{q^{10}}^\times/
\F_{q^2}^\times$ by descent. These two cyclic factors and the
field quotient require only three further entries.

If the lines are rational, their pairing is an involution
commuting with a transitive group of odd degree. Hence they
form an orthogonal frame. Its solvable transitive permutation
group lies in $\mathrm{AGL}_1(5)$ by minimal normality.
By Lemma~\ref{twoframes} we may exclude two such entries. When $q=2$ a frame entry contains
no transvection. The diagonal kernel has odd order and every
affine involution interchanges two pairs, giving rank at
least two after subtraction of the identity.

\smallskip\noindent
\emph{Reducible entries.}
We may now suppose at least three entries are reducible.
Apply Corollary~\ref{perfectlift} to a stabilizer
or to the intersection of two stabilizers. Here we may use
the simple factors $\mathrm{PSU}_4(q)$, $\mathrm{PSU}_3(q)$,
$\PSL_2(q)$ and $\PSL_2(q^2)$ whenever simple, by
Propositions~\ref{psl4}, \ref{prop:threeunitary}
and~\ref{psl2}. First consider the cases of cyclic radical.
In each case it suffices to centralize the indicated perfect
normal subgroups, whose product has solvable quotient.

A nondegenerate line gives $\mathrm{SU}_4(q)$ on its
perpendicular. Two entries $X$ for $q\ge3$ can be chosen as
the lines of a hyperbolic pair, giving $\mathrm{SU}_3(q)$ on
the perpendicular of the pair. A plane $Z$ for $q\ge4$ gives
$\mathrm{SU}_2(q)\times\mathrm{SU}_3(q)$.
In these cases centralization forces linearity by traces, as in
Proposition~\ref{psl4}. Centralization lifts by perfectness. The linear centralizers in the stabilizers consist
projectively of relative scalars, cyclic also for a hyperbolic
pair since the two scalars are inverse conjugates.
For two entries $D$ take opposite planes and the image of
$\mathrm{SL}_2(q^2)$ acting naturally on one and by the conjugate
dual on the other. Traces again exclude field parts, and after
normalizing the action on the remaining line to one, only a
scalar and its inverse conjugate remain.

At $q=3$ a plane $Z$ gives $\mathrm{SU}_3(3)$ on its
perpendicular, so after rescaling the radical acts only on
$Z$. The opening observation applies. For $q\ge3$ this leaves
at most one $X$ and one $D$, a contradiction.

\smallskip\noindent
\emph{The field of order four.}
Let $q=2$, write $V=A\perp B\perp\langle u\rangle$ with
hyperbolic bases $e,f$ and $e',f'$ for $A,B$, and choose
$\omega$ of order three in $\F_4$. Define $F:A\to B$ by
$Fe=e'$ and $Ff=\omega f'$. Its graph is nondegenerate,
since the paired basis vectors have inner product $1+\omega$
with our convention of linearity in the second variable.

For two entries $Z$ take $A$ and the graph of $F$.
A collineation in $Y$ fixing these preserves $B$ as well.
Its restriction to $A$ preserves both the original form and
the one pulled back by $F$. The relative operator has distinct
eigenvalues $\omega,\omega^2$, so this restriction is diagonal
and hence scalar, since $a^{-2}=a$ in $\F_4^*$. The same scalar
acts on $B$. Thus the common stabilizer meets $Y$ in a cyclic
group. The next entry can avoid this group by the regular cycle
theorem and the fourth can avoid the remaining group of order
at most two.

At $q=2$ the noncommuting case is impossible, so at least
four entries are reducible. Since at most one $D$ and one $Z$
occur, take two $X$ as $\langle e\rangle,\langle f\rangle$.
Normalize a representative in $Y$ of their common stabilizer
to be the identity on $A$.
If $Z$ or $D$ occurs, take the graph of $F$ or of an isometry
$A\to B$, respectively. Only scalars on $\langle u\rangle$
remain in $Y$. In the case of $Z$ no semilinear element outside
$Y$ survives, since the two forms on $A$ have respective
pairings $1,\omega$ on $e,f$, whose ratio would be conjugated.
Thus the fourth entry suffices in this case. For $D$ two more
entries suffice. Vary the lift of $D$ within its stabilizer,
which contains $\mathrm{SL}_2(4)$ and so has index at least
five over the solvable entry. A transporter would stabilize
the two lines, the plane and the last two cosets, hence be trivial.

There remain at least four $X$. Take the third and fourth
lines on $e+\omega f+u$ and $e+e'$. The ratio of the first
two coordinates of the third excludes the field part.
The stabilizer acts only on $B$ and fixes $e'$, so at most
a transvection remains. If the fifth entry is irreducible,
every coset breaks this transvection, giving at least five
orbits since even the full frame has index greater than ten.
Otherwise the last entry is $X$.
The $128$ isotropic lines not in
$(e')^\perp$ all break the possible transvection. Indeed,
normalize the $f'$ coordinate to one, choose the three
coordinates on $A\perp\langle u\rangle$ freely and solve
the trace equation for the $e'$ coordinate. This gives at
least $64$ regular orbits.
\end{proof}

\section{Symplectic groups in dimension six}\label{sec:spsix}

\begin{proposition}\label{spsix}
Every $T=\mathrm{PSp}_6(q)$ satisfies \textup{$(*)$}.
\end{proposition}

\begin{proof}
Let $V$ be the natural symplectic space and write
$Y=\mathrm{PGSp}_6(q)$. The automorphisms are induced by semilinear
similarities \cite[Chapter~2]{kl}. Let $T\le L\le\Aut(T)$ and take
$B_1,\ldots,B_5$ as in \textup{$(*)$}.

We use Proposition~\ref{minimal} for up to three entries,
with $S$ as in Corollary~\ref{perfectlift}. In particular a cyclic
centralizer suffices, as does a cyclic common stabilizer.

We use $P_i$ to denote the stabilizer of a totally isotropic
$i$-space, for $1\le i\le3$. Let $D$ denote the stabilizer of a
nondegenerate plane and $\Delta$ the stabilizer of an unordered
orthogonal decomposition into three nondegenerate planes.
All stabilizers are taken in $L$. By Witt's lemma $T$ is transitive
on the objects of each type.

\smallskip\noindent
\emph{Reduction to these five types.}
A subgroup $B=B_i$ preserving a nonzero proper subspace preserves
its radical if this is nonzero. Otherwise either the subspace or
its perpendicular is a nondegenerate plane. Suppose therefore
that $B$ is irreducible. We show that it preserves a decomposition
of type $\Delta$ or that a single overgroup suffices.

If $B\cap Y=1$ then $B$ is cyclic. Otherwise choose a minimal
nontrivial normal subgroup $E$ of $B$ in $B\cap Y$. As in
Proposition~\ref{psl3}, it is elementary abelian of order prime
to the characteristic. Indeed in the defining characteristic
its unipotent lifts would have a nonzero proper fixed space
preserved by $B$.

Suppose first that the linear lifts commute. Their common
eigenspaces over the algebraic closure are permuted transitively
by $B$ together with Frobenius, since each union of orbits gives
a rational invariant sum. Here we extend semilinear representatives
by powers of the prime-field Frobenius. Each eigenspace pairs
nontrivially with exactly one, possibly itself, since the product
of the eigenvalues must give the multiplier. Thus the orthogonal
sums corresponding to the pairs, including single self-paired
spaces, all have the same even dimension. They form either three
planes or a single six-space. In the latter case we have two
complementary Lagrangians, since a single eigenspace would make
$E$ trivial.

For three planes, Frobenius fixes them individually or cycles
all three, since it commutes with the chosen representatives.
The first case gives $\Delta$. In the second, identify $V$ with
the first plane over $\F_{q^3}$ by projection. Its alternating
form is the field trace of the form on this plane. Take $K$ to be
the stabilizer of the decomposition. It acts semilinearly over
$\F_{q^3}$, since it normalizes the field of operators acting as
scalars on the three planes with Frobenius-conjugate eigenvalues.
It contains the image $S$ of $\mathrm{SL}_2(q^3)$ as a normal
subgroup with solvable quotient. A projective centralizer element
centralizes the lifts of $S$ by perfectness. Traces over
$\F_{q^3}$ exclude any nonidentity field part, leaving only
scalars over $\F_{q^3}$, a cyclic group.

For a pair of complementary Lagrangians use the argument
of Proposition~\ref{psl4} for the alternating pairing. This
leaves only the conjugate pair at $q=2$. In the notation there,
take $c=1$ and identify $V$ with $U$ by projection. The unordered stabilizer $K$
preserves the quadratic form $h(v,v)$,
whose polar form is the given alternating form by taking traces.
Its full orthogonal group has trivial radical, with derived group
$\Omega_6^\pm(2)$ isomorphic to $\PSL_4(2)$ or $\mathrm{PSU}_4(2)$
\cite[Chapter~2]{kl}. The same observation disposes of $\Delta$
for $q=2$, by taking on each plane the quadratic form equal to
one on all nonzero vectors.

Now suppose that the lifts of $E$ do not commute. A scalar
commutator has multiplier one, so $q$ is odd and $E$ is a
$2$-group. As in Lemma~\ref{orders56}, the commutator pairing
is nondegenerate by minimality of $E$, and $\sqrt{|E|}$ divides
six. Thus $|E|=4$. The algebra generated by the lifts is a full
two by two matrix algebra over $\F_q$. Indeed the four representatives
are linearly independent by their distinct characters under
conjugation and span the algebra, which has scalar center and is
semisimple. We use here that finite division rings are fields.

Consequently $V=U\otimes W$ with $\dim U=2$, $\dim W=3$,
and the algebra acts on $U$. It is closed under the adjoint.
The alternating form is a tensor product of an alternating form
on $U$ and a symmetric form on $W$. To see this, write its
matrix in blocks on the three copies of $U$. The adjoint on
the algebra makes all the nonzero blocks scalar multiples of
one invertible matrix, by Schur's lemma. Transposition preserves
its span, and the three by three matrix of coefficients cannot
be alternating since it is nonsingular. The normalizer $K$
of the algebra respects this tensor product, since all linear
automorphisms of a full matrix algebra are inner. Thus after
allowing the common field part the two factors act by similarities.
For $q=3$ the symmetric form is equivalent up to scalar to the
identity matrix and its isometries are signed permutations.
This gives $\Delta$. For $q\ge5$ take the image $S$ of
$\mathrm{SL}(U)\times\Omega(W)$. Its central quotient has two
simple factors $\PSL_2(q)$, and $K/S$ is solvable. An element
centralizing $S$ has trivial field part by the elementary matrices
on $U$, and is scalar by absolute irreducibility. This completes
the reduction.

\smallskip\noindent
\emph{Repeated parabolics and nondegenerate planes.}
Two $P_1$ entries can be chosen to stabilize the two coordinate
points of a hyperbolic plane. Their common stabilizer has the
derived group of $\mathrm{Sp}_4(q)$ on the complement as $S$,
with solvable quotient. For $q=2$ this derived group is $A_6$.
In this case $A_6$ acts absolutely irreducibly. A proper submodule
would force both it and its quotient to have trivial action
since $|\GL_3(2)|<360$, which is impossible. A larger
endomorphism field would embed $A_6$ in $\GL_2(4)$ or
$\GL_1(16)$, both too small. The centralizer therefore acts by
scalars on the complement, and field
parts are excluded by traces on a symplectic plane. After
normalization the two points have reciprocal scalar actions.
Thus the centralizer is cyclic. Two $P_3$ entries are excluded
by taking complementary Lagrangians as above.

Suppose $q\ge4$. For two $P_2$ entries take opposite planes.
Use $\mathrm{SL}_2(q)$ acting naturally and dually on these
planes, together with $\mathrm{Sp}_2(q)$ on the perpendicular
complement of their sum. Again the quotient by their image is
solvable and the centralizer consists of reciprocal scalars on the
two planes after normalization. For an entry of type $D$ or
$\Delta$ use the product of the symplectic groups of the summands.
By traces and absolute irreducibility the centralizer consists
projectively of independent signs, of order at most four.
Thus $R$ has a series with at most two cyclic factors, and
Corollary~\ref{perfectlift} excludes both types. This leaves
at most one entry of each of the three parabolic types.

\smallskip\noindent
\emph{The two smallest fields.}
Let $q=2,3$. For a $D$ entry stabilizing $U$ take
$S=\mathrm{Sp}(U^\perp)'$ as for the two $P_1$ entries.
The quotient by $S$ is solvable. A centralizing element is
scalar on $U^\perp$, so after rescaling it belongs to
$\mathrm{Sp}(U)$. Thus $R$ is solvable of order dividing
$6$ or $24$. Its composition series has at most four cyclic
factors, and Corollary~\ref{perfectlift} applies with $k=1$.

At least three entries now have type $P_2$ or $\Delta$. Use
a symplectic basis $e_i,f_i$ with $\langle e_i,f_j\rangle=\delta_{ij}$.
For two $P_2$ entries choose
\[
 X=\langle e_1,e_2\rangle,\qquad Y_0=\langle f_1,f_2\rangle,
 \qquad W=\langle e_3,f_3\rangle.
\]
The common stabilizer is represented on $X,Y_0,W$ by
$\operatorname{diag}(A,\mu A^{-\mathsf T},C)$ with $\det C=\mu$.
For a third $P_2$ choose
$\langle e_1+e_3,e_2-f_1+f_3\rangle$.
Its projections to $X,W$ give $A=C$. The map from $X$ to
$Y_0$ has kernel $\langle e_1\rangle$ and image $\langle f_1\rangle$,
so $A$ is diagonal. This gives a cyclic projective stabilizer.

Only $q=3$ remains, since $\Delta$ was excluded for $q=2$.
We use the same decomposition for two $\Delta$ entries and for
two $P_2$ entries with one $\Delta$. Its planes, in order, are
\[
 \begin{split}
 &\langle e_1+e_2+e_3,f_1-f_2+f_3\rangle,\\
 &\langle e_2+e_3,-f_1+f_3\rangle,\\
 &\langle e_1-e_2+e_3,f_2-f_3\rangle .
 \end{split}
\]
Take the two $P_2$ spaces to be $\langle e_1,f_2\rangle$ and
$\langle f_1,e_2\rangle$. The pairs of projection ranks onto them
are $(2,2),(0,2),(2,1)$, so all three planes are fixed.
From $W$ to the second $P_2$ space, in the order $e_2,f_1$,
the first two planes induce $I$ and $J=\operatorname{diag}(1,-1)$
by projection. Thus the two actions coincide and commute with $J$.
Their determinant gives the multiplier, so duality determines the
action on the first $P_2$ space. This leaves a cyclic projective
group.

For two $\Delta$ entries take the coordinate planes
$\langle e_i,f_i\rangle$ and the displayed decomposition.
Each displayed pair is a symplectic basis. For each projection
from a displayed plane to a coordinate plane take its determinant
in these bases. The resulting matrix with the coordinate planes
indexing the rows is
\[
 \begin{pmatrix}1&0&0\\-1&0&-1\\1&1&-1\end{pmatrix}.
\]
Simultaneous stabilization preserves these numbers since all
plane maps have the same multiplier. The row multisets are
distinct, as are the column multisets. Hence every plane is fixed.
The first displayed plane forces the three coordinate actions
to be $A,JAJ,A$.
The second plane then gives $A\operatorname{diag}(0,-1)
=\operatorname{diag}(0,-1)A$ by projection to the first and
third coordinates. Thus $A$ is diagonal, again giving a cyclic
projective stabilizer.
\end{proof}

\section{Unitary groups in dimension six}\label{sec:unitsix}
\begin{proposition}\label{unitsix}
Every $T=\mathrm{PSU}_6(q)$ satisfies \textup{$(*)$}.
\end{proposition}
\begin{proof}
Take $L,B_i$ as in \textup{$(*)$} and let $V$ be the natural
Hermitian space over $\F_{q^2}$, where $q=p^f$. We work in
$\Aut(T)=\mathrm P\Gamma\mathrm U_6(q)$ with linear subgroup
$Y=\mathrm{PGU}_6(q)$ of index $2f$ \cite[\S2.1]{kl}.
Suppose that the five entries give a counterexample.

We apply Corollary~\ref{perfectlift} to intersections $K$ of
stabilizers of $k\le3$ prescribed objects. All our perfect normal subgroups $S$
lie in $T$ since $\Aut(T)/T$ is solvable. Their simple factors are covered by
Propositions~\ref{psl2}, \ref{psl3}, \ref{prop:threeunitary},
\ref{psl4} and~\ref{psu5}. We bound $R(K)$ inside $C_K(S)$.
Centralization lifts by perfectness. As in Section~\ref{sec:unfour},
traces on a preserved summand exclude field parts for
$\mathrm{SL}_d(q^2)$ with $d\ge2$ and $\mathrm{SU}_d(q)$ with
$d\ge3$. Linear centralizers on these summands are scalar.
The quotients by the indicated products are solvable by
determinants, field actions, permutations of at most three
summands and solvability of $\mathrm{GU}_2(2),\mathrm{GU}_2(3)$.
Witt's lemma gives free choice of subspaces of a given type,
adjusting determinants on a nonsingular line or by reciprocal
conjugate scalars on a hyperbolic pair.

\smallskip\noindent
\emph{Subspaces.}
A proper nonzero invariant subspace gives a nondegenerate
subspace of dimension at most three or a totally isotropic
$i$-space, of type $P_i$, by taking a perpendicular or a radical.
For a nondegenerate line or plane take the special unitary
group on its perpendicular and, for a plane when $q\ge4$,
also on the plane. Only relative scalars remain except for
a plane at $q=2,3$. There the centralizer acts on the plane
alone after rescaling, so Section~\ref{sec:psu5} applies.
For two orthogonal three-spaces, even unordered, use both
special unitary groups if $q\ge3$. A centralizing element
preserves each summand, again leaving only relative scalars.

For two $P_i$ take opposite spaces $X,X'$ and write
$W=(X+X')^\perp$. Use $\mathrm{SL}_i(q^2)$ acting naturally
and by the conjugate dual on $X,X'$, together with
$\mathrm{SU}(W)$, omitting trivial or solvable factors.
The centralizer has unitary representatives
$\operatorname{diag}(aI_i,a^{-q}I_i,C)$ with $C$ scalar
on $W$ except when $i=2$ and $q=2,3$. In the scalar case
the projective group is cyclic, by normalizing $C$ to one
when present. In the exception the map to $C/a$ embeds the
projective centralizer in the plane similarity group, so the
three remaining entries suffice by Section~\ref{sec:psu5}.
For $i=3$ the same argument works for a single unordered
complementary pair. An interchange cannot centralize $S$
since the natural and dual modules differ even on
$\mathrm{SL}_3(p)$.

Nor can all three types occur. In a hyperbolic basis take
$\langle e_3\rangle$, $\langle e_1,e_2\rangle$ and
$\langle f_1,f_2,f_3\rangle$. Orthogonality forces preservation
of $\langle f_1,f_2\rangle$ and $\langle f_3\rangle$.
Use $\mathrm{SL}_2(q^2)$ on the second space and its conjugate
dual. The centralizer consists projectively of matrices
$\operatorname{diag}(a,a,b,a^{-q},a^{-q},b^{-q})$.
This group is a quotient of
$(\F_{q^2}^\times)^2$, so two cyclic factors suffice.

\smallskip\noindent
\emph{Irreducible entries.}
Let $B$ be irreducible. If $B\cap Y=1$, it is cyclic and a
second entry suffices. Otherwise choose a minimal nontrivial
$B$-normal subgroup $E$ in $B\cap Y$ as in
Proposition~\ref{psu5}.
For noncommuting lifts the nondegenerate commutator pairing
gives $\sqrt{|E|}\mid6$, hence $|E|=4$ or $9$.
As in Section~\ref{sec:spsix} their algebra is a full matrix
algebra of degree $\sqrt{|E|}$ closed under the adjoint.
Thus $B$ preserves a tensor product of Hermitian spaces of
dimensions two and three. Indeed the nonzero Gram blocks are
proportional by the same argument, and conjugate transposition
preserves their span. This line has a Hermitian generator by
surjectivity of $a\mapsto a^{q-1}$ onto the norm-one group,
so the coefficient matrix is Hermitian too.

For $q=2$ the plane has just two nondegenerate lines, giving
two orthogonal three-spaces. Otherwise take the special unitary
group on the three-dimensional factor, adding the special
unitary group on the plane for $q\ge4$. A tensor stabilizer acts by
similarities on the two factors with the same field part.
Projective centralization on the larger factor lifts by
perfectness and excludes field parts by traces. Hence only the plane action
remains, trivial projectively for $q\ge4$ and contained in
$\mathrm{PGU}_2(3)$ of order $24$ otherwise. Four cyclic
composition factors suffice.

For commuting lifts the simultaneous weight spaces over the
algebraic closure are transitive under $B$ together with
$q^2$-Frobenius, by descent. Their number is $2,3$ or $6$.
In orthonormal coordinates the pairing $u^t v^{q}$ pairs a
weight $\chi$ in the second variable with $\chi^{-q}$ in the
first. This permutation commutes with the semilinear action and squares
to Frobenius. Its cycles therefore have equal length, and
their sums descend to orthogonal summands. Several cycles
give one of the decompositions above. Indeed six rational
lines can be grouped into planes or three-spaces since a
solvable transitive group of degree six is imprimitive. One even cycle gives
two complementary totally isotropic three-spaces by taking
alternate weights.

For three orthogonal planes with $q\ge4$ use the three
special unitary factors. Their linear centralizer consists
of relative scalars, with two cyclic factors. The field
quotient adds at most one more.

For one cycle of three planes identify $V$ with the first
plane over $\F_{q^6}$ by projection. The form on that plane
is $u^t v^{q^3}$ in the ambient orthonormal coordinates.
It is Hermitian and nondegenerate since $v^{q^2}$ lies in the
paired plane. The pairing of two descended vectors
is the sum of the three conjugates of this form, since
the other six cross terms vanish. Every stabilizer element
extends uniquely among the three field extensions to preserve
this plane, and there acts by a semilinear similarity. Conversely
$\mathrm{SU}_2(q^3)$ descends by taking the three conjugate
actions. Its image is normal with solvable quotient by
the determinant, multiplier and field maps. The linear
centralizer over $\F_{q^6}$ is scalar and the field quotient
cyclic, so two cyclic factors suffice.

\smallskip\noindent
\emph{Small decompositions.}
Apart from at most two parabolic entries, only three orthogonal
planes at $q=2,3$ or two orthogonal three-spaces at $q=2$
remain. Two entries therefore preserve decompositions of
the same type. We place these so that two more entries give
trivial intersection, leaving the fifth free.

For two decompositions into three-spaces use the coordinate pair and
the graph of
\[
 A=\begin{pmatrix}1&1&0\\0&1&1\\0&0&1\end{pmatrix}
\]
with its perpendicular, in orthonormal coordinates.
Here $H=A^t A$ has irreducible cubic polynomial over $\F_2$,
so $I+H$ is invertible. A linear element fixing the coordinate
summands individually cannot interchange the graph and its
perpendicular, since $H$ and $H^{-1}$ have different polynomials.
Indeed an isometry carrying one graph to the other would
conjugate their pulled-back forms, with matrices $H,H^{-1}$.
Fixing the graph forces the first restriction to centralize
$H$ and determines the second.
The unitary centralizer in $\F_4[H]^\times$ has order nine,
since adjunction fixes $H$ and induces the involution of
$\F_{64}$. Modulo scalars this leaves order three.
Allowing the coordinate interchange and field part gives
order dividing twelve with a normal subgroup of order dividing
three, say $C$, and quotient of order dividing four. If the
quotient is cyclic, the series through $C$ has at most two cyclic
factors. If the quotient is $C_2^2$ and $C=1$, use any subgroup
of order two. If the quotient is $C_2^2$ and $|C|=3$, the kernel
of the action of the quotient on $C$ contains a subgroup of
order two, since $|\Aut(C)|=2$. Its inverse image has order six
and centralizes $C$. By Cauchy's theorem it contains an involution,
which together with $C$ generates a cyclic subgroup of index two
in the common stabilizer. Thus at most two cyclic factors suffice.

For decompositions into planes take consecutive pairs of coordinate lines
and consecutive pairs of columns of the following unitary
matrix $U_q$. The digit $a+qb$ denotes $a+bz$ with $0\le a,b<q$,
where $z^2+z+1=0$ at two and $z^2+1=0$ at three.
\[
 U_2=\begin{pmatrix}
 0&1&2&3&1&2\\0&0&1&0&2&2\\1&1&1&2&0&2\\
 0&2&2&2&1&2\\3&1&0&2&1&1\\3&2&3&3&1&0
 \end{pmatrix},\qquad
 U_3=\begin{pmatrix}
 4&0&6&8&0&8\\5&1&8&7&1&8\\0&2&4&7&0&4\\
 8&8&1&1&7&5\\4&6&4&2&5&4\\8&7&5&5&4&0
 \end{pmatrix}.
\]
For each two by two block $A_{ij}$ write $H_{ij}=A_{ij}A_{ij}^*$,
where the star denotes conjugate transpose. The pairs of trace
and determinant of $H_{ij}$, written as two digits, are
\[
 \begin{pmatrix}10&11&01\\11&01&11\\01&11&11\end{pmatrix},
 \qquad
 \begin{pmatrix}22&11&22\\22&01&01\\11&11&01\end{pmatrix}.
\]
Neither array admits a nonidentity simultaneous row and column
permutation, so every plane is fixed by a common linear isometry.
Its restrictions $X_i,Y_j$ satisfy $X_i A_{ij}=A_{ij}Y_j$.
Thus $X_i$ centralizes every $H_{ij}$. In row two at $q=2$
and row one at $q=3$ the first two $H_{ij}$ do not commute.
Their common centralizer is scalar since the centralizer algebra
of a nonscalar two by two matrix consists of its polynomials.
All blocks in that row are invertible and each other row
has an invertible block. Thus the same scalar occurs everywhere.
Only the field part can remain projectively, which is cyclic.
This proves the proposition.
\end{proof}

\section{Orthogonal groups in dimension seven}\label{sec:oddseven}

\begin{proposition}\label{oddseven}
For every odd prime power $q$ the group $T=\Omega_7(q)$ satisfies
\textup{$(*)$}.
\end{proposition}
\begin{proof}
Use the symmetric bilinear form with identity Gram matrix on
$V=\F_q^7$ and write $Y=\mathrm{SO}_7(q)$. We identify $Y$ with
the projective isometry group. Then $\Aut(T)$ is the extension
of $Y$ by the field automorphisms \cite[Chapter~2]{kl}.
Let $L,B_1,\ldots,B_5$ be as in \textup{$(*)$}.

We apply Corollary~\ref{perfectlift} as in Section~\ref{sec:spsix}.

Write $P_i$ and $D_i$ for stabilizers in $L$ of totally singular
and nondegenerate $i$-spaces respectively, $1\le i\le3$. The
group $T$ is transitive on each such family of a given isometry
type. Indeed, after applying Witt's lemma one can adjust the
determinant and spinor norm by reflections in a nondegenerate
space of dimension at least two in the perpendicular, except for
$P_3$. In that case the stabilizer contains a reflection on the
remaining line and reciprocal scalings on a hyperbolic pair
giving both spinor norms.

\smallskip\noindent
\emph{The possible entries.}
Any $B_i$ preserving a proper nonzero subspace lies in a $P_j$
or $D_j$, by taking the radical or the perpendicular if needed.
If $B_i\cap Y=1$ then $B_i$ is cyclic and we are done.
By Lemma~\ref{oddframe}, an irreducible entry preserves
a frame of seven unit lines, acting through $\mathrm{AGL}_1(7)$.
By Lemma~\ref{twoframes} we may assume that at most one such
frame entry occurs.

An entry of type $D_1$ is excluded by using the group $\Omega_6^\pm(q)$
on the complement. For $D_3$ and $q\ge5$ use the product of the
two derived orthogonal groups on the summands. For two $P_i$
of the same type take opposite subspaces. Use $\mathrm{SL}_i(q)$
on the two subspaces, naturally and dually, together with
$\Omega_{7-2i}(q)$ on the complementary space, omitting trivial
factors. Here we exclude $i=2$ when $q=3$.

In each case the indicated group is perfect with solvable quotient
in the stabilizer under consideration. Its nonabelian simple factors
are among $\PSL_2(q)$, $\PSL_2(q^2)$, $\PSL_3(q)$, $\PSL_4(q)$,
$\mathrm{PSU}_4(q)$ and $\mathrm{PSp}_4(q)$ by the classical
isomorphisms \cite[Chapter~2]{kl}. The centralizer is cyclic.
Indeed, field parts are excluded by traces on $\mathrm{SL}_i(q)$
for $i\ge2$, or on an $\Omega_3(q)$ as in Section~\ref{sec:unfour}.
Absolute irreducibility gives only signs on the nondegenerate
summands and reciprocal scalars on the opposite subspaces.
This leaves at most one sign or one scalar parameter projectively.

For $K=D_2$ stabilizing a plane $U$ take $S=\Omega(U^\perp)$.
The quotient $K/S$ is solvable and $R(K)$ centralizes $S$.
By the same trace and scalar argument, its elements are represented
by isometries supported on $U$.
Here $\mathrm O(U)$ is dihedral and two more entries suffice
by \eqref{central-lift}.

For $q\ge5$ this is enough, since there would be at most
one frame entry and one entry of each parabolic type.

\smallskip\noindent
\emph{The remaining cases over $\F_3$.}
Two entries of type $D_3$ also have a cyclic common stabilizer
after conjugation. For the first three-space $U$ choose a basis
with Gram matrix $dI_3$, $d=\pm1$. Take the second to be the
graph of a map $A:U\to U^\perp$ whose image has Gram matrix
$dR$ on the images of this basis, where
\[
 R=\begin{pmatrix}0&0&1\\0&1&1\\1&1&a\end{pmatrix},
 \qquad a=0,1.
\]
Both matrices have irreducible characteristic polynomial and
$\det(I_3+R)$ takes both nonzero values. Thus both types are
obtained, since either nondegenerate three-space embeds in the
four-space $U^\perp$. The action on $U$ centralizes $R$ and is
orthogonal. All matrices in $\F_3[R]$ are self-adjoint, so this
action is a sign. The same sign occurs on $AU$, leaving only a
sign on the complementary line.

A frame entry and a $P_2$ have a cyclic common stabilizer as well.
In the coordinates of the frame take the plane given by the
columns of a seven by two matrix whose rows represent the four
lines of $\F_3^2$, one repeated four times and the rest appearing
once. The Gram matrix is zero. A signed permutation preserving
the plane must preserve the four repeated positions, and its
permutation determines the signs projectively, since a linear map
fixing all four lines is scalar. The permutation image is cyclic
since it meets the translations trivially.

We are left with at least three entries of types $P_2,D_3$ or
frame, since $P_1,P_3$ each occur at most once. The preceding
cases leave just three $P_2$ or two $P_2$ and a $D_3$. For the
first two take opposite totally singular planes $X,X'$ in paired
bases and take a basis with Gram matrix $I_3$ on the complement
$W$. The common stabilizer is represented by
$\operatorname{diag}(G,G^{-\mathsf T},C)$ with $C$ orthogonal.
For the third entry use the plane
\[
 U_M=\{(x,(M+J)x,(x,0)):x\in\F_3^2\},\qquad
 J=\begin{pmatrix}0&1\\-1&0\end{pmatrix},
\]
where $M$ is diagonal. Its Gram matrix is $I_2-M$.
Take $M=I_2$ for $P_2$. For $D_3$ adjoin the last coordinate
line of $W$ to $U_M$, taking $M=0$ or $\operatorname{diag}(0,-1)$
for the two types. In the latter construction the line is the
intersection with $W$, so its perpendicular within the three-space,
namely $U_M$, is preserved too. Thus $C$ acts as $G$ on the
first two coordinates of $W$, and $G$ preserves $M+J$, hence
also its alternating part $J$. Normalizing the last sign to one
leaves a subgroup of the cyclic group $\mathrm{SO}_2^-(3)$.
One more entry suffices.
\end{proof}

\section{Unitary, symplectic and orthogonal groups in large dimension}
\label{formsec}
We use $Q$ for the size of the field of the natural module $V$ of
dimension $n$. Thus $Q=q^2$ in the unitary case and $Q=q$ otherwise.
We work with the nondegenerate Hermitian, alternating or symmetric
bilinear form on $V$. In orthogonal groups in even characteristic
we use the polar form in upper bounds and retain the quadratic form
when specifying the group. The odd-dimensional case in even
characteristic is already symplectic. Write $*$ for conjugate transpose
in the unitary case and transpose otherwise.

We shall use the same class and lifting estimates in all dimensions
$n\ge10$. Let $H\le\Aut(T)$ be solvable.
The automorphisms are induced by semilinear
similitudes \cite[Chapter~2]{kl}. Write $\widetilde H$ for the full inverse image of $H$ in
the semilinear similitude group. It is solvable, since the kernel
consists of scalars. The order formulas give
$|T|\ge Q^{n(n-1)/2-3}$ and $|\Aut(T)|\le Q^{n(n+1)/2+4}$.
For a linear lift $x$, write $s=s(x)$ for the codimension of
its largest eigenspace over an algebraic closure and $D=D(x)$ for
the codimension of its centralizer in the full matrix algebra,
as in Section~\ref{sec:large-linear}. Let $I_0$ denote the inverse
image of $T$ in the full isometry group.

\subsection*{Class sizes}
If the projective image $\bar x$ has prime order, we have
\begin{equation}\label{bigclass}
             |\bar x^T|\ge Q^{D/2-n-5}.
\end{equation}
We prove this estimate, including in characteristic two.
Write $c=n^2-D$. We count linear isometries commuting with $x$.
For projective order equal to the characteristic, take the unique unipotent lift. It has multiplier one. Let $d_1\ge\cdots\ge d_b$ be the lengths of
its Jordan blocks. Choose the images of cyclic generators in this
order. For a block of length $d=d_i$ the image belongs to
$W=\ker(x-I)^d$, of dimension $\sum_j\min(d,d_j)$. Its pairings
with all preceding blocks are prescribed. These give precisely
$(i-1)d$ independent conditions on $W$: indeed
$W^\perp=\operatorname{im}(x-I)^d$, and the images of the preceding
blocks have dimension $(i-1)d$ modulo this image. The latter assertion
holds for every partial choice extending to a commuting isometry.
Thus the number of choices is at most
$Q^{c-\sum_{j<i}\min(d_i,d_j)}=Q^{(c+n)/2}$.

For a semisimple lift of multiplier $\mu$, decompose the module
according to the irreducible factors of the minimal polynomial.
The adjoint operation $x\mapsto \mu x^{-1}$ pairs the primary spaces
into dual pairs and self-dual spaces. A pair of degree $e$ and
multiplicity $m$ contributes at most $Q^{em^2}$ choices, since the
map on the partner is forced. On a self-dual space of multiplicity
$m$ over $\F_{Q^e}$, prescribe the images of $m$ module generators
in succession. Pairing with the preceding $j$ simple summands gives
$ej$ independent conditions, by nondegeneracy on the primary space.
This gives at most $Q^{em(m+1)/2}$ choices. The total is again at
most $Q^{(c+n)/2}$. Passing to similitudes and allowing conjugation
to a scalar multiple increases the centralizer bound by a factor
of at most $(Q-1)^2$, giving
\eqref{bigclass}.

\subsection*{A flag for the solvable subgroup}
Choose a maximal chain of $\widetilde H$-invariant totally isotropic
subspaces, ending in $W$, and complete it by perpendicular spaces.
In even characteristic for orthogonal groups, isotropy here refers
to the polar form. The factors up to $W$ are irreducible for the
semilinear action. The middle section $W^\perp/W$ is an orthogonal
sum of irreducible semilinear modules, since a minimal nonzero
invariant subspace there must be nondegenerate. On restriction
to the linear subgroup each such module is completely reducible,
because the sum of its simple linear submodules is invariant under
the semilinear group. The dual sections have the same property.

Consequently the number of possible diagonal tuples for the linear
subgroup in a basis adapted to this flag is at most $Q^{9n/4}$.
When a lift has largest eigenspace of codimension $s<n/2$, normalize
its eigenvalue to one, which is possible since all scalars belong
to $\widetilde H$. The sum of the ranks of the diagonal blocks
minus the identity is at most $s$. Write $m=\dim W$ and $w=n-2m$.

\subsection*{Semisimple lifts}
For a prescribed tuple of diagonal blocks and multiplier $\mu$,
the number of semisimple lifts is at most
\begin{equation}\label{semi}
                     Q^{D/4+s/2}.
\end{equation}
Choose a Witt basis adapted to $W$, using the polar form in even-characteristic orthogonal groups. Use three blocks on $W$, the middle section, and the dual of $W$,
and write their matrices as $A,B,A'=\mu(A^*)^{-1}$.
For matrices $E,F$ let $h(E,F)$ be the rank of $Z\mapsto EZ-ZF$
on rectangular matrices of the appropriate size.
By the semisimple part of Lemma~\ref{lem:upper-lifts} there are at
most $Q^{(D(A)-\sum_iD(A_i))/2}$ choices for $A$, where $A_i$
are its prescribed diagonal blocks. The middle block $B$ is fixed.
For each $A$ the block in position $(1,2)$ has at most
$Q^{h(A,B)}$ choices by splitting on $W^\perp$.
The block in position $(2,3)$ is then forced by the form.

For the last block, conjugate by an upper unitriangular isometry
to make both these off-diagonal blocks zero. In detail, a splitting
on $W^\perp$ replaces a chosen middle space by the graph of a map
into $W$. This graph has the same form, and the isometry acting
identically on $W$ and carrying the middle space onto its graph
extends by Witt's lemma. It acts trivially on the last quotient
by duality. We can use the same change for every choice of the last
block. This argument uses only the polar form in even characteristic.
In the new coordinates the last block has the form $ZA'$ with
$Z^*=\pm Z$ (the sign is fixed by the form). Semisimplicity requires
$Z$ to belong to the image of $Z\mapsto AZ(A')^{-1}-Z$.
The operator $Z\mapsto \mu^{-1}AZA^*$ preserves the indicated
symmetry space and is semisimple. In the Hermitian case the symmetry
space is a form of the full matrix space over $\F_q$, giving at most
$Q^{h(A,A')/2}$ choices. In the bilinear case diagonalize $A$ over
the algebraic closure, changing the dual basis accordingly. The
positions with $\lambda_i\lambda_j\ne\mu$ occur in transposed pairs
apart from the diagonal. At most $s$ diagonal positions occur.
For $2s\ge n$ this follows from $m\le s$. For $2s<n$ the normalized largest eigenspace cannot be totally
isotropic, so $\mu=1$, and at most $s$ eigenvalues of $A$ differ
from one. Thus the bound is $Q^{h(A,A')/2+s/2}$ in the bilinear case.

For orthogonal groups the corner contributes at most $Q^{h(A,A')/2}$.
Indeed the alternating matrices in the image have dimension
at most $h(A,A')/2$ by the same count of unordered pairs.
This suffices in odd characteristic. In characteristic two
decompose $W$ into $\ker(A^2-\mu I)$ and its $A$-invariant
complement. The first diagonal block of $Z$ vanishes by the
image condition. The quadratic form on $W$ is the square of
a linear functional, so it vanishes on the complement by
similarity. For fixed mixed block, the quotient of two lifts
adds the difference of their second diagonal blocks to the
dual section. Preservation of the quadratic form there forces
this difference to be alternating. Hence replacing the second
diagonal block by an alternating one gives at least as many
choices, since the image condition respects the block decomposition.

Since $D=2D(A)+D(B)+4h(A,B)+2h(A,A')$ by duality, the resulting
bound is
\[
 Q^{D/4+u/2} Q^{-D(B)/4}\prod_i Q^{-D(A_i)/2},
\]
where $u=0$ except in the symplectic case, when $u$ counts the
allowed diagonal positions. This proves \eqref{semi}.

\subsection*{Unipotent lifts}
\begin{lemma}\label{lem:paired-lifts}
Let $V$ have dimension $n$ over $\mathbb F_Q$ and carry a
nondegenerate alternating or Hermitian form, or a quadratic form
with nondegenerate polar form. In the Hermitian case $Q=q^2$.
Choose a flag of totally isotropic subspaces (totally singular in
the quadratic case), extend it by the orthogonal complements in
reverse order, and prescribe the induced operators on all successive
quotients, including the middle quotient if present.
Fix a unipotent Jordan type $\lambda$, let $s=n-\lambda'_1$ and
let $D=n^2-\sum_i(\lambda'_i)^2$, where $\lambda'_i$ is the
length of column $i$. The number of unipotent isometries of type
$\lambda$ preserving this flag and inducing the prescribed operators
is at most
\[
 n^s Q^{D/4+s/2}.
\]
The term $s/2$ in the exponent can be omitted for quadratic forms
and replaced by $s/4$ for Hermitian forms.
\end{lemma}

\begin{proof}
If such isometries exist, the prescribed operators are unipotent.
Triangularize those on the totally isotropic half of the flag and
refine this half to a flag with one-dimensional steps. Adjoining its
orthogonal complements gives a flag preserved by all the isometries
being counted. We count from the middle outwards. The initial
operator on the middle quotient is fixed. At each step a hyperbolic
pair is adjoined, with the isometry acting trivially on the two new
one-dimensional quotients.

Suppose that the current isometry is $y$ on a space of dimension
$a$, with $M=y-I$ of Jordan type $\mu$. In a basis consisting of
an isotropic vector, a basis for the current space and the paired
isotropic vector, an extension $x$ has
\[
 N=x-I=
 \begin{pmatrix}
  0&r&b\\
  0&M&v\\
  0&0&0
 \end{pmatrix}.
\]
Here $v$ is a column of length $a$. Preservation of the pairings
of the last vector with the middle space determines $r$ from $v$.
There are at most $Q^\delta$ choices for $b$, with $\delta=1,1/2,0$
in the alternating, Hermitian and quadratic cases, respectively.
Indeed the Hermitian form prescribes its trace and the quadratic
form determines it.

The restrictions to the first $a+1$ coordinates and the quotient
by the first coordinate have the same Jordan type. The form pairs
these two spaces perfectly, so their operators are inverse duals,
with a field automorphism in the Hermitian case. This common
partition is obtained from $\mu$ by adding one box, say in column
$j$. The type of $N$ is obtained by adding a further box, say
in column $k$. For $1\le t<j$, both one-sided extensions increase
the rank of $M^t$ by one. In $N^t$ the extra row is therefore
independent of the rows of $M^t$ and the extra column is independent
of its columns. Hence $\operatorname{rank}N^t=\operatorname{rank}M^t+2$
for these $t$, which gives $k\ge j$.

Write $b_i=\mu'_i$, with zero lengths allowed. At $t=j$ the
one-sided extension by $v$ does not increase the rank, so that
$M^{j-1}v\in\operatorname{im}M^j$. This condition has codimension
$b_j=\operatorname{rank}M^{j-1}-\operatorname{rank}M^j$. Thus
there are at most $Q^{a-b_j+\delta}$ extensions for this pair
of boxes.

In fact $k\le j+1$. Write $e,f$ for the outer basis vectors.
Replace $f$ by $f+z+ce$ with $z$ in the middle space and
$v+Mz\in\ker M^{j-1}$. Choose $c$ to preserve the form on $f$
by the same trace or quadratic equation, and adjust the middle
basis by multiples of $e$ to restore orthogonality. This preserves
$M$ and replaces $v$ by $v+Mz$. Now the last column of $N^{j+1}$
vanishes, so $\rank N^{j+1}=\rank M^{j+1}$ as required.
For $j=1$ both $v$ and $r$ now vanish. Thus $k=1$ for zero
corner and $k=2$ otherwise. With the basis change fixed for each
original $v$, this allows at most one and $Q^\delta-1$ choices,
respectively.

Let $D_0$ and $D_1$ denote the values of $D$ for the old and new
partitions. Directly from the column lengths,
\[
 \frac{D_1-D_0}{4}
 =a+\frac12-\frac{b_j+b_k+\mathbf{1}_{j=k}}2 .
\]
For $j=k=1$ the improved exponent equals this quantity. When
$j<k$ the excess of $a-b_j+\delta$ over this quantity is at most
$\delta-1/2$, since $b_j\ge b_k$. When $j=k>1$ the excess is
$\delta$. In all cases it is at most $\delta/2$ times the number
of new boxes outside the first column. The sum of these numbers
is at most $s$. For a fixed chain of partitions the number of
isometries is therefore at most $Q^{D/4+\delta s/2}$.
Extending the chain down to the empty partition by a fixed chain
for the prescribed middle type gives a standard tableau of shape
$\lambda$. The entries outside the first column determine the
tableau, so there are at most $n^s$ chains.
\end{proof}

\subsection*{Semilinear contributions}
Let $\sigma$ be a nonidentity field automorphism of prime order $r$
of $\F_Q$, and set $a=1-1/r$. A semilinear lift $X$ of a projective
element of order $r$ with field part $\sigma$ satisfies $X^r=cI$.
Here $c$ belongs to the fixed field. Rescaling by a scalar with
prescribed norm, we can take $X^r=1$. Semilinear descent, as in
Section~\ref{sec:large-linear}, gives a basis in which $X$ acts as
$\sigma$. In this basis the matrix of the form has entries in the
fixed field up to a common factor, since its $\sigma$-image is
proportional to it. For a projective centralizer element a matrix
representative is likewise defined up to scalar over the fixed field.
For a prescribed multiplier, the images of successive basis vectors
must satisfy the pairings with all previously chosen images. On
the fixed field these impose $j$ independent conditions after $j$
vectors have been chosen, since the form remains nondegenerate and
the field involution restricts to an automorphism of that field.
Write $Q_0=Q^{1/r}$. The $Q_0-1$ possible multipliers cancel
the scalar representatives over the fixed field. We obtain
\begin{equation}\label{fieldclass}
                    |\bar X^T|\ge Q^{a n(n-1)/2-3/2}.
\end{equation}
Indeed, for symplectic and unitary groups the pairing count
bounds the centralizer by $Q_0^{n(n+1)/2}$. In the symplectic
case $|T|\ge Q^{n(n+1)/2-1}$. In the unitary case
$|T|\ge Q^{n^2/2-3/2}$, since $Q=q^2$ and
\[
 \prod_{i=2}^n(1-(-q)^{-i})
 \ge (1+q^{-3})\left(1-\frac1{q^2-1}\right)
 \ge\frac34\ge\frac{q+1}{q^2}.
\]
Now $1/r\le a$. For an orthogonal group the quadratic form
itself descends up to scalar, even in characteristic two.
Its coefficients are taken to a common multiple of themselves,
so divide by any nonzero coefficient. The centralizer has order
at most $3Q_0^{n(n-1)/2}$ by the orthogonal group orders, and
$|T|/Q^{n(n-1)/2}$ is at least $1/2$ for even $Q$ and $1/5$
otherwise. Here $Q\ge4$ and odd $Q$ is at least nine.

Fix the field part, diagonal tuple and multiplier. With respect
to the three sections
\[
              W,\qquad W^\perp/W,\qquad V/W^\perp,
\]
the action on the last is forced by the action on $W$.

We give the details for the remaining entries. Ratios of two lifts
with the same three diagonal blocks and multiplier are upper
unitriangular isometries for the three-block decomposition.
The block in position $(1,2)$ gives an additive quotient in
$\operatorname{Hom}(W^\perp/W,W)$, with the block in position $(2,3)$
determined by it. The kernel consists of matrices with just the
corner block $Z$ above the diagonal, where $Z^*=\pm Z$. We use
the full group preserving the polar form in the even-characteristic
orthogonal case. Both layers are invariant under conjugation by $X$.
On each layer, if the preceding choices are fixed, the difference
$v$ between two possible solutions satisfies
\[
                 (1+F+\cdots+F^{r-1})v=0,
\]
where $F$ denotes conjugation by one solution on the layer. This
follows by expanding the $r$th power of the second solution.
On the first layer $F$ extends to a $\sigma$-semilinear operator of
order dividing $r$ on the entire rectangular matrix space, so there
are at most $Q^{a m w}$ choices.

On the corner layer the same argument gives at most
$Q^{a m(m+1)/2}$ choices for bilinear forms, as its dimension
is at most $m(m+1)/2$. For Hermitian forms it is a space of
dimension $m^2$ over $\F_q$. If $r$ is odd, $\sigma$ restricts to
an automorphism of order $r$ there and descent again applies.
If $r=2$, choose a basis of $W$ fixed by the normalized $X$ and
use its dual on the last quotient. On the corner layer $F$ then
has the form $Z\mapsto b\overline Z$ for a scalar $b$, where the
bar denotes the involution of $\F_{q^2}$. On each pair of off-diagonal
entries the equation $v+F(v)=0$ gives at most $q$ choices, since one
entry determines the other and $z+b\overline z=0$ has at most
$q$ solutions. Allowing every diagonal entry gives at most
$q^{m(m-1)/2+m}=Q^{m^2/4+m/4}$ choices, as required.

\subsection*{The dimension bound}
\begin{proposition}\label{forms28}
Let $T$ be a simple unitary, symplectic or orthogonal group
of natural dimension $n\ge28$. Then $T$ satisfies \textup{$(*)$}.
\end{proposition}
\begin{proof}
We first bound the linear contribution to $M_T(H)$ by $1/4$.
Group the elements by the $\GL_n(Q)$-class of a chosen lift.
For each such class it suffices to bound the total number in $H$
and use a common lower bound on the sizes of the constituent
$T$-classes, since $\sum_i x_i^5\le(\sum_i x_i)^5$ for $x_i\ge0$.
Write $D_s=\max(ns,2s(n-s))$, so $D\ge D_s$.

\smallskip\noindent
\emph{Class sizes.}
Write $\delta=0$ for orthogonal groups in odd characteristic
and $\delta=1$ otherwise. Also write $\nu=0$ for $Q=2$ and
$\nu=1$ otherwise. For semisimple and unipotent lifts we use the respective class size bounds
$Q^{D/2-c_s^s}$ and $Q^{D/2-c_s^u}$, where
\[
 c_s^s=\begin{cases}s+2&2s<n,\\ n+1+\nu&2s\ge n,\end{cases}
 \qquad
 c_s^u=\begin{cases}
 \min(2s+2,n+1)&\delta=0,\\
 \min(s+\epsilon_s,\lceil n/2\rceil+3)&\delta=1,
 \end{cases}
\]
for semisimple and unipotent elements, respectively. Here
$\epsilon_s=3$ if $Q=2$ and $n-2s<6$, and $\epsilon_s=2$
otherwise.

The order formulas for $I_0$ give $|I_0|\ge Q^{n(n-1)/2-1}$.
Indeed the orthogonal factors remaining after the leading power
contribute at least $(1-Q^{-14})(1-1/(Q^2-1))$, with a further
divisor of at most two for odd $Q$. Thus the centralizer estimate
$Q^{(n^2-D+n)/2}$ from \eqref{bigclass} gives the loss $n+1$.
In the semisimple case with $2s\ge n$ we allow another factor
of $Q-1$ for conjugation to scalar multiples. In all other
cases a projective centralizer centralizes the lift. For symplectic
groups the estimate $|I_0|\ge Q^{n(n+1)/2-1}$ suffices, and for
unitary groups $|I_0|\ge Q^{n^2/2-1}$ already gives loss $n/2+1$.

For orthogonal and unitary groups, split off a nondegenerate
summand of dimension $l$ in the fixed space, complementary to
its radical. For a unipotent lift these are the blocks of length
one, since the perpendicular of the fixed space is the image of
$x-I$. Thus $l\ge n-2s$. For a normalized semisimple lift
$l=n-s$. Count first the images of the complementary summand
as in \eqref{bigclass}. The last $l$ images give an isometry onto
the perpendicular of the chosen image. The number of choices is at most
$3Q^{l(l-1)/2}$ in the orthogonal case and $3Q^{l^2/2}$ in the
unitary case, in place of $Q^{l(l+1)/2}$. For $l\ge6$ the
orthogonal factor $3$ may be replaced by $2$, since
$(1+Q^{-l/2})(1-Q^{-2})\le1$. This proves the semisimple
bounds and leaves only orthogonal unipotents in even characteristic.

In that case $x$ is an involution and $s\le n/2$. Let $P$ be the
quadratic form, with polar form $(\, ,\, )$, and write
$U=\ker(x-I)$. Inside the symplectic group the centralizer of
$x$ contains $v\mapsto v+a(v,u)u$ for every $u\in U$ and
$a\in\F_Q$. These maps change $P(v)$ by
$(a+a^2P(u))(v,u)^2$. For $Q\ge4$, each line of $U$ therefore
gives at least $Q/2-1$ distinct nonzero changes, all different
for different lines. The orbit of $P$ has size at least
$Q^{n-s}/3$. For $Q=2$ the orbit has at least as many elements as
there are zeros of $P|_U$, including zero. Their proportion is
at least $1/4$, and at least $7/16$ if $n-2s\ge6$. Indeed the
polar radical on $U$ has dimension $s$. If the quadratic form is
nonzero there, exactly half the vectors are zeros. Otherwise
use the zero count for the nondegenerate quotient of dimension
$n-2s$, with proportion $1/2\pm 2^{-(n-2s)/2-1}$ in positive
dimension. Since $|I_0|\ge(3/5)Q^{n(n-1)/2}$ in this case,
dividing the symplectic centralizer bound by these orbit sizes
gives the claimed estimate.

\smallskip\noindent
\emph{Dimensions at least $160$.}
Write $\ell=\log_2 n$. For each class of lifts we have at most
$Q^{D/4+u}$ elements in $H$, where
\[
 u=1+(\ell+1/2)s+\min\{(2\ell+5)s,9n/4\}.
\]
Indeed, allow $Q$ multipliers and apply \eqref{semi} and
Lemma~\ref{lem:paired-lifts}. For $s<n/2$ normalize the largest
eigenvalue to one and use Lemma~\ref{lem:diagonal-count} on
the diagonal image. For the second bound in that lemma,
\[
 (n+1)Q^9+(n+1)^2Q^{9/2}
 \le (Q/2)^9\big(512(n+1)+23(n+1)^2\big)
 \le Q^{2\ell+5},
\]
since the parenthesis is at most $32n^2$ and $2\ell+5\ge9$. For $s\ge n/2$ the minimum is $9n/4$.

As in Section~\ref{sec:large-linear}, at most $2Q^{2s}$ types
suffice for each support. Set $c_s=\max(c_s^s,c_s^u)$.
Since $3\ell+11/2\le3n/16$ and $\ell+1/2\le n/20$,
the contribution at support $s$ is at most $Q$ to the power
\[
 1+2s+5u-3D_s/4+4c_s\le
 \begin{cases}
 18+(10-3n/8)s & s\le n/8,\\
 14+61n/4+(2+n/4)s-3D_s/4 & s>n/8.
 \end{cases}
\]
Here $D_s\ge7ns/4$ and $c_s\le2s+3$ in the first range,
and $c_s\le n+2$ in the second. The second expression is convex
up to $n/2$ and then decreasing. Evaluating at $n/8$ and $n/2$
shows that both bounds are at most $-n/8$. Thus the sum is
at most $nQ^{-n/8}<1/4$.

\smallskip\noindent
\emph{Dimensions $28$ through $159$.}
Here we count the primitive blocks on which an element acts
nontrivially and retain the first two columns of its unipotent
partition.
Let $p_0=2$ for $Q=2$ and $p_0=3$ otherwise. All logarithms
below are to base $p_0$. For a solvable completely reducible
linear group of degree $d$ we bound the number of elements with
$\rank(x-I)\le t$ by $Q^{A(d,t)}$. Use the polynomial
\[
 P_e(z)=1+p_0^{9e/4}z^{\min(e,2\lceil e/4\rceil)}.
\]
Write $p_{ei}$ for its coefficients. Set $C(0,k)=1$ for $k\ge0$
and define
\[
 C(d,k)=\max_{1\le e\le d}\sum_{i=0}^k p_{ei}C(d-e,k-i),
 \qquad A(d,t)=\min\{9d/4,\log C(d,2t)\}.
\]
To justify this recurrence, decompose each irreducible summand
into primitive blocks as in Lemma~\ref{lem:diagonal-count}.
Mark the blocks moved or acted on nontrivially. A cycle of
length $l>1$ on blocks of dimension $e$ contributes at least
$(l-1)e\ge le/2$ to the rank. A marked fixed block contributes
at least $\lceil e/4\rceil$. Thus the sum of the exponents of
$z$ is at most twice the rank. For a prescribed set of marked
blocks of total dimension $b$, the subgroup fixing all other
blocks pointwise has order at most $Q^{9b/4}$. Its permutation
kernel acts on each marked block inside a primitive solvable
group, and the factors $24^{-1/3}$ in Wolf's bound absorb
the permutation order as in Lemma~\ref{lem:diagonal-count}.
Now use induction and $\sum x_i^a\le(\sum x_i)^a$ for
$a=\log Q\ge1$.

On the middle section let $A_0(w,t)=A(w,t)$ with two refinements:
\[
\begin{split}
 A_0(w,1)&=\min\{A(w,1),w,\log(wp_0^5+w^2p_0)\},\\
 A_0(w,2)&=\min\{A(w,2),2w+1\}.
\end{split}
\]
Here we count elements of rank exactly $t$ after subtraction
of the identity. An isometry differing from the identity by a
map of rank one fixes the perpendicular of its image line
pointwise, with at most $Q-1$ choices per line. The other
rank-one bound follows as in Proposition~\ref{linear2}. On a
primitive block of dimension $e\le3$ there are at most
$(Q^e-1)^2/(Q-1)\le eQ^5$ maps of rank one. In dimension
four at most one linear functional occurs for each image line
and prescribed exceptional eigenvalue, since there are no
transvections. For larger blocks use
Lemma~\ref{lem:primitive-space}. The remaining possibility is
a transposition of lines.

For rank two, the image plane has at most
$Q^{2(w-2)}/((1-Q^{-1})(1-Q^{-2}))$ choices. With $R$ a
matrix whose columns span it, and $G$ the Gram matrix, the
isometry has the form $I+RZR^*G$ with $Z$ invertible, since
its fixed space is the perpendicular of the plane. Thus
\[
 Z^{-1}+\eta(Z^{-1})^*=-R^*GR
\]
where $G^*=\eta G$. This gives at most $Q^3$ choices, and
only $Q$ for a symmetric form in odd characteristic.
These counts give the stated bound and even $Q^{2w-2}$ in
the latter case. In the unipotent sum take $A_u=A_0$, with
$A_u(w,2)$ reduced to $\min(A_0(w,2),2w-2)$ for $\delta=0$,
and $A_u(w,1)$ reduced to
$\min(A_0(w,1),\log\max(1,3\lfloor w/2\rfloor))$ for $Q=2$
by Proposition~\ref{linear2}.

\smallskip\noindent
\emph{Unipotent classes.}
In the sums below $t$ is the rank of the middle block minus
the identity, $0\le t\le\min(s,w)$ and $s-t\le2m$.
Set $r=\lfloor(s-t)/2\rfloor$.
The sum of the diagonal ranks on $W$ is at
most $r$, since the dual blocks have equal ranks. In the proof of
Proposition~\ref{nextlinear} we bounded the product of the weights
of the unipotent classes on these blocks by $Q^{b_r}$, where
$b_0=0$, $b_1=\min(2+m/4,3)$ and $b_r=2r+m/4$ for $r\ge2$.
For a fixed middle operator, changing bases on the successive
quotients of $W$ and applying the dual changes on their partners
preserves the number of isometric extensions of any fixed global
type. Thus we may count extensions with every diagonal block on
$W$ upper unitriangular and multiply by the upper bound for the
product of weights. This amounts to refining the flag on $W$ to
one-dimensional steps. As before, in even characteristic for
orthogonal groups we count using the alternating form.

In the proof of Lemma~\ref{lem:paired-lifts} the initial partition
on the middle space already contributes at least
$\max(wt,2t(w-t))$ to $D$, leaving $s-t$ new boxes outside
the first column.

Delete the first column of $\lambda$ to obtain a partition
$\mu$ of $s$. Fix a tableau on the middle partition. Since
$j\le k$ within each pair, the number of boxes outside the first
column in each pair determines all the entries in that column.
The other entries, in relative order, give a standard tableau of
$\mu$. Thus the number of chains is at most $C_{m,t} f_\mu$, where
$C_{m,t}=[z^{s-t}](1+z+z^2)^m$. The intersection for this type
is bounded by $Q^{D/4}f_\mu U_{s,w}^{\log Q}$, where
\[
 U_{s,w}=\sum_t C_{m,t}
 p_0^{A_u(w,t)-\max(wt,2t(w-t))/4+b_r+\delta(s-t)/2}.
\]
Here $\delta=0$ uses the quadratic estimate on a totally singular
flag. For $Q=2$ only involutions occur, so $2s\le n$ and $2t\le w$.

To sum $f_\mu^5 p_0^{-3D/4}$ over the types, note that
$D=s(2n-s)-\sum_i(\mu'_i)^2$. A first column of height $h$
in $\mu$ contains the smallest entry, leaving at most
$\binom{s-1}{h-1}$ choices for its other entries. Thus the sum
is at most $P_s=p_0^{-3s(2n-s)/4}R(s,n-s)$, where $R(0,l)=1$
and for $s>0$
\[
 R(s,l)=\sum_{h=1}^{\min(s,l)}
 \binom{s-1}{h-1}^5 p_0^{3h^2/4}R(s-h,h).
\]
Indeed $l$ bounds the first column height, and deletion leaves
all columns of height at most $h$. For $Q=2$ retain only $h=s$,
since $\mu$ has just one column.

\smallskip\noindent
\emph{Semisimple classes.}
For a fixed support $s$, sum $Q^{-D/4}$ over the semisimple
elements in $H$ under consideration, choosing one lift per element.
As in Proposition~\ref{nextlinear}, the diagonal tuple and multiplier
determine the polynomial. The refined count in the proof of \eqref{semi} thus
bounds the entire weighted sum by $S_{s,w}^{\log Q}$ as follows.

For $2s<n$ scale the dominant root to one. The multiplier is one.
With $t=\rank(B-I)$ we have $r=\rank(A-I)=(s-t)/2$ by duality
and splitting. At most $r$ diagonal positions can vary in the corner.
Since $D(B)\ge2t(w-t)$, take
\[
 S_{s,w}=\sum_t p_0^{A_0(w,t)-t(w-t)/2+
                     \min\{A(m,r),3m/2\}+r/2}.
\]
Sum over $0\le t\le w$ with $r$ integral in $[0,m]$.
For $Q=2$ exclude $r=1$ and $t=1$, impossible for semisimple
matrices. The term $3m/2$ uses the total diagonal weight in
Proposition~\ref{nextlinear}.

For $2s\ge n$ allow all multipliers and all $m$ diagonal
positions. On the middle space separate scalars, elements
of support at least $w/2$ and those of smaller positive support.
In the second case $D(B)\ge w^2/2$. In the third, scaling the
dominant eigenvalue to one gives an isometry, since its
eigenspace is not totally isotropic. Thus we may take
\[
 S_{s,w}=p_0^{2m+\nu}\left(p_0+p_0^{9w/4-w^2/8}
 +\sum_{1\le t<w/2}p_0^{1+A_0(w,t)-t(w-t)/2}\right).
\]

Each semisimple class contributes at most $Q^{4c_s^s-3D_s/4}$
times the fifth power of its weighted intersection. Summing
before taking fifth powers removes any dependence on the number
of polynomials. Combining the two estimates, the linear
contribution is at most the following sum raised to $\log Q$.
\[
 \sum_{s=1}^{n-1}\left(P_s p_0^{4c_s^u}\max_w U_{s,w}^5+
 p_0^{4c_s^s-3D_s/4}\max_w S_{s,w}^5\right)<1/4 .
\]
The program \texttt{active38.py} evaluates these sums with
upper rounding to multiples of $2^{-45}$, using integer roots
for fractional powers. The maxima occur at $n=28$ and are
less than $0.178$ at two and $0.022$ at three.

\smallskip\noindent
\emph{Field automorphisms and regular orbits.}
The following field estimate works already for $n\ge20$.
For fixed field part of order $r$, let $a=1-1/r$.
The number of choices on $W$, including its diagonal, is at
most $Q^{a m^2/2+3m/2}$ by the flag count in
Proposition~\ref{nextlinear}. The middle contributes at most
$Q^{9w/4}$. Since $X^r=1$, the multiplier has norm one.
The number of possible multipliers is thus at most the number
of normalized lifts of each projective element. Including
the rectangular and corner blocks gives the exponent
\[
 a n^2/4+2m+9w/4-aw^2/4\le a n^2/4+n+25/8.
\]
By \eqref{fieldclass}, summing over at most $Q$ field parts
gives a contribution of at most
\[
 Q^{181/8+(5+2a)n-3an^2/4}
 \le Q^{181/8+6n-3n^2/8}<1/16,
\]
where the exponent is maximized at $a=1/2$.
Thus for $n\ge28$ we have $M_T(H)<3/8$, and for $n\ge160$
\[
 M_T(H)\le nQ^{-n/8}+Q^{181/8+6n-3n^2/8},
\]
which tends to zero uniformly in $Q$ and $H$.

For the order of $T\cap H$ count isometric lifts. The last
diagonal section is forced by the first. The upper blocks and
the diagonal therefore give an exponent at most
\[
 m^2+mw+m/2+9(m+w)/4
 =n^2/4+11n/8+7w/8-w^2/4\le n^2/4+11n/8+4/5.
\]
Using $[L:B_i]=[T:T\cap B_i]$ and the order bounds at the
start of this section gives, for $n\ge16$,
\[
 \frac{\prod_i[L:B_i]}{|L|}
 \ge Q^{3n^2/4-79n/8-23}\ge Q^7.
\]
Now \eqref{holder} and \eqref{number} give more than five regular
orbits for $n\ge28$.
\end{proof}

\section{Dimensions ten through twenty-seven}
For $10\le n\le27$ and a solvable subgroup $H\le\Aut(T)$
we shall prove
\[
 M_T(H)<\underbrace{\tfrac14}_{\text{semisimple}}
       +\underbrace{\tfrac1{20}}_{\text{unipotent}}
       +\underbrace{\tfrac1{16}}_{\text{field}}<\tfrac38.
\]
Section~\ref{sec:smaller-dimensions} completes the estimates in dimension ten.
We first count semisimple elements by the multiplicities of their
eigenvalues. Over $\F_2$ and $\F_3$ in dimensions at most fourteen
we also keep the irreducible factors of the characteristic polynomial.
We use the notation of Section~\ref{formsec}.
For $n\ge11$, the order estimates for $I_0$ used in
Proposition~\ref{forms28} continue to hold with
$1-Q^{-6}$ in place of $1-Q^{-14}$.

\subsection*{Semisimple elements}
\begin{lemma}\label{semiform15}
Let $11\le n\le27$. If $n\ge15$ or $Q\ge4$, the semisimple
contribution to $M_T(H)$ is less than $1/4$.
\end{lemma}
\begin{proof}
Write $q=\min(Q,5)$ for the base of the numerical estimate.
For $Q>5$ we compare each positive sum at $Q$ with the
corresponding power $\log_5 Q$ of the bound at $5$, as in
Proposition~\ref{forms28}. Consider the partition
$a_1\ge\dots\ge a_h$ of $n$ formed by the multiplicities of the
distinct eigenvalues, where $h\ge2$. Let $s=n-a_1$ and
$D=n^2-\sum_i a_i^2$. For each partition we shall bound the contribution at the base by
\[
              N L^4 q^{-3D/4}\max_w S_{s,w}^5.
\]
Group the classes by the characteristic polynomial and
multiplier of a chosen lift. Let $N$ bound the number of
such pairs, weighted in the unitary case as below.
The factor $L$ measures the loss in the class
size relative to $Q^{D/2}$, including the corner allowance
described below. Indeed, for fixed polynomial and multiplier,
if the class sizes are at least $b$ and the total intersection
has size at most $a$, the contribution is at most $a^5/b^4$.
The powers of $Q$ in $a$ and $b$ are $D/4$ and $D/2$, giving
$5D/4-4D/2=-3D/4$. We use the weights on the blocks $A_i$ and $B$ from the
proof of \eqref{semi} to form $S_{s,w}$.

\smallskip\noindent
\emph{The corner and the isometry factors.}
For $2s<n$ the dominant root is rational. Scale it to one.
Its eigenspace is not totally isotropic, so $\mu=1$. Write
$r=\rank(A-I)$ on $W$. In the symplectic case the additional powers $Q^{r/2}$ or
$Q^{m/2}$ in the corner count of Proposition~\ref{forms28}
can be included in $L$ as $Q^{5r/8}$ or $Q^{5m/8}$,
respectively. No extra power occurs for the other forms.

For the orthogonal groups set $c=n^2-D$. We bound the ordinary isometry
centralizer relative to $Q^{c/2}$. Dual pairs of primary spaces contribute a factor of at most one
to this ratio. On a self-dual primary space of degree $e$
and multiplicity $a$, the adjoint on the extension field sends
the eigenvalue $\lambda$ to $\mu/\lambda$. When this is
nontrivial, $e$ is even and the centralizer is unitary over the
subfield of order $Q^{e/2}$, so the corresponding factor is at most
$1+Q^{-e/2}$. When $\lambda^2=\mu$ the centralizer is orthogonal
over the extension field. These descriptions follow by writing
the form as the trace of the extension-field form: the pairings
of $bu$ with $v$ for all field scalars $b$ determine its value
at $(u,v)$ by nondegeneracy of the trace. In characteristic
two the only factor with trivial adjoint is the rational
eigenvalue $\sqrt\mu$ and we retain the quadratic form there.

In passing from $\mathrm O$ to $\Omega$ an ordinary
orthogonal conjugacy class of such a lift splits into at most
two orbits, and stays intact if a rational
root satisfies $\lambda^2=\mu$. In characteristic two this follows
from the index two and a symmetry on the fixed summand when present.
In odd characteristic it suffices to find a centralizing rotation
of nonsquare spinor norm. A rational fixed root then supplies
a reflection as well.

Indeed the centralizer contains the rotations of a plane over
some extension $E$ of $\F_Q$. Take dual lines in paired spaces,
a Hermitian line viewed over the fixed field, or a nondegenerate
plane in a factor with trivial adjoint. In the last case, if
there are only such factors, one has dimension at least two
since there are at most two roots and $n\ge3$.
On this plane the ground form is the trace of a quadratic form $P$.
An $E$-reflection with negative line $Eu$ has ground spinor norm
equal to the Gram determinant of $t\mapsto\operatorname{Tr}_{E/\F_Q}
(P(u)t^2)$, hence a constant times the norm of $P(u)$ modulo
squares. Multiply two reflections with values in opposite square
classes. Both values occur, and the norm preserves square classes
since it sends a generator to a generator.

The order formulas give $|I_0|\ge Q^{n(n-1)/2}/3$ in the
orthogonal case, and at least $(3/5)Q^{n(n-1)/2}$ for $Q=2$.

\smallskip\noindent
\emph{Small diagonal blocks.}
Extend $P_d,J_d$ of Lemma~\ref{orders56} to $d\le27$ by using
$b_k=3^{k-1}$ for $k>6$ and
\[
 c_e=e^2\prod_{r^i\parallel e}|\mathrm{Sp}_{2i}(r)|,
\]
where $r$ is prime. Replace the factor for $(r,i)=(2,2)$
by $72$ and, for $e=8,16$, replace the sole factor by
$R_{2i}$ of Proposition~\ref{linear2} at $q=2$.
Indeed when $e$ is a power of two the action of $C/F$ on
$F/A$ is faithful even on the direct sum of its composition
factors. The kernel there is a normal $2$-group. Its preimage in
$C$ is nilpotent, being a $2$-group modulo the central odd
part of $A$, so it lies in $F$. Thus Wolf's bound applies.
The other cases follow from the same proof as
Lemma~\ref{orders56} and Dixon's bound.

We describe the computation at $q=2,3,4,5$, with the last
base covering $Q\ge5$ by taking powers $\log_5 Q$ as before.
At this last base use the starred versions of $P_d,J_d$.
Set $u=q-1$, $v=q-2$ for $q<5$ and $u=v=q$ otherwise.
Let $G(0)=1$, $G(w)=\max_{1\le d\le w}J_dG(w-d)$.
We use the recurrence $C(d,k)$ of Proposition~\ref{forms28}
with $j=\lceil e/4\rceil$ and polynomial
\[
 1+b z^{2j}+3P_e z^{\min(e,2j+2)}
\]
in dimension $e$. Use just one for binary lines, which can
only be trivial summands. A stationary nonidentity block has
rank at least $j$ after subtracting the identity. For rank $j$
take $b=P_e$, divided by $q-1$ if $2j<e$ since the dominant
root determines the scalar lift. Take also the minimum with
$v,q(q+1)v,(q^4-1)/(q-1)$ for $e=1,2,4$, respectively, by
Proposition~\ref{linear2}. In dimension four a rank-one
perturbation must be an involution by Lemma~\ref{lem:primitive-space}. The last term covers
all remaining blocks. Among $k$ such blocks the permutation
has at most $3^k$ choices by Dixon's bound. Each moved cycle
contributes at least half its dimension to the rank, and each
stationary block here contributes at least $j+1$.

Let $B(w,t)=\min\{G(w),C(w,2t)\}$, taking also the minimum with
$q^w$ and $wq^5+w^2q$ at $t=1$, as in
Proposition~\ref{forms28}. This bounds the middle count for
normalized rank $t$. To bound the sum of the weights on the
first half use $W(0,0)=1$, $W(m,r)=0$ for $r>m$ and
\[
\begin{split}
 W(m,r)&=\max_{1\le d\le m}\sum_{a=0}^{\min(d,r)}
 V(d,a)W(m-d,r-a),\\
 V(d,a)&=\begin{cases}
 1&a=0,\\
 q^{-a(d-a)}\min\{J_d,C(d,2a)\}&0<a<d,\\
 v+J_dq^{1-d}&a=d .
 \end{cases}
\end{split}
\]
For $q=2$ we set $B(w,1)=V(d,1)=0$.
The bound for $a=d$ separates scalars and uses $D\ge2(d-1)$
otherwise.

Finally define
\[
 Y_w=u\left(1+\sum_{1\le t<w/2}
 B(w,t)q^{-t(w-t)/2}\right)+G(w)q^{-w^2/8}.
\]
This bounds the sum of all middle weights by the same separation
of supports as in Proposition~\ref{forms28}. We now estimate $N$
and $L$ before combining these weights.

\smallskip\noindent
\emph{Unitary classes.}
Write $r=\sqrt Q$. Normalize the multiplier to one.
We may sum over ordinary unitary classes and divide by $r+1$.
Indeed, above a projective $T$-class of size $b$ meeting $H$
in $a$ elements, each ordinary $\mathrm{SU}$-orbit of lifts
maps onto the class with constant fiber size $z$. Its contribution
is $(za)^5/(zb)^4=za^5/b^4$, and the fiber sizes sum to $r+1$.
Here and below we use the full inverse image of $H$.

For each multiplicity the distinct roots form a set stable
under $x\mapsto x^{-r}$. There are at most $(r+1)r^{d-1}$
such sets of size $d>0$. Indeed the monic polynomial has
constant term of norm one. Once this term is fixed, opposite
coefficients determine one another by conjugate reciprocity,
with at most $r$ choices for a middle coefficient.
Thus after division by $r+1$ we may use
\[
 N=(r+1)^{h-1},\qquad L=(1+r^{-1})^{h-1}/(1-r^{-2}).
\]
Indeed the normalized unitary order is at least
$(1+r^{-1})(1-r^{-2})$ by pairing the remaining terms.
Each primary factor contributes at most $1+r^{-1}$ by the general
linear and unitary orders. At base five use $r=\sqrt5$
in $N$ and $r=3$ in $L$, since the actual $Q$ is a square.

The centralizer supplies every
determinant of norm one. Indeed, on a dual pair its determinants
include $t^{1-\sqrt Q}$ for $t\in\F_Q^\times$ by surjectivity
of the field norm. On a self-dual primary space of degree $e$,
the adjoint is an involution on $\F_{Q^e}$ inducing the
nontrivial involution on $\F_Q$, so $e$ is odd. The norm to
$\F_Q$ maps the group of order $(\sqrt Q)^e+1$ onto the group
of order $\sqrt Q+1$, since
$1+\sqrt Q+\cdots+(\sqrt Q)^{e-1}$ is coprime to $\sqrt Q+1$.
Hence the $\mathrm{SU}$-orbit has the full unitary class size.

\smallskip\noindent
\emph{Bilinear classes.}
First count separately the case where $\lambda\mapsto\mu/\lambda$
fixes two roots. This requires odd characteristic and $h=2$,
since the ratio of these roots has order two. For unequal
multiplicities both roots are rational, and we may take them
to be $1,-1$. Use $(N,L)=(1,3)$.
Indeed for $n\ge8$ the normalized orthogonal order on the
larger space divided by that on the whole space is at most
\[
 \frac{1+Q^{-3}}{(1-Q^{-4})(1-\sum_{i\ge2}Q^{-2i})}<9/8,
\]
and the smaller factor contributes at most $2(1+Q^{-1})$.
For equal multiplicities use $(N,L)=(2,6)$, allowing both
square classes of $\mu$. The normalized ambient orthogonal
order exceeds $1.7$. Each rational factor contributes at most
$2(1+Q^{-2})$, as does the single factor over the quadratic
extension. Allow two for splitting only in the extension case,
and two for conjugacy to the negative in either case.
The symplectic bounds follow immediately from the orders.
No diagonal position in the corner can vary.

In all remaining cases the roots occur in pairs of the same
multiplicity, apart from at most one fixed root. Its multiplicity
$a$ is determined by removing equal pairs from the partition.
Set $a=0$ if there is no such root. Only partitions with
at most one unpaired root can occur. A fixed root is rational, so we
may scale it to one. Otherwise choose the multiplier modulo squares.
For each multiplicity take the polynomial whose roots are
$\lambda+\mu/\lambda$, one per pair of that multiplicity.
These polynomials are rational and recover all the pairs.
Thus with $l=\lfloor h/2\rfloor$ we use
\[
 N=\begin{cases}Q^l&a>0,\\2Q^l&a=0,\end{cases}
 \qquad L=cQ^{(n-a)/2}(1+Q^{-1})^l .
\]
Take $c=6/5$ with two exceptions. For $Q=2,3$ and $a<6$
use $3$, and for $Q\ge4$ and $a=2,3$ use $3/2$.
Double the resulting constant when $a=0$, $h=2$ and $Q$
is odd, allowing conjugacy to the negative. Only involutions
can require this, since opposite lifts have distinct odd powers.

Indeed after splitting the numerator is at most two for $a=0,1$
and at most $2(1+Q^{-\lfloor a/2\rfloor})$ otherwise.
The normalized orthogonal order is at least $1.85$ for
$Q\ge4$ and $6/5$ otherwise. For $Q=2,3$ and $a\ge6$
use $n\ge15$ to bound the ratio by
\[
 (1+2^{-3})(1-2^{-8})^{-1}
 \left(1-\sum_{i\ge3}2^{-2i}\right)^{-1}<6/5.
\]
Each pair of roots contributes at most $1+Q^{-1}$ by the primary
space calculation above.

For symplectic groups the power $Q^{(n-a)/2}$ before the
corner allowance can be replaced by $Q^{-(n-a)/2}$ by the
order formulas. If $2s\ge n$ then $a\le n/2$, so
$n-a\ge m$. The saving therefore covers $Q^{5m/8}$ in this
case and
$Q^{5r/8}$ for $2s<n$, since in the latter case $r\le s/2$
and $a=n-s$.
When $a=0$ we may therefore multiply the intersection bound
by $Q^{-n/2}$ if we keep the displayed $L$, since
$4n-5m/2\ge5n/2$.

\smallskip\noindent
\emph{Choices on the first half.}
Write $\phi_d(q)=\prod_{i=1}^d(1-q^{-i})$ and $\phi_d=\phi_d(q)$.
For a block of dimension $d$ let $p=(p_1,\ldots,p_j)$ run
over the partitions of $d$ with $j\le h$ parts in decreasing
order. Define $\Delta(p)=d^2-\sum_i p_i^2$. There are
\[
 A_h(p)=\frac{h!}{(h-j)!\prod_b m_b!}
\]
labellings by distinct roots, where $m_b$ is the number of
parts equal to $b$. For each labelling use
\[
 F(p)=\min\left\{J_d,\frac{hJ_d}{q-1},\ q^{\Delta(p)}
 \frac{\phi_d}{\prod_i\phi_{p_i}}\right\}.
\]
At a base $q\ge5$ omit the numerator $\phi_d$ unless $j=1$.
After adjoining scalars, at most $h$ multiples of a matrix
have all their roots in the prescribed set, by following one root.
The split class bounds the nonsplit cases by
$\phi_b(q^e)\ge\phi_b(q)^e$ for a primary factor of degree $e$.
When $2p_1>d$ take also the minimum with $J_d/(q-1)$
and $C(d,2(d-p_1))$, since scaling the dominant root to one
selects a unique representative modulo scalars. Set $Z_h(0)=1$. For $m>0$ define
\[
 Z_h(m)=\max_{1\le d\le m} Z_h(m-d)
 \min\left\{\min(h,u)+\mathbf1_{d>1}J_dq^{1-d},\
 \sum_p A_h(p)F(p)q^{-\Delta(p)/2}\right\}.
\]
There are at most $\min(h,u)$ scalars on a block. Every
other matrix counted has $d>1$ and $\Delta(p)\ge2(d-1)$.
Write $Z=Z_h(m)$, except in the paired case with $a=1$,
where $Z=Z_{h-1}(m)$ since the unique fixed root cannot
occur on $W$.

\smallskip\noindent
\emph{Middle weights.}
Set $d_0=w\max(0,w-n+s)$, a lower bound on $D(B)$. In the
paired case take the maximum with
\[
 w^2-\max_{\substack{0\le y\le\min(a,w)\\y\equiv w\bmod2}}
             \left(y^2+(w-y)^2/2\right)
\]
by pairing the nonfixed roots on the middle space. Let $U_w$ bound the number of semisimple middle matrices
with roots in the prescribed set. On a cycle of $j$ primitive
blocks of dimension $e$, the first $j-1$ maps in the containing
wreath product are free. The product around the cycle has
its roots among the $j$th powers of the allowed roots.
Thus the last map admits at most
\[
 z_e=\min\{P_e,hP_e/(q-1)\},\qquad z_1=\min(h,u)
\]
choices. In fact $j\le h$, and for $j=h$ there is at most
one choice. Apply the monic polynomial with these $h$ simple roots to
a nonzero vector in the first block. The first $j$ vectors, starting with the chosen vector,
lie in distinct blocks. For $j=h$ projection back to the
first block forces the cycle product to be the negative
constant term times the identity.

Counting the cycle through the first of $k$ blocks gives
$V_e(0)=1$ and
\[
 V_e(k)=\sum_{j=1}^{\min(k,h)}
 \frac{(k-1)!}{(k-j)!}P_e^{j-1}z_e^{\mathbf1_{j<h}}V_e(k-j).
\]
Take $U_0=1$ and for $w>0$ use
\[
 U_w=\min\left\{G(w),\frac{hG(w)}{q-1},
 \max_{1\le ek\le w} V_e(k)U_{w-ek}\right\}.
\]
Start with $X=\min\{Y_w,U_wq^{-d_0/4}\}$. For $w>0$
and $d_0=0$ take also $X\le h+U_wq^{-(w-1)/2}$ by
separating scalar matrices.

For paired orthogonal classes with $a=0$ the space $W$ is
totally singular even in characteristic two, since the square
of a linear functional giving the quadratic restriction would
require an eigenvalue with $\lambda^2=\mu$. Thus the middle
space is orthogonal. For the $l$ labelled pairs let $b_i$ be
their multiplicities on that space, allowing zero. Write
$d'=w^2-2\sum_i b_i^2$. An upper bound on the weighted sum is
\[
 X_0=\sum_{b_1+\cdots+b_l=w/2}
 \min\left\{U_wq^{-d'/4},\
 \frac{2(1+q^{-1})q^{d'/4-w/2}}{\prod_i\phi_{b_i}}\right\}.
\]
Indeed each assignment gives at most one full isometry class.
A dual pair carries the evaluation pairing, and a self-dual
primary space carries the trace of a Hermitian form, unique
up to equivalence. In characteristic two the quadratic
refinement is unique as well, since the difference of two
refinements is the square of a linear functional and there
is no fixed root. The centralizer has order at least
$Q^{\sum_i b_i^2}\prod_i\phi_{b_i}(Q)$ by the general linear
and unitary formulas. The numerator uses the orthogonal order
bound. Take $X_0=1$ for $w=0$. To allow the symplectic groups
too, replace $X$ by $\min\{X,\max(X_0,Xq^{-n/2})\}$.

Finally use $S_{s,w}=ZX$ for $2s\ge n$. For $2s<n$ take
the minimum of $ZX$ and
\[
 \sum_t\min\{Z,W(m,(s-t)/2)\}
       \min\{X,\min(B(w,t),U_w)q^{-t(w-t)/2}\}.
\]
Here $t=\rank(B-I)$ after normalization, so that $s=2r+t$.
Sum over $\max(0,s-2m)\le t\le\min(s,w)$ of the same parity
as $s$.
For $s=1$ the prescribed exceptional root gives, with
$L_e=(q^e-1)/(q-1)$,
\[
 B(w,1)\le\min\left\{L_w,\
 w\max\left(\frac{q(q+1)}2,\frac{P_3}{3(q-1)},
                    \frac{L_4}4\right)+\binom w2u\right\}
\]
in this sum. The image line determines the isometry.
The second bound counts the primitive blocks and transpositions
as in Proposition~\ref{linear2}, using the scalar quotient
in dimension three. For comparison at the last base we need
only consider dimensions $e\le w$ before taking powers,
so the coefficient $w/e$ is at least one.

For clarity, the comparison at a base $b$ uses
$\alpha=\log_b Q\ge1$. Products, minima and maxima commute
with taking this power, and $\sum x_i^\alpha\le(\sum x_i)^\alpha$
for nonnegative terms. Moreover $Q-1\ge(b-1)^\alpha$ and
$\phi_i(Q)\ge\phi_i(b)^\alpha$. This explains the omission
of the numerator in the class bounds. The same argument applies to $(1+\sqrt Q)^{h-1}$, while
the unitary factor $L$ decreases with $Q$. Finally,
$L_e=1+Q+\cdots+Q^{e-1}$ satisfies the same comparison.

The file \texttt{spectra37.py} sums the bounds over partitions,
rounding fractional powers upwards. The following are upper
bounds in millionths, with $q=5$ covering $Q\ge5$.
\[
\begin{array}{c|rrrr}
q&2&3&4&5\\\hline
\text{bilinear}&104205&5494&74812&92437\\
\text{unitary}&-&-&223721&2925
\end{array}
\]
\end{proof}

\begin{lemma}\label{semismall14}
For $10\le n\le14$ and $Q=2,3$ the semisimple contribution
to $M_T(H)$ is less than $1/4$.
\end{lemma}
\begin{proof}
Write $q=Q$. We retain the characteristic polynomial on every
diagonal block. As in Lemma~\ref{semiform15}, we group
$T$-classes by the polynomial and multiplier $\mu$ of a chosen lift.

We describe the bilinear choices for arbitrary $q$ for later use.
For odd prime order $l$ there is a unique isometric lift of
order $l$. Indeed the multiplier has square $l$th power,
so we may scale to an isometry and then choose the sign.
For each $l\mid q^j-1$ with $j\le n$,
let $f$ be the order of $q$ modulo $l$. The nonidentity roots
fall into $(l-1)/e$ orbits under Frobenius and inversion,
where $e=f$ for even $f$ and $e=2f$ otherwise.
Assign arbitrary multiplicities to these orbits, filling the
remaining dimension with the root one and excluding the identity.
For $l=2$ in odd characteristic use $X^2-\alpha$ with
$\alpha$ one or a fixed nonsquare. Duality fixes both roots
for $\mu=\alpha$ and exchanges them for $\mu=-\alpha$.
The multiplicities agree unless both roots are rational and
individually fixed. In that case take each unordered pair
of positive multiplicities.

Write $d_i$ for the degrees of the distinct irreducible factors,
$p$ for the vector of their multiplicities, and define
\[
 |a|=\sum_i d_i a_i,\qquad D(a)=|a|^2-\sum_i d_i a_i^2
 \quad(0\le a\le p).
\]
Let $a^*$ permute the entries by $\lambda\mapsto\mu/\lambda$,
and let $z(a)$ be the number of scalar multiples preserving the
polynomial specified by $a$. For $q=2,3$ and nonzero $a$ this is one,
except for $l=2$ with equal root multiplicities when it is two.

\smallskip\noindent
\emph{Class size.}
Let $I$ denote the full isometry group, taking the smaller
order when there are two types. For the ordinary centralizer
bound $C(p)$ use the factors of Lemma~\ref{semiform15}.
Two paired factors of degree $d$ and multiplicity $b$ give
$\GL_b(q^d)$. A single self-dual factor gives
$\mathrm{GU}_b(q^{d/2})$ unless $\lambda^2=\mu$, when it
gives the original type of isometry group in dimension $b$
over $\F_{q^d}$. Take the larger orthogonal order here and
omit impossible symplectic dimensions. A class size lower bound is
\[
             L=|I|/(jz(p)C(p)).
\]
By the splitting argument in Lemma~\ref{semiform15} take
$j=2$ for orthogonal groups without a rational root satisfying
$\lambda^2=\mu$, and $j=1$ otherwise.
For the class bound only, omit $z(p)$ in the orthogonal
case if $n\equiv2\pmod4$ and duality exchanges the two
roots of an involution. In dual bases over the algebraic closure
an isometry interchanging the eigenspaces has determinant
$(-1)^{n/2}=-1$ and so lies outside $\Omega$.

\smallskip\noindent
\emph{Primitive blocks.}
For $d=|a|$ define
\[
 E(a)=\frac{|\GL_d(q)|}{\prod_i|\GL_{a_i}(q^{d_i})|},
 \qquad U(a)=\min\{E(a),z(a)P_d/(q-1)\}.
\]
Here $E(a)$ is the full linear class size. Enlarging by
scalars proves the second bound on a primitive block.
For a nonscalar take $U(a)=0$ if $\max a_i>3d/4$ or
if $l$ is odd and $\max a_i>2d/3$. The dominant root is
rational and scaling it to one gives an element of order $l$
in the enlarged primitive group, contrary to
Lemma~\ref{lem:primitive-space}. For $d=4$ and multiplicities
$3,1$ use at most $40$ by Proposition~\ref{linear2}.

Consider order three over $\F_2$ and, for later use,
over $\F_4$ with all roots rational. In degrees $4,5,7,8$
(and degree two over $\F_4$), the parameters of
Lemma~\ref{orders56} force $e=1$. Thus the group lies in
$\Gamma\mathrm L_1(q^d)$ and only multiplication by a cube
root of unity is possible. This gives two elements in even
degree and none in odd degree over $\F_2$, and only scalars
over $\F_4$.

In degree six over $\F_2$ or three over $\F_4$,
$(q^f,e)=(64,1)$ or $(4,3)$. Work over $\F_4$ in both
cases. In the first case multiplication maps of order three
are scalar and maps with field part of order three permute
the three absolute coordinate lines cyclically. The latter
have three distinct roots and number at most $2\cdot21$
by the norm to $\F_4$. In the second case all elements of
order three belong to $C$, with $|F|=27$ and
$C/F\le\mathrm{SL}_2(3)$. Each noncentral element of order
three in $F$ is conjugate to all its scalar multiples and
has three distinct roots.

Thus for two distinct roots with either the repeated or the
missing root prescribed there are at most $8\cdot9=72$ maps.
Indeed only the second case contributes, with at most eight
cosets inducing order three in the quotient and one choice
per scalar triple. In binary degree six this gives $74$
for fixed dimension zero or four, allowing also both
nonidentity scalars. For fixed dimension two use
$24+8\cdot27=240$.

For $q=3$, $l=2$ use at most $392$ for $d=4$ and $52480$
for $d=8$, halving the latter for multiplicities $6,2$.
Apart from $f=1,e=d$, the maxima in Lemma~\ref{orders56}
are $384$ and $52480$, respectively, using the extension
of the order bounds in Lemma~\ref{semiform15}.
Suppose then that $f=1,e=d$.
Here $|F|=2d^2$, and $L_0/F$, for the primitive group $L_0$,
acts faithfully on $F/A$ preserving the quadratic form given
by squaring. In a coset inducing an involution of rank $r$
after subtraction of the identity, at most $|F|/2^r$ elements
have scalar square. Indeed the quotient of two such elements
lies over a fixed vector in $F/A$. Opposite scalar multiples
give opposite assignments for unequal multiplicities.

For an induced involution $x$ its difference from the identity
has totally isotropic image $R$ for the polar form and kernel
$R^\perp$. It therefore induces a symmetric
isomorphism $R^*\to R$. Its inverse has diagonal prescribed
by the quadratic form on $R$, since $P(xv-v)=(xv-v,v)$
for an isometry $x$ of the quadratic form $P$.
In dimension two invertibility then determines the remaining
entry over $\F_2$. For rank three there are at most eight
choices. In a symplectic space of dimension $b$ the number
of possible images of dimension $r$ is
$\prod_{i=0}^{r-1}(2^{b-i}-2^i)/|\GL_r(2)|$ by choosing a
basis in order. For $b=4,6$ respectively this gives
\[
 32+15\cdot16+15\cdot8=392,\qquad
 128+63\cdot64+315\cdot32+135\cdot8\cdot16<52480.
\]

\smallskip\noindent
\emph{The diagonal count.}
For an irreducible constituent of dimension $|a|=ke$ on
$k$ primitive blocks of dimension $e$, sum over permutations
of these blocks with $t$ cycles of length $l$ and $k-lt$
fixed points. Use at most
\[
 \min\left\{b_k,\frac{k!}{(k-lt)!\,l^t t!}\right\}
\]
permutations as in Lemma~\ref{semiform15}. A cycle contributes
each root of $X^l-\alpha$ with multiplicity $e$, where the lift
has $l$th power $\alpha I$. It allows $P_e^{l-1}$ choices
since the last map is forced. Subtract the cycle multiplicities
from $a$ and consider only nonnegative remaining multiplicities.
Sum the products of
$U$ over all assignments of the rest to the ordered fixed blocks.
Maximize this bound over $ke=|a|$, omitting $e=1<k$ for $q=2$,
and take the minimum with $E(a)$ to obtain $J(a)$.

For $i=0,1$ define $R_i(0)=1$ and
\[
 R_i(a)=\max_{1\le d\le |a|}
   \sum_{b\le a,\ |b|=d} J(b)q^{-iD(b)/2}R_i(a-b).
\]
This separates the first irreducible constituent. Use $R_1$
on $W$ and $R_0$ on the middle. For an orthogonal middle of
dimension $w$ over $\F_3$ make two reductions to $R_0$ for
$l=2$. If the two roots are separately fixed and rational and
one has multiplicity one, use also the number of lines.
If the roots are exchanged, use also
$|\mathrm O_w(3)|/C(b)$ with the larger group order, where
$b$ is the middle vector. Indeed there is one full isometry
class for a given form, by dual bases in the split case and
uniqueness of the Hermitian form in the nonsplit case.

For rational exchanged roots use the plus order on a nonzero
middle space, since the eigenspaces are complementary totally
singular spaces.

Finally, for $b=p-a-a^*$ let $v(a)$ count the roots on
$W$ with $\lambda^2\ne\mu$, with multiplicity, in the
symplectic case, and let $v(a)=0$ otherwise. The splitting
and corner bounds of Lemma~\ref{semiform15} give the intersection
bound for fixed $m$
\[
 X_m=\frac1{z(p)}\sum_{\substack{|a|=m\\b\ge0}}
 R_1(a)R_0(b)q^{(D(p)-D(b)+2v(a))/4}.
\]
Indeed each projective element counted has $z(p)$ lifts
with the prescribed polynomial. Since the flag depends only on $H$, we
maximize over $m$ after summing $X_m^5/L^4$ over the polynomials
and multipliers. The maxima in \texttt{primary36.py} are less
than $0.024$ and $0.212$ for $q=2,3$, respectively.
\end{proof}

\subsection*{Unipotent elements}
\begin{lemma}\label{uniform11}
For $10\le n\le27$ the unipotent contribution to $M_T(H)$
is less than $1/20$. For $Q\ge3$ the following bounds hold
also in smaller dimensions in the natural action.
\[
\begin{array}{c|ccc}
 n&\text{unitary}&\text{symplectic}&\text{orthogonal}\\\hline
 9&0.001&-&0.072\\
 8&0.015&0.100&0.185\ (Q\ge4)\\
 7&0.488&-&-
\end{array}
\]
For unitary groups of dimension seven with $Q\ge9$ the bound
improves to $0.015$.
\end{lemma}
\begin{proof}
We count the prime order elements with unipotent lift inside
the linear part of a solvable group of semilinear similarities.
Thus we may work with a solvable linear group including all
scalars. We first suppose $Q\ge3$.

\smallskip\noindent
\emph{Class sizes.}
Let $x$ be a unipotent isometry of type $\lambda$ with
$m_i$ Jordan blocks of length $i$. We bound its projective
$T$-class size below by $Q^{D/2}/L(\lambda)$. As before, a
projective centralizer element centralizes the unipotent lift.
For symplectic groups take
\[
 L(\lambda)=(1-1/(Q^2-1))^{-1}.
\]
This follows from the centralizer estimate in \eqref{bigclass}
and the order formula. For unitary groups write $Q=q^2$.
We may take
\[
 L(\lambda)=g(1+1/q)^{|\{i:m_i>0\}|},\qquad
 g=\gcd\bigl(q+1,\{i:m_i>0\}\bigr).
\]
Here is a direct justification. For $N=x-I$ we have
$N^*=-x^{-1}N$. If $i$ is the largest block length, choose
$v$ with $(v,N^{i-1}v)\ne0$, possible since a sesquilinear
form over $\F_{q^2}$ vanishing on the diagonal is zero.
The chain on $v$ is nondegenerate by its Gram antidiagonal.
Splitting off such chains gives an orthogonal decomposition
and hence determinant image of index at most $g$ by scaling
the chains independently.

As in the algebra calculation below, the commuting algebra
modulo its radical $J$ acts on the multiplicity spaces $U_i$
defined there with $N$ in place of $y$. On each the pairing
$(u,N^{i-1}v)$ is nondegenerate by the chain decomposition
and Hermitian up to a scalar, since $(N^*)^{i-1}$ agrees
with $(-N)^{i-1}$ on $\ker N^i$. Hence the isometry image has
order at most $\prod_i|\mathrm{GU}_{m_i}(q)|$.
The kernel has order at most $q^{\dim J}$, with dimension
over $\F_{q^2}$. Indeed its successive images from $1+J^j$
in $J^j/J^{j+1}$ are skew-adjoint. By semilinear descent
there are $q^d$ skew-adjoint vectors in a quotient of
dimension $d$ over $\F_{q^2}$. This gives the claimed loss since each
unitary factor contributes at most $1+1/q$ beyond its leading power
and $|\mathrm{GU}_n(q)|\ge q^{n^2}$.

Now suppose that the form is orthogonal and $Q$ is odd.
Let $x$ be unipotent and $y=x-x^{-1}$. This skew-adjoint
nilpotent has the same Jordan block lengths as $x-I$ since
the linear term is $2(x-I)$. Let $m_i$ count the blocks of
length $i$ and let $o=\sum_{i\ {\rm odd}}m_i$. The algebra of
endomorphisms commuting with $y$ has dimension $c=n^2-D$.
Its skew-adjoint subspace has dimension $(c-o)/2$. Indeed the
form identifies this subspace with the alternating bilinear
forms $b$ satisfying $b(yu,v)=-b(u,yv)$. Each unordered pair
of distinct blocks of lengths $i,j$ contributes $\min(i,j)$
parameters. On a single block with generator $u$ the free
entries are $b(u,y^k u)$ for odd $k<i$.

For clarity, the quotient of this algebra by its radical is
$\prod_i {\rm Mat}_{m_i}(\F_Q)$, acting on
\[
 U_i=\ker y^i/(\ker y^{i-1}+y\ker y^{i+1}).
\]
This follows by writing the module as a sum of cyclic modules
$\F_Q[y]/(y^i)$. The map onto the product is surjective, and its
kernel is nilpotent, since a map between blocks gains a factor
of $y$ at every increase in length and also at every step of
equal length in the kernel. On $U_i$ the form
$(u,v)\mapsto (u,y^{i-1}v)$ is nondegenerate, symmetric for
odd $i$ and alternating for even $i$. Indeed its radical before
passage to the quotient consists of the $u\in\ker y^i$ with
$y^{i-1}u\in\operatorname{im}y^i$, as required.

The skew-adjoint subspace maps onto the corresponding spaces
on the $U_i$ by taking skew parts. On the kernel of the group
action the Cayley map $g\mapsto(g-1)(g+1)^{-1}$ is injective
into the skew-adjoint part of the radical. For even $i$ the
factor on $U_i$ is symplectic, with order at most $Q$ raised
to the dimension of its skew-adjoint space. For odd $i$ and
$m_i>0$ it is orthogonal and an additional factor $d_{m_i}$
suffices, where
\[
 d_j=\begin{cases}2&j\text{ odd},\\
                    2(1+Q^{-j/2})&j\text{ even}.\end{cases}
\]
Thus the full isometry centralizer has order at most
$Q^{(c-o)/2}\prod_{i\ {\rm odd},\,m_i>0}d_{m_i}$.
The alternating forms on $U_i$ for even $i$ also show that
every even length has even multiplicity.

Take $a=4$ if $m_1\ge2$, $a=2$ otherwise if $o>0$,
and $a=1$ if $o=0$. The centralizer has image of order
at least $a$ in $\mathrm O/\Omega$. Indeed an odd length $i$
gives a nondegenerate cyclic summand by lifting a nonisotropic
vector of $U_i$. Its Gram matrix has nonzero antidiagonal and
vanishes beyond it. It is $x$-invariant by truncated series
inversion. Negation on this summand has determinant $-1$.
If $m_1\ge2$, the nondegenerate fixed summand admits
reflections of both spinor norms.
The orthogonal order formulas therefore allow
\[
 L(\lambda)=\frac{2Q^{(n-o)/2}}{a(1-Q^{-\lfloor n/2\rfloor})
 (1-1/(Q^2-1))}
 \prod_{\substack{i\ {\rm odd}\\m_i>0}} d_{m_i}.
\]
If all blocks have length two, $s=n/2$ is even with $s\ge4$.
Here the factor $\mathrm{Sp}_s(Q)$ in the centralizer saves
$\prod_{i=1}^{s/2}(1-Q^{-2i})$. Keeping the corresponding
factors in the ambient order gives
\[
 L(\lambda)\le
 \frac{2Q^s}{(1-Q^{-s})\prod_{i=s/2+1}^{s-1}(1-Q^{-2i})}
 \le\frac{21}{10}Q^s
\]
as an upper bound for the required loss.

For symplectic groups at $Q=3$ use instead
$L(\lambda)=(24/7)3^{-(n-o)/2}$. The same calculation uses
symmetric bilinear forms, giving dimension $(c+o)/2$.
Only the even length two can contribute an orthogonal factor
on $U_i$, of normalized order at most three. The ambient
normalized order exceeds $7/8$.

In even characteristic for orthogonal groups let $s=\rank N$
where $N=x-I$. Since $N^2=0$ and $N$ is self-adjoint, the
form $\beta(Nv,Nw)=(Nv,w)$ on its image is nonsingular
symmetric. Take $L(\lambda)=3Q^s/2$ for alternating $\beta$
and $11/10$ otherwise. Indeed apply the image count $L_{s,a}$
proved below over $\F_2$, replacing the field size by $Q$
and using the linear functional $\sqrt P$ for a quadratic
form $P$ on a polar isotropic space. Write $h=n/2$.
In the alternating case the class bound divided by $Q^{D/2-s}$
is
\[
 \frac{\prod_{j=h-s+1}^h(1-\epsilon Q^{-j})(1+\epsilon Q^{1-j})}
 {2^{[s=h]}\prod_{j=1}^{s/2}(1-Q^{-2j})}.
\]
Here $\epsilon$ is the sign and $s=h$ requires plus type.
The factor two then cancels, leaving a lower bound
$\prod_{j=1}^h(1-Q^{-j})>2/3$ in either sign.
Otherwise the proportion of polar isotropic $s$-spaces that
are singular telescopes to $R=(Q^{h-s}+\epsilon)/(Q^h+\epsilon)$.
The class bound divided by $Q^{D/2}$ is
\[
 \prod_{j=h-s+1}^h(1-Q^{-2j})\frac{1-R}{1-Q^{-s}}
 \ge(1-1/15)(1-4^{-4}/(1-1/4))>10/11.
\]

\smallskip\noindent
\emph{Primitive blocks.}
On a primitive block of dimension $e$ every nonidentity
unipotent element $x$ has $\rank(x-I)\ge e/3$
by Lemma~\ref{lem:primitive-space}.
The same lemma bounds the number of transvections by nine
in degree three. In degree two the full group has $Q^2-1$.

\smallskip\noindent
\emph{Square-zero differences in odd characteristic.}
On a primitive block of dimension $d$ a nonidentity element of
this kind has rank $d/2$ after subtraction of the identity.
If $2^a$ is the full two-part of $d$ and $a>0$, there are at most
\[
                    8(4^a-1)4^{a-1}/3
\]
such elements. We give the argument since this saves a substantial
factor in the orthogonal case.

Keep $A,C,F,f$ from Lemma~\ref{orders56}. The element $x$
belongs to $C$ by descent, since otherwise its fixed space
has dimension at most $d/3$. In characteristic greater than
three, conjugation on the endomorphism algebra over $\F_{Q^f}$
has blocks of length at most three by multiplying on the left
and right. But a nontrivial action on $F/A$ gives a cycle of
length at least five on the eigenspaces described below,
and a trivial action gives $x\in F$, impossible. Thus the
characteristic is three.
Write $b=d/f$ and $r=\rank_{\F_{Q^f}}(x-I)$. Conjugation by $x$
on the endomorphism algebra over $\F_{Q^f}$ has precisely $r^2$
Jordan blocks of length three. Indeed the tensor product of
two blocks of length two in characteristic three has blocks of
lengths three and one, and the other products have length at
most two.

Under conjugation by $F$, the same algebra is the sum of equal
dimensional eigenspaces indexed by $F/A$. To see this, multiply
the commuting algebra of $F$ by a representative of each coset.
The commutator pairing gives distinct characters, and these
exhaust all characters of $F/A$. Conjugation by $x$ permutes
these spaces as it permutes $F/A$. Each orbit of length three
contributes one third of its total dimension in blocks of
length three. The action on $F/A$ is nontrivial since
$C/F$ acts faithfully and $3\nmid |F|$. Its fixed subgroup
has index at least four, since the moved space on each
symplectic component is nondegenerate. Consequently
$r^2\ge b^2/4$, and $r\le b/2$ forces equality.

The action therefore differs from the identity on just one
nondegenerate plane in the two-component. Its dimension as a
whole is at most $2a$ by Lemma~\ref{orders56}. Counting symplectic
bases gives at most $(4^a-1)4^{a-1}/3$ such planes, each allowing
two actions of order three. For a given action, two lifts of
order three differ modulo $A$ by an element of the kernel of
$1+x+x^2$ on $F/A$, of order four. In each coset of $A$
there is at most one unipotent lift, since $A$ acts by scalars
over $\F_{Q^f}$. This proves the count.

A moved cycle would give a block of length the characteristic. Thus all primitive blocks are
preserved. For the number of elements of rank $k$ after
subtraction of the identity, use $J(0,0)=1$, zero outside
$0\le2k\le d$, and for $d>0$ use
\[
 J(d,k)=\max_{1\le e\le d}
 \left\{J(d-e,k)+8(4^a-1)4^{a-1}J(d-e,k-e/2)/3\right\},
\]
where $2^a$ is the two-part of $e$ and the second term is
omitted for odd $e$. In degree four replace the coefficient
$160$ by $32$. Indeed in characteristic three the nontrivial
parameters $(f,\sqrt{|F/A|})$ in this degree are among
$(1,2),(2,2),(1,4)$. A solvable subgroup of
$\mathrm{Sp}_2(2)$ or $\mathrm{Sp}_4(2)\cong S_6$ has at most
eight elements of order three. In the transitive case of
degree six use $S_3\wr S_2$ or $S_2\wr S_3$, and otherwise
use the product on the orbits, observing that a solvable
transitive group of degree five has order dividing twenty.
Each image gives at most four lifts as above, or sixteen for
an arbitrary element of order three. Thus $128$ suffices
without the square-zero condition. For $Q=3$ in degree five only
$F=A$ is possible, since $5\nmid 3-1$. If $F=A$, neither
degree allows a field part of order three.

\smallskip\noindent
\emph{Counting by rank.}
Use the actual field at $Q=3,4$, with base $b=Q$. Elsewhere
use base nine for unitary groups, eight for bilinear forms
in even characteristic and five for bilinear forms in odd
characteristic. In the last case we may also use bases
seven and nine when $Q\ge b$. A bound $z$ at the base means
$z^{\log_b Q}$ at $Q$. This comparison respects sums, products,
maxima and minima. Use $p=2$ in the even bilinear case and
at $Q=4$, $p=3$ at $Q=3$, and $p=\infty$ otherwise.
In particular the rank in dimension $e$ is at most
$a_e=e-\lceil e/p\rceil$ for finite $p$, and at most $e-1$
otherwise.

Let $R_d$ denote the Wolf bound in Proposition~\ref{linear2}
when $Q=3,4$. Use the primitive order bounds $P_e$ of
Lemma~\ref{semiform15} at base $b$, taking the minimum with
$R_e$ if $Q=3,4$ and using the starred version otherwise.
Define $A(d,k)$ to bound the number of unipotent elements of
prime order or the identity with $\rank(x-I)=k$ in a
solvable completely reducible group of degree $d$.
Take $A(d,0)=1$ and zero for impossible ranks. Set
\[
 b_e=\begin{cases}
 b+1&e=2,\ p=2,\\
 8&e=2,\ \text{odd-characteristic bilinear},\\
 b^2&e=2,\ \text{unitary},\ b=9,\\
 9&e=3,\ \text{except in odd-characteristic bilinear groups},\\
 0&\text{otherwise}.
 \end{cases}
\]
For $i\ge2$ use $C(e,i)=P_e/(b-1)$ with these replacements.
At $Q=3$ use $128$ and zero in degrees four and five.
For $p=2$ in degrees four and eight allow only $i=e/2$
with bound $b^{e/2}+1$. Also for $p=2$, take $C(6,2)=9$.
For $d,k>0$ distinguish one primitive block of dimension $e$.
With $j=\max(2,\lceil e/3\rceil)$ let
\[
\begin{split}
 L_e={}&A(d-e,k)+b_e A(d-e,k-1)
 +\sum_{i=j}^{\min(k,a_e)} C(e,i)A(d-e,k-i)\\
 &+\sum_{\substack{1\le i<\lfloor d/e\rfloor\\ ie\le k}}
 (\lfloor d/e\rfloor-1)_i\, P_e^i A(d-(i+1)e,k-ie),
\end{split}
\]
where $(a)_i=a(a-1)\cdots(a-i+1)$. When $p$ is finite restrict
the last sum to $i+1=p$. Take $A(d,k)=\max_e L_e$, using the
minimum with $R_d/(b-1)$ when $Q=3,4$.

The first three terms concern a preserved block. Adjoining
scalars permits division by $Q-1$ by uniqueness of a unipotent
lift. In odd characteristic the square-zero argument gives
the bounds in degrees two and three. For $p=2$ in degrees
two, four and eight we have $F=A$, so a nonidentity involution
acts on the scalar field by an involution. Descent gives rank
$e/2$ and the norm equation gives at most $Q^{f/2}+1$ choices.
For $p=2$, $e=6$ and $i=2$ the field part is trivial, so
$|F/A|=9$ and the image is the unique involution in
$\mathrm{SL}_2(3)$, giving at most nine lifts modulo $A$.
The last sum allows a cycle of length $i+1$. Its length is the
characteristic and the product of its maps is the identity,
so $i$ maps are free and the rank contribution is $ie$.
Induction applies to the remaining blocks. Indeed we can
enlarge to independent primitive actions extended by the
induced solvable permutation group. After adjoining independent
scalars the block modules are pairwise inequivalent simple
modules for the direct product, so each orbit of blocks under
the remaining permutations gives an irreducible summand.

\smallskip\noindent
\emph{Counting the extensions.}
Choose the flag as in Proposition~\ref{forms28}, requiring
$W$ totally singular for orthogonal groups in all characteristics.
Write $m=\dim W$ and $w=n-2m$. Fix the final partition $\lambda$.
Use $M(w,t)=A(w,t)$ for the middle quotient. Only for
orthogonal groups in odd characteristic with $\lambda$ of
two columns do we replace this by $\min\{A(w,t),J(w,t)\}$,
since the square-zero condition passes to the quotient.

There is one qualification in even characteristic. In the
orthogonal case the middle action need not be completely
reducible. After splitting off nondegenerate irreducible
summands, any remaining minimal submodule is polar isotropic,
so is a nonsingular line by maximality of $W$. For a generator
$f$ of this line the action on $f^\perp/\langle f\rangle$
is completely reducible. Indeed the preimage of a nonzero
invariant isotropic space would contain a nonzero invariant
kernel of $\sqrt P$. An involution fixes $f$. In coordinates
relative to $f$, a nondegenerate complement in $f^\perp$
and a dual vector, its difference from the identity is
\[
 \begin{pmatrix}0&(v,\cdot)&c\\0&M&v\\0&0&0\end{pmatrix}.
\]
For each middle vector $u$ we have
$P(f)(v,u)^2=P(Mu)+(Mu,u)$. Thus $v$ is determined and
belongs to $(\ker M)^\perp=\operatorname{im}M$. Write $v=My$.
The rank is $\rank M$ for $c=(v,y)$ and one greater otherwise.
The dual vector gives $P(f)c^2+P(v)=c$. Taking $u=y$ above
shows that $(v,y)$ is a root, so at most one lift has each rank. Consequently the same
bound $A(w,t)$ suffices. Indeed the completely reducible
quotient action extended by an independent
$\F_{Q^2}^{\times}\rtimes\mathrm{Gal}(\F_{Q^2}/\F_Q)$ on
a plane realizes both rank increments, by the identity and
the field involution. This plane is irreducible for the
solvable group just adjoined.
This reasoning applies also to the binary bound below.

On each diagonal block of $W$ use the notation
$d,\mu,a,D_\mu,f_\mu,K_\mu$ of Proposition~\ref{nextlinear},
where $a=d-\mu'_1$. Its weight at the base is at most
\[
 A(d,a)
 \begin{cases}
 1/K_\mu& Q=3,4,\\
 b^{-D_\mu/2}\max\{1,(b/(b-1))^a/f_\mu\}& Q>4.
 \end{cases}
\]
This follows from the lower bound on $K_\mu$ there. Let
$B(m,r)$ be the maximum product of weights over lists of
total dimension at most $m$ and total rank at most $r$,
including the empty list. Require block lengths at most $p$.

We now count along the flag of Lemma~\ref{lem:paired-lifts}.
Start with any middle partition of dimension $w$ and rank $t$.
At each step let $d$ be the current dimension and $c_i$ the
current column lengths, completed by zeros. Add two successive
boxes in columns $j\le k\le j+1$, each time obtaining a partition.
Use the bound $b^{d-c_j}$ for the vector and multiply by
\[
 \begin{cases}
 1 & k=1,\\
 0 & (j,k)=(1,2),\ \delta=0,\\
 b^\delta-1 & (j,k)=(1,2),\ Q\le4,\ \delta>0,\\
 b^\delta & \text{otherwise},
 \end{cases}
\]
where $\delta=1,1/2,0$ for symplectic, unitary and orthogonal
groups, respectively. These are the corner bounds proved in
Lemma~\ref{lem:paired-lifts}, rounded up to $b^\delta$ for
$(1,2)$ at larger bases when $\delta>0$.

In odd characteristic for orthogonal groups, and in even
characteristic for alternating $\beta$, sharpen the count
when $j=k=2$. Write $M$ for the current difference from the
identity, $t$ for its rank and $u$ for the number of blocks
of length one. Use
\[
 b^t\left(b^{u-1}-1+
 \mathbf1_{2\mid u}(b-1)b^{u/2-1}\right),
\]
omitting the last term for odd $u$. At the larger bases replace the
parentheses by $b^{u-1}+\mathbf1_{2\mid u} b^{u/2}$.

By the change of basis in Lemma~\ref{lem:paired-lifts} take
$v\in\ker M$ without changing its nonzero residue modulo
$\operatorname{im}M$. Since $y=I+M$ fixes $v$, the row $r$
is a scalar multiple of the functional given by pairing with $v$.
Thus $rM=0$. The only possibly nonzero blocks of $N^2$ are
$M^2$ and the corner $rv$. Since $\rank N^2=\rank M^2$,
we have $rv=0$. In odd characteristic this gives $(v,v)=0$
by pairing the images of $v$ and $f$. In even characteristic
alternation gives zero corner and hence $P(v)=0$. It also gives
$P(Mu)=(Mu,u)=0$ for every middle vector $u$.
In both cases count nonzero singular vectors in the
nondegenerate $u$-space $\ker M/(\ker M\cap\operatorname{im}M)$
and allow $Q^t$ lifts. Split type gives the maximum for even $u$.

After each pair, as well as at the start, require all block
lengths to be at most $p$. In odd-characteristic orthogonal
groups each even length must have even multiplicity, and for
alternating $\beta$ the rank must be even. Let $E(w,t,\lambda)$
be the maximum, over initial partitions of dimension $w$ and rank
$t$, of the sum of products of the step factors along chains from
that partition to $\lambda$. This maximum suffices since $M(w,t)$
already counts all middle operators of rank $t$. Thus an intersection bound at
the base is
\[
 H_\lambda=\max_{2m+w=n}\sum_{t=0}^{\min(s,w)}
 M(w,t)E(w,t,\lambda)B(m,\lfloor(s-t)/2\rfloor).
\]
As in Proposition~\ref{forms28}, the product of weights permits
us to count upper unitriangular diagonal sections on $W$.

In $L(\lambda)$ evaluate the bounds at $Q=b$, using
$\gcd\{i:m_i>0\}$ in place of $g$ for unitary groups at $b=9$.
All constant factors apart from powers of $Q$ are at least one
in the resulting bounds and decrease with the field size.
The file \texttt{jordan38.py} sums
$H_\lambda^5L(\lambda)^4 b^{-2D}$ over nonidentity types,
adding the two bounds for even orthogonal groups.
For $10\le n\le27$ the maximum is below $0.037808$.
For $n=9$ the unitary and orthogonal bounds are $0.000524$
and $0.071379$. For unitary groups in dimensions seven and
eight the bounds are $0.488$ and $0.002$ at $Q=4$, and
$0.015$ for $Q\ge9$. Here are the remaining bounds for
$n=8$, in millionths. The last row uses base eight in even
characteristic and nine in odd characteristic.
\[
\begin{array}{c|rr}
 Q&\mathrm{Sp}&\mathrm O\\\hline
 3&99069&-\\
 4&1617&184619\\
 5&69837&34279\\
 7&3&5\\
 \ge8&1&51
\end{array}
\]
In odd characteristic at $Q\ge9$ the orthogonal bound is
also below one millionth.

\smallskip\noindent
\emph{Involutions over $\F_2$.}
Let $Q=2$ and let $n$ be even with $8\le n\le26$.
Write $(\ ,\ )$ for the alternating form
and, in the orthogonal case, $P$ for the quadratic form and
$\epsilon$ for its sign. For an involution $x$, let $N=x-I$,
$s=\rank N$ and $U=\operatorname{im}N$. Since $N^2=0$ and $N$
is self-adjoint, $U\le\ker N=U^\perp$. The rule
\[
          \beta(Nv,Nw)=(Nv,w)
\]
gives a nonsingular symmetric form on $U$. Set $a=1$ if
$\beta$ is alternating and $a=0$ otherwise. When $a=1$,
$s$ is even. In the orthogonal case $P(Nv)=(Nv,v)$, so $U$
is totally singular precisely when $a=1$. Thus in minus type we omit $a=1$ when $2s=n$.

For even $d$, let $I(d,j)$ count totally isotropic $j$-spaces
for the alternating form and let $S_\epsilon(d,j)$ count totally
singular $j$-spaces for the quadratic form of sign $\epsilon$.
Choosing successive lines in perpendicular quotients gives
\[
\begin{aligned}
 I(d,j)&=\prod_{b=0}^{j-1}\frac{2^{d-2b}-1}{2^{j-b}-1},\\
 S_\epsilon(d,j)&=\prod_{b=0}^{j-1}
 \frac{(2^{d/2-b}-\epsilon)(2^{d/2-b-1}+\epsilon)}{2^{j-b}-1}.
\end{aligned}
\]
Let $k_1=|\mathrm{Sp}_s(2)|$ and $k_0=2^{s(s-1)/2}$.
A lower bound for $|x^T|$ is
\[
 L_{s,a}=\frac{|\GL_s(2)|}{k_a}
 \begin{cases}
 I(n,s)&\text{symplectic},\\
 S_\epsilon(n,s)/2^{[2s=n]}&\text{orthogonal},\ a=1,\\
 (I(n,s)-S_\epsilon(n,s))/(2^s-1)&\text{orthogonal},\ a=0 .
 \end{cases}
\]
Here brackets denote the indicator of a condition. Indeed, by
Witt's lemma the full isometry group is transitive on the possible
images $U$ of each kind. Their stabilizers induce $\GL_s(2)$,
except in the last case where they induce the stabilizer of the
nonzero functional $P|_U$, of index $2^s-1$. The centralizer
preserves $\beta$, whose isometry group has order at most $k_a$
by Proposition~\ref{linear2}. In the orthogonal case $U^\perp$
contains a nonsingular vector unless $a=1$ and $2s=n$. The
corresponding symmetry centralizes $x$ and lies outside
$\Omega_n^\epsilon(2)$ by the Dickson invariant
\cite[Chapter~2]{kl}. This explains the possible factor of two.

\smallskip\noindent
\emph{Diagonal blocks.}
We count elements whose square is the identity, including the
identity, and measure ranks after subtracting the identity.
For a completely reducible solvable linear group in dimension
$w$ let $B(w,t)$ be the following bound at rank $t$. On a
primitive block of dimension $e$ use the order bound
$p_e=e(2^e-1)$ for $e\le16$, except that $p_6=1296$, and use
Wolf's bound $R_e$ for $e>16$. In fact, in the proof of
Lemma~\ref{orders56} write $b=\sqrt{|F/A|}$. For $1<e\le16$
we have $f>1$ since $A\ne1$. As $bf\mid e$ and every prime
dividing $b$ divides $2^f-1$, the only possibilities with
$b>1$ are $b=3$ and $(e,f)=(6,2),(12,2),(12,4)$.
The order bound follows from $[C:A]\le216$ in these cases.

Use the following polynomials to bound the counts on a fixed
block of dimension $e\ge2$, with rank recorded by the exponent.
\[
 A_e(z)=
 \begin{cases}
 1+9z^2+108z^3&e=6,\\
 1+(2^{e/2}+1)z^{e/2}&e=2,4,8,\\
 1&e=3,5,7,\\
 1+p_e\displaystyle\sum_{j=\lceil e/3\rceil}^{\lfloor e/2\rfloor}z^j
       &e>8.
 \end{cases}
\]
The last line follows from Lemma~\ref{lem:primitive-space}.
When $b=1$, $C=A$ consists of scalars over $\F_{2^f}$.
An involution must act on this field by its automorphism of
order two, and has rank $e/2$ by descent. All such involutions
lie in one coset of $A$, and the ratio of two of them is a
scalar of norm one. This gives at most $2^{f/2}+1$ choices.
When $e=6$ and $b=3$, we have $|F|=27$ and $|A|=3$.
The block group modulo $F$ embeds in $\GL_2(3)$ on $F/A$,
since the kernel centralizes $[F,F]=A$ and $C/F$ acts faithfully.
An involution in $C$ induces $-I$ and has rank two after
subtraction of the identity by $\F_4$-linearity. There are
at most nine, one per coset of $A$ above $-I$. An involution
outside $C$ has rank three by descent and inverts $A$, so has
determinant $-1$ on $F/A$ by the commutator pairing.
There are twelve such images by choosing the ordered eigenlines.
Two lifts of the same image differ modulo $A$ by a vector on
its negative eigenline, giving at most $12\cdot3\cdot3=108$ lifts.

On $k$ blocks of size $e$ use $A_{1,k}=A_{e,0}=1$,
$A_{e,1}=A_e$ for $e>1$, and
\[
 A_{e,k}=A_e A_{e,k-1}+(k-1)p_e z^e A_{e,k-2}
 \qquad(e,k\ge2).
\]
Indeed binary lines cannot be permuted in an irreducible summand
of higher degree. Otherwise a chosen block is fixed or exchanged
with another by mutually inverse maps, adding rank $e$ in the
latter case. Hence take
$B(w,t)=\max_{\sum e k_e=w}[z^t]\prod_e A_{e,k_e}(z)$.

For an arbitrary solvable linear group in dimension $m$,
let $D(m,i)$ be a bound at rank $i$. Set $D(0,0)=1$.
Splitting off a last composition factor of dimension $d$
and using $R$ from Proposition~\ref{linear2} gives
\[
 D(m,i)=\max_{c+d=m,\ d>0}
 \sum_{u+v+k=i}D(c,u) B(d,v)\,
 2^{cv+du-2uv}R(c-2u,d-2v,k).
\]
Here and below counts outside their natural ranges are zero.

Use the same totally singular or isotropic flag as above,
with $E=W^\perp/W$ and $w=\dim E$.
For the middle count take $B_a(w,t)=B(w,t)$, valid also
for a nonsingular invariant line by the preceding argument.
For $a=1$ omit odd $t$, and in minus type also omit $2t=w$.

\smallskip\noindent
For plus type replace $B_1(4,2)$ by its minimum with six.
There are six totally singular planes and a unique nonsingular
alternating form on the dual of each, determining the operator.

\smallskip\noindent
\emph{Counting the lifts.}
Fix the middle operator of rank $t$, with alternating image form when $a=1$. For a prescribed square-zero
restriction of $N$ to $W$ of rank $i$, let $F_{m,i}(s)$ count
lifts of rank $s$, requiring alternation of $\beta$ if $a=1$
and allowing either type otherwise. The restriction matters only
up to similarity by the dual basis change. Start with
$F_{0,0}(s)=[s=t]$. Let $p=1$ in the symplectic case
and zero otherwise.

For $i>0$ split off a chain $e'\mapsto e\mapsto0$ in $W$.
Then
\[
 F_{m,i}(s)=2^{w+m-1+p-a}F_{m-2,i-1}(s-2).
\]
Indeed take dual vectors $f,f'$ and write $Y$ for the remaining
part of $W$. On the perpendicular complement of the two hyperbolic
pairs let $M$ denote the induced difference modulo $e,e'$.
By self-adjointness and $N^2f=0$ we have
\[
 Nf=f'+y+be'+ce,\qquad Nf'=Ny+be,\qquad y\perp Y,
\]
with $y$ in that complement. Conversely these equations determine
the lift. For $u$ in the complement,
$Nu=Mu+(y,u)e+(My,u)e'$, so $N^2=0$ and the rank increases by
two, from $Ne'$ and $Nf$. There are $2^{w+m-2}$ choices for $y$.
In the orthogonal case $c=P(y)+b$ by preservation on $f$,
and preservation on $f'$ follows from $P(My)=(My,y)$.
For $a=1$ we have $(My,y)=0$ and require $c=0$. Thus $b,c$ give $2^{1+p-a}$
choices.

For $i=0$ adjoin one hyperbolic pair to each lift counted by
$F_{m-1,0}(r)$. Initially allow any map from the old part of $W$
to the new line. With $M$ the old difference, the column
$v\in\ker M$ and corner $c$ of Lemma~\ref{lem:paired-lifts}
give rank increments $0,1,2$ with respective multiplicities
\[
 2^r,\qquad p(1-a)2^r,\qquad (1+p(1-a))2^r l(w+2m-2-2r),
\]
where $l(z)=S_\epsilon(z,1)$ for orthogonal groups with $a=1$
and $2^z-1$ otherwise, with $l(0)=0$. Indeed $v\in\operatorname{im}M$
gives the first two possibilities. Otherwise both pivots are new.
The corner is $P(v)$ in the orthogonal case and alternation
requires zero, so only in the orthogonal alternating case must
the nonzero residue in $\ker M/\operatorname{im}M$ be singular.
To obtain $F_{m,0}(s)$ subtract $(2^{m-1}-1)F_{m,1}(s)$
from the resulting count at rank $s$, one term for each nonzero
map to the line.

For $2m+w=n$, with $w\ge2$ in minus type, take
\[
 h_{s,a}(m)=\sum_{i,t}D(m,i)B_a(w,t)F_{m,i}(s).
\]
The flag is common to all ranks. For $n\ge10$ the maximum over
$m$ of $\sum_{s,a}h_{s,a}(m)^5/L_{s,a}^4$ is below $0.012$
by \texttt{peel39.py}.
\end{proof}

\subsection*{Field automorphisms and the orbit count}
\begin{lemma}\label{field14}
For $11\le n\le27$ the contribution of nontrivial field
parts to $M_T(H)$ is less than $1/16$. The factor
$\prod_i[L:B_i]/|L|$ in \eqref{number} is at least $Q^7$.
\end{lemma}
\begin{proof}
By the last two estimates in Proposition~\ref{forms28}, it
suffices to consider $11\le n\le19$ for field elements and
$11\le n\le15$ for the indices. For a field part of prime
order $r$ use \eqref{fieldclass} with $Q_0=Q^{1/r}$ and
$a=1-1/r$. Here $Q=4$ or $Q\ge8$.
For a unitary group with $r=2$ the scaled Gram matrix over
$\F_{Q_0}$ is proportional to its transpose. When the fixed form
is nonalternating it is symmetric, and its isometry group has order
at most $2Q_0^{n(n-1)/2}$ by the orthogonal order formula and the
even-characteristic calculation in Proposition~\ref{linear2}.
This improves \eqref{fieldclass} by a factor $Q_0^n/2$.
In particular this applies in odd dimension.

\smallskip\noindent
\emph{Involutions over $\F_4$.}
Let $c(A)$ count ordered commuting pairs in a finite group $A$.
A normalizing coset $AY$ contains at most $\sqrt{c(A)}$
involutions. Indeed, if there is one, take it as $Y$. For
each product $g\in A$ of two such involutions the first inverts
$g$ and determines the second, giving at most $|C_A(g)|$ choices.

For a primitive solvable $E\le\GL_e(4)$ write $p=P_e(4)$ and
bound $c(E)$ by $a=p^2$, with three improvements:
\[
           a=360,\ 19440,\ 122400\qquad(e=2,3,4).
\]
Indeed, over a commuting pair in $E/N$, with $N\unlhd E$, fix
one lift $x$. At most $|C_N(x)|$ lifts of the other entry
commute with it. By Lemma~\ref{orders56}, in these degrees
$E\le\Gamma\mathrm L_1(4^e)$ apart from the extraspecial
case in degree three. For the semilinear group take $N$ to
be the scalars over the extension field. Choosing a nontrivial
field part first whenever possible gives
\[
 c(E)\le(4^e-1)\bigl(4^e-1+(e^2-1)(4^{\lfloor e/2\rfloor}-1)\bigr).
\]
In the remaining case take $N=F$ of order $27$ as in
Lemma~\ref{orders56}. On $F/Z(F)$ the quotient embeds in
$\mathrm{SL}_2(3)$. Among the commuting pairs in this last
group the smaller of the two fixed space sizes is $1,3,9$
with frequencies $135,32,1$, respectively, by enumeration.
Choosing the smaller first gives
$c(E)\le27\cdot3(135+32\cdot3+9)=19440$.

On $k$ primitive blocks we may use the full wreath product.
Its commuting pair count is at most
\[
 k!\,[z^k]\prod_{j=1}^k(1-(pz)^j)^{-a/p}.
\]
Indeed a conjugacy class is specified by the cycle lengths,
each cycle labelled by the $E$-class of its product. Conjugating
by the base moves all factors on a cycle to one position,
and cycles of equal length can be permuted freely. Thus the
formula is exact for $p=|E|$, $a=c(E)$, since the number of
classes is $a/p$ and the group order is $k!p^k$. The coefficients
increase with both bounds, as is clear on taking formal logarithms.

The count increases under inclusion and multiplies on direct
products. Maximizing over block sizes on each irreducible summand
and then over partitions of $d$ gives $\sqrt{c(A)}\le D(d)$ for
completely reducible solvable $A\le\GL_d(4)$, where
\[
\begin{array}{c|rrrrrrrr}
d&1&2&3&4&5&6&7&8\\ \hline
D(d)&3&19&140&420&5115&24570&114681&720000
\end{array}
\]

\smallskip\noindent
\emph{Counting lifts.}
For $d=0$, $d>8$ or $Q\ne4$ take $D(d)=G(d)$ from
Lemma~\ref{semiform15}. Each section of the invariant flag
has completely reducible linear image, normalized by any lift
of the given field part. Write $u=Q^{1-1/r}$ and $t=Q^{1/r}-1$.
For a partition $\pi$ of $m$ let
$e(\pi)=(m^2-\sum_{d\in\pi}d^2)/2$. Set
\[
 W(m)=\max_{\pi\vdash m}u^{e(\pi)}
            \prod_{d\in\pi}\frac{D(d)}{t},\qquad
 h=\max_{2m+w=n}W(m)u^{mw+m(m+1)/2}
        \frac{D(w)}{(Q-1)^{\mathbf{1}_{w>0}}}.
\]
This bounds the number of projective elements of order $r$
with the given field part. Indeed, count lifts with $X^r=1$
as in the proof of \eqref{fieldclass}. The exponent $e(\pi)$
counts the upper blocks on $W$. The rectangular and corner
blocks contribute at most $u^{mw}$ and $u^{m(m+1)/2}$,
respectively, by the same argument. The linear image on each
section contains all scalars. Among its scalar translates of
a semilinear map at most a fraction $1/t$ have $r$th power one,
by the norm map. At $Q=4$ we have $t=1$.
The number of normalized lifts per projective element is
$(Q-1)/t$. When $w>0$ the middle action determines the
multiplier, giving the denominator $Q-1$ in $h$. When $w=0$
the multiplier has norm one, so its possible values cancel
the division by the number of lifts.

Combining the class size and lift estimates bounds the
contribution for this field part by
\[
 h^5Q^6u^{-2n(n-1)}.
\]
For $Q=4$ and odd $n$ divide this by $2^{4(n-1)}$, since only
the unitary group occurs and the fixed form is nonalternating.
For $r\ge3$ take $t=1$ and
$u=Q^{2/3}$ as bounds and multiply by $Q$ for the number of
field parts. Indeed, for every term in $h$ the exponent of
$u$ is at most $n(n+1)/4$, so the displayed expression decreases
with $u$.

For $11\le n\le19$, \texttt{field50.py} gives an upper bound of $10^{-7}$ at
$(Q,u,t)=(4,2,1)$ and \texttt{cosets4.py} gives $0.000645$ for the sum at $(8,4,1)$ and
$(9,3,2)$. These last two bases cover $r\ge3$ and $r=2$ with
$Q\ge9$, respectively. Use starred order bounds at each base
$b\ge5$ and raise the estimates to $\log_b Q$ as before.
The denominators scale in the required direction since
$x^z-1\ge(x-1)^z$ for $x\ge1$, $z\ge1$.

Finally take $D=G$, $u=Q$, $t=1$ in $h$ to bound $|T\cap H|$,
now counting all linear actions and dividing by the scalars.
For $11\le n\le15$ at bases $2,3,4,5$ the same file verifies
\[
 \frac{(Q^{n(n-1)/2-3}/h)^5}{Q^{n(n+1)/2+4}}\ge Q^7.
\]
Now use $|T|\ge Q^{n(n-1)/2-3}$ and
$|\Aut(T)|\le Q^{n(n+1)/2+4}$.
\end{proof}

\section{Smaller dimensions and the orbit count}\label{sec:smaller-dimensions}

We use the same two estimates as in the preceding section.
For large fields we count choices of roots on each block.
For small fields we retain their multiplicities. The latter
method also handles two fields needed in dimension eight.

\begin{lemma}\label{semiform10wide}
The semisimple contribution to $M_T(H)$ in the natural action
is less than $1/4$ in the following cases.
\begin{enumerate}[label=\textup{(\roman*)}]
\item $n=10$ and $Q\ge4$.
\item $n=9$ (orthogonal in odd characteristic or unitary), or $n=7,8$ in the unitary case.
\item $n=8$ in the bilinear case for $Q=11,13$.
\end{enumerate}
In the unitary case for $n=7,8$ and $Q=4$ it is less than
$0.080$. In \textup{(iii)} the respective bounds are $0.192$ and $0.018$.
\end{lemma}
\begin{proof}
\emph{Large fields.}
Use the starred estimates of Lemma~\ref{semiform15} at
the base $b$ in the table below, raising bounds to the power
$\log_b Q$ for $Q\ge b$. Thus $u=v=b$ and we omit the
numerator $\phi_d$ for nonscalar classes.

For bilinear groups in dimensions eight through ten at bases
$b\ge11$, retain $(N,L)=(1,3),(2,6)$ for two individually
fixed roots as in Lemma~\ref{semiform15}. Otherwise use $c=6/5$
if $a>0$ and $c=21/20$ if $a=0$. Indeed the normalized
orthogonal order exceeds $2(1-11^{-4})(1-1/120)>40/21$
and the fixed factor contributes at most $2(1+1/b)$.
For $a=0$, $h=2$ count odd prime orders with $N=Q$,
scaling to multiplier one and choosing the sum of the roots.
Count involutions separately with $N=2$ and double $c$
for conjugacy to the negative. Omit semisimple involutions
when only even characteristic is under consideration.
The following upper bounds from \texttt{bases37.py} are in millionths.
\[
\begin{array}{c|rr|rrrr}
 &\multicolumn{2}{c|}{\text{bilinear}}&\multicolumn{4}{c}{\text{unitary}}\\
 n&9&10&7&8&9&10\\\hline
 b&11&11&16&16&9&9\\
 \text{bound}&34&177&1239&5327&40&69
\end{array}
\]

\smallskip\noindent
\emph{Small fields.}
Use $Q$ for the field size of the module and $q=\sqrt Q$
in the unitary case. We use $E,U,J,R_i,X_m$ of
Lemma~\ref{semismall14}, with $Q$ in place of its base.
We give the polynomial choices and the changes to the class
and block counts.

Use the bilinear choices and class bounds of
Lemma~\ref{semismall14}. On the whole space count only
scalars preserving the multiplier. Thus the divisor in $X_m$
is two for involutions with equal multiplicities and one
otherwise, even when the class estimate excludes interchange.
On the orthogonal middle space use the line bound for
rational individually fixed roots with multiplicities $1,w-1$.
Also bound $R_0$ by the full isometry class size when no root
is individually fixed, or for odd order in odd dimension.
Indeed the paired summands are determined up to isometry.
In odd dimension the remaining fixed space has odd dimension
and prescribed discriminant. In characteristic two the absence
of a fixed root makes $W$ totally singular as in
Lemma~\ref{semiform15}. Use the larger middle group order
when the sign is unknown.

For unitary groups count all lifts as in Lemma~\ref{semiform15}.
For each prime $l$ dividing some $q^d-(-1)^d$ with $1\le d\le n$
and each norm-one scalar $\xi$, consider the roots of $X^l-\xi$.
These choices suffice by the unitary order formula.
Index the roots by exponents modulo $l(q+1)$ of a primitive
$l(q+1)$st root of unity. Each $\xi$ specifies one residue class
modulo $q+1$. Assign multiplicities, possibly zero, to the
orbits of multiplication by $-q$ in that class, with total
dimension $n$, excluding scalar matrices.

The square of this permutation is Frobenius over $\F_Q$.
Thus an orbit of length $e$ and positive multiplicity $a$
gives one factor of degree $e$ for odd $e$ and two dual
factors of degree $e/2$ otherwise. Their centralizers are
$\mathrm{GU}_a(q^e)$ and $\GL_a(q^e)$, respectively.
Divide the full unitary order by the product of these orders
to obtain the ordinary class size, using the same rule to
bound the middle count since Hermitian forms are unique up
to equivalence. In $X_m$ use $v(a)=0$ by \eqref{semi} and
omit the scalar divisor. Divide the sum of the ordinary
contributions by $q+1$.

\smallskip\noindent
\emph{Primitive blocks.}
Here all $Q-1$ scalars are available. For nonzero $a$ the
local $z(a)$ equals $l$ if $l\mid Q-1$ and all $l$ possible
roots occur equally often, and one otherwise. Indeed a
stabilizing scalar has $l$th power one and a nonidentity
such scalar acts transitively on the possible roots.
For involutions with multiplicities $3,1$ use
$(Q^4-1)/(Q-1)$ by Proposition~\ref{linear2}, retaining the
other involution bounds at $Q=3$ from Lemma~\ref{semismall14}.

In degree $d>1$, if the field degree $f$ is smaller than $d$, restrict the maximum in $P_d$
accordingly. For $f=d$ at most $d$ multiplication maps have
the prescribed spectrum. A nontrivial field part requires
$l\mid d$ and all $l$ roots with equal multiplicity, as the
map permutes the $d$ absolute coordinate lines in cycles of
length $l$. For each of the $l-1$ field parts the product
around a cycle is prescribed by the scalar $l$th power.
The norm equation allows at most
$(Q^d-1)/(Q^{d/l}-1)$ maps. Take the larger of the
two bounds for $f<d$ and $f=d$, still subject to $U(a)$.

For order three with all roots in $\F_4$ use the primitive
bounds of Lemma~\ref{semismall14} at $Q=4$.

The file \texttt{primary36.py} sums $X_m^5/L^4$ with the respective
class bounds $L$, maximizing over
$m$ after summation. Here are upper bounds in millionths.
\[
\begin{array}{c|c|l|r}
 &n&Q&\text{bound}\\\hline
 \text{bilinear}&10&4,5,7,8,9&31000\\
 &9&3,5,7,9&78000\\
 &8&11&192000\\
 &8&13&18000\\\hline
 \text{unitary}&10&4&237\\
 &9&4&1268\\
 &8&4,9&16000\\
 &7&4,9&80000
\end{array}
\]
\end{proof}

\subsection*{Field automorphisms in dimension ten}
\begin{lemma}\label{field10}
For $n=10$ the field contribution in Lemma~\ref{field14}
is still less than $1/16$, and $\prod_i[L:B_i]/|L|\ge Q^4$.
\end{lemma}
\begin{proof}
Use the estimates of Lemma~\ref{field14} unchanged for
$r\ge3$. Suppose $r=2$, so $u=\sqrt Q$. Write
$L_0=u^{45}Q^{-3/2}$. In the symplectic case, and in the
unitary case when the fixed form is nonalternating, the class
size is at least $L_0u^{10}/2$ by Lemma~\ref{field14}.

Consider the two remaining cases. In the orthogonal case
there are at most $2u^{m(m-1)/2}$ choices for the corner. Indeed, fix one
normalized lift $X$ and use an $X$-fixed basis adapted to $W$
with the first and last sections dual for the scaled polar form.
For the corner difference $Z$ the condition
$Z+Z^\sigma=0$ allows at most $u$ choices per off-diagonal
pair. In odd characteristic $Z$ is skew-symmetric. In even
characteristic the scaled quadratic form on $W$ is $\ell^2$,
where $\ell$ is defined over the fixed field. Choose the basis
so that $\ell$ is supported on at most the first coordinate.
As in Lemma~\ref{semiform15}, the equations
$Z_{jj}=\ell(Ze_j)^2$ determine all diagonal entries except
possibly the first, which has at most two choices.

In the unitary case with alternating fixed form there are at most
$u^{m(m-1)/2}$ choices for the corner. Take the Hermitian form conjugate
linear in its first variable. The bilinear form
$(v,z)\mapsto\langle Xv,z\rangle$ is alternating, as one sees
in the fixed basis. For another lift $X'$ of this kind differing
only in the corner, the difference of the two bilinear forms
is alternating too. Evaluating it on each basis vector of the
last section paired with itself gives $Z_{jj}=0$ for the corner
of $X'X^{-1}$, proving the bound.

Use the larger corner bound in both cases, with class size
at least $L_0$ for $Q\ge9$ and $u^{45}/3$ for $Q=4$.
Indeed at $Q=4$ the orthogonal order formulas give
\[
 |T|\ge(1-4^{-5})(1-1/15)4^{45},\qquad
 |C_T(\bar X)|\le 2(1+2^{-5})2^{45}.
\]
In the unitary case $(10,3)=1$, so $|T|\ge3\cdot2^{99}/4$
and $|C_T(\bar X)|\le|\mathrm{Sp}_{10}(2)|\le2^{55}$.

Adding the two estimates for $r=2$ and the bound for odd $r$
when applicable gives less than $0.000020$ for $Q=4$ by \texttt{field50.py} and $0.001$
for $Q\ge8$ by \texttt{cosets4.py}, at the same bases as in
Lemma~\ref{field14}.
Finally $|\Aut(T)|/|T|\le Q^4$ by the standard description of
the outer automorphisms. With $h$ from the linear calculation
in that lemma the same file verifies
$Q^{4\cdot42-4}/h^5\ge Q^4$, as required.
\end{proof}

\begin{proposition}\label{forms10}
The conclusion of Proposition~\ref{forms28} holds for $n\ge10$.
\end{proposition}
\begin{proof}
By Proposition~\ref{forms28} we may assume $10\le n\le27$.
Lemmas~\ref{semiform15}, \ref{semismall14} and~\ref{semiform10wide}
give less than $1/4$ for the semisimple contribution.
Lemmas~\ref{uniform11}, \ref{field14} and~\ref{field10} now give
$M_T(H)<1/4+1/20+1/16<3/8$. The last two lemmas bound the
factor in \eqref{number} below by $Q^4$ for arbitrary choices
of the five subgroups. Thus \eqref{holder} and \eqref{number}
give more than $5Q^4/8\ge10$ regular orbits.
\end{proof}

\section{Dimension nine and the remaining unitary groups}
\begin{proposition}\label{nine}
The groups $\Omega_9(q)$ for odd $q$, $\mathrm{PSU}_9(q)$ for
all $q$, and $\mathrm{PSU}_7(q),\mathrm{PSU}_8(q)$ for $q\ge3$
satisfy \textup{$(*)$}.
\end{proposition}
\begin{proof}
Write $Q=q$ in the orthogonal case and $Q=q^2$ in the unitary
case. All automorphisms are still induced by semilinear
similarities \cite[Chapter~2]{kl}. We use the flag of Section~\ref{formsec}
for each solvable $H\le\Aut(T)$ independently.
Lemmas~\ref{semiform10wide} and~\ref{uniform11} bound the
semisimple and unipotent contributions by $1/4$ and $3/40$.
We show that the field contribution is less than $21/100$.

\smallskip\noindent
\emph{Field automorphisms.}
Use $h$ of Lemma~\ref{field14}, with $u=Q^{1-1/r}$ and
$t=Q^{1/r}-1$ for a fixed field part of prime order $r$.
For odd $r$ take $t=1$ and $u=Q^{2/3}$ in the upper estimate
for the contribution as there. In the orthogonal case $Q\ge27$.
At $Q=27$ the bound $Q^7h^5/u^{144}$, including all such
field parts, is below $1/50$. In the unitary case $Q\ge64$.
Here the field involution on the entries restricts to the
nonidentity involution of the fixed field. The projective
centralizer lies in a projective unitary group over that
field, since the descended form is Hermitian after rescaling.
Indeed its conjugate transpose is proportional to it, and the
proportionality factor has norm one. Hence the class size is
at least $u^{(n^2-1)/2}/(2n)$ by the unitary order formulas.
At $Q=64$ the sum is at most $Q(2n)^4h^5/u^{2(n^2-1)}<1/100$.
These estimates decrease with $u$ by the exponent comparison
in Lemma~\ref{field14}.

For $r=2$ in the orthogonal case the fixed-field centralizer
has order at most $u^{36}$, since it lies in the projective
orthogonal group in dimension nine. Use class size $u^{36}/3$
as a lower bound and the skew corner exponent $m(m-1)/2$
as in Lemma~\ref{field10}. At $Q=9$ this gives less than
$1/100$.

Consider now $r=2$ in the unitary case, so $u=q$.
The fixed form is symmetric or alternating after scaling.
For a nonalternating form the isometry group has order at most
$2q^{n(n-1)/2}$ by the argument at the start of the proof of
Lemma~\ref{field14}. The same bound holds for the projective
similarity group, since there are at most $q-1$ multipliers and
we divide by $q-1$ scalars. The centralizer in $T$ embeds in
this group by descent. Since $|T|\ge3q^{n^2-1}/(4\gcd(n,q+1))$
and $\gcd(n,q+1)\le9$, the class size is at least
$q^{n(n+1)/2-1}/24$. We use the weaker lower bound
$q^{n(n+1)/2-1}/32$ below. When $n=9$ and $q=2$ we can instead
use $2^{44}/8$, since the isometry group embeds in
$\mathrm{Sp}_8(2)$ on the perpendicular of the distinguished
nonsingular line. Lemma~\ref{field14} with this last class
bound gives less than $0.0000021$ by \texttt{field50.py}.

The alternating case requires $n=8$. As in Lemma~\ref{field10}
use the smaller corner exponent $m(m-1)/2$. The projective
centralizer in the full linear unitary group has order
$|\mathrm{Sp}_8(q)|$. Indeed a centralizing matrix is projectively
defined over $\F_q$ in a fixed basis and is a symplectic
similarity there. Conversely every such similarity can be
rescaled to an isometry by the norm map. We use
\[
  \frac{|\mathrm{GU}_8(q)|}
  {(q+1)\gcd(8,q+1)|\mathrm{Sp}_8(q)|}
  \ \ge\ q^{27}/12
\]
as a class lower bound, retaining the fraction at $q=3$.

We explain a further saving in the middle section for $q\ge3$.
Use the primitive bounds $P_e$ of Lemma~\ref{semiform15}
over $\F_Q$, unstarred at $q=3$ and starred at base $Q=16$
for $q\ge4$. Write $b_k$ for the permutation bound there.
Define $D(0)=1$ and
\[
 D(w)=\max_{1\le ek\le w}
       b_k\left(\frac{P_e}{q-1}\right)^k D(w-ek).
\]
A completely reducible solvable group of unitary isometries
has order at most $D(w)$. Indeed choose primitive blocks
on each irreducible summand. In the kernel of the permutations
of the blocks, projectivizing each block gives a factor at
most $P_e/(Q-1)$ per block, since the primitive stabilizer
may be enlarged by all scalars. For the remaining scalar
matrices join two blocks whenever their pairing is nonzero,
allowing loops. The scalars on adjacent blocks satisfy
$\lambda_i^q\lambda_j=1$. Thus a connected component with
at least two blocks contributes at most $Q-1$, and an
isolated block has a loop by nondegeneracy and contributes
at most $q+1$. Hence each block contributes a factor of at most $q+1$, as claimed.

In $h$ replace the middle factor for $w>0$ by $D(w)/(q+1)$.
Indeed the linear similarity image contains all scalars and
its isometry subgroup has index $q-1$. It is completely
reducible because adjoining scalars recovers the whole image.
For $q\ge4$ replace the denominator $q+1$ by $q$ before
comparison. For $q=3$ in the alternating case take also the
minimum with
\[
              |\mathrm{GU}_w(q)|/((q+1)|\mathrm{Sp}_w(q)|).
\]
The middle fixed form is alternating by passage to a
perpendicular quotient. All such projective involutions with
this field part are conjugate under the projective unitary
group, by choosing fixed bases, identifying the two alternating
forms up to a scalar and adjusting by a norm. The centralizer
calculation above therefore gives the stated count.
The sum for $r=2$ is below $0.101$ at $q=3$ and $0.176$
at base $q=4$. Throughout, the comparisons for larger fields
are those of Lemma~\ref{field14}.

\smallskip\noindent
\emph{Regular orbits.}
Write $h_0$ for the linear order bound of Lemma~\ref{field14}
and $d=33$ for $n=9$, $d=(n^2-3)/2$ otherwise. Since
$|T|\ge Q^d$ and $[\Aut(T):T]\le Q^4$, the factor in
\eqref{number} is at least $Q^{4d-4}/h_0^5$. This is at
least $20$ at bases $3,4,5$ for $n=9$ and at base nine
otherwise. The file \texttt{bases37.py} checks these
comparisons and the field estimates.
Since $1/4+3/40+21/100<3/5$, \eqref{holder} and
\eqref{number} give more than eight regular orbits.
\end{proof}

\begin{proposition}\label{unitarytwo}
Both $\mathrm{PSU}_7(2)$ and $\mathrm{PSU}_8(2)$ satisfy
\textup{$(*)$}.
\end{proposition}
\begin{proof}
Here $Q=4$ and $T=\mathrm{PGU}_n(2)$ since $3\nmid n$.
We use the same flag and notation as in Proposition~\ref{nine}.

Lemma~\ref{semiform10wide} bounds the semisimple contribution
by $0.080$. Lemma~\ref{uniform11} bounds the unipotent
contributions by $0.488$ and $0.002$, respectively.

\smallskip\noindent
\emph{Involutions with nontrivial field part.}
A normalized lift has a fixed basis in which the Gram matrix
is a nonsingular symmetric matrix over $\F_2$. For the
alternating type let $I(d)=|\mathrm{Sp}_d(2)|$. For the
nonalternating type use
\[
 I(d)=\begin{cases}
 |\mathrm{Sp}_{d-1}(2)|&d\text{ odd},\\
 2^{d-1}|\mathrm{Sp}_{d-2}(2)|&d\text{ even}.
 \end{cases}
\]
These are upper bounds for the fixed-form isometry groups
by Proposition~\ref{linear2}, with equality in odd dimension
by splitting off the distinguished line. As in
Proposition~\ref{nine} a class lower bound is
$|\mathrm{GU}_n(2)|/(3I(n))$.

Use $h$ from Lemma~\ref{field14} with $u=2,t=1$.
For alternating type use the smaller corner exponent of
Lemma~\ref{field10}.
The field contributions are below $0.000032$ and $0.016$ for
$n=7,8$, respectively, by \texttt{field50.py}. The file
\texttt{cosets4.py} gives an orbit factor of at least $20$ as in
Proposition~\ref{nine}. Thus
\[
 M_T(H)<\max\{0.080+0.488+0.000032,0.080+0.002+0.016\}<3/5.
\]
Equations \eqref{holder} and \eqref{number} give the result.
\end{proof}

\section{Symplectic and orthogonal groups in dimension eight}
We first work in the group of semilinear similarities. In plus type
we must also consider diagram automorphisms of order three.
Section~\ref{sec:last} treats the two orthogonal groups over $\F_3$.
\begin{proposition}\label{natural8}
Let $Q\ge16$ and let $T$ be $\mathrm{PSp}_8(Q)$ or
$\mathrm{P}\Omega_8^\pm(Q)$. Write $A_0$ for the group induced
by semilinear similarities of the natural space. Then \textup{$(*)$}
holds for every $T\le L\le A_0$.
\end{proposition}
\begin{proof}
Only in plus type is $A_0$ proper in $\Aut(T)$. There it is
the inverse image of a point stabilizer in the action on the
three outer nodes of the diagram \cite[Chapter~2]{kl}.
For any solvable $H\le A_0$ we obtain the following upper
bounds on the three parts of $M_T(H)$. Each entry in the
last column of the table bounds the whole field contribution.
\[
\begin{array}{c|c|cc|c}
 Q&\text{semisimple}&\text{unipotent (symplectic)}
 &\text{unipotent (orthogonal)}&\text{field}\\\hline
 16&0.152&0.053&0.053&0.053\\
 17,19,23&0.250&0.192&0.006&0\\
 \ge25&0.011&0.053&0.053&0.009
\end{array}
\]
In particular the orthogonal bound is $0.258$ throughout.
The semisimple and field comparisons use \texttt{bases37.py}.

\smallskip\noindent
\emph{Semisimple elements.}
Use the large-field bounds of Lemma~\ref{semiform10wide}
at $16,17,25$, using $16$ for that field alone.
For $h=2$ in the recurrence for $U_w$, write $P'_e$ for $P_e$
restricted to field degrees $f<e$. For $e>1$ the number on
a stationary primitive block is also bounded by
\[
 \max\{2P'_e/(Q-1),\,2+\mathbf1_{2\mid e}(Q^{\lfloor e/2\rfloor}+1)\}.
\]
Indeed for $f=e$ the group embeds in $\Gamma\mathrm L_1(Q^e)$.
Multiplication gives at most two choices. A nontrivial field
part has order two since a vector orbit on the absolute
weight lines has length at most two. The square is scalar and
is prescribed by the opposite roots, giving at most
$Q^{e/2}+1$ choices by the norm map. For a prescribed pair
of distinct roots in dimension two on the first half we
can therefore take $F(1,1)\le\max(48,Q+3)$ in the notation
of Lemma~\ref{semiform15}. Here $P'_2\le24(Q-1)$ before
passing to starred bounds. In the imprimitive case there are
at most two diagonal choices and $Q-1$ choices interchanging
the two lines.

The class bounds of Lemma~\ref{semiform10wide} apply unchanged.
At $Q=16$ omit semisimple involutions.
The three sums in \texttt{bases37.py} are below
$0.151895$, $0.249637$ and $0.010953$.

\smallskip\noindent
\emph{Unipotent elements.}
Both columns follow from Lemma~\ref{uniform11}.

\smallskip\noindent
\emph{Field automorphisms and regular orbits.}
Write $d=36$ in the symplectic case and $d=28$ otherwise.
The order formulas give $|T|\ge Q^d/5$ and $|T|\ge0.99Q^d$
for even $Q$. For a field part of prime order $r$ write
$u=Q^{1-1/r}$. In a fixed basis for a normalized lift,
projective centralizers are represented by similarities over
the fixed field, by scalar Hilbert 90. Their projective order
is at most $2Q^{d/r}$, since even the minus-type normalized
factor $(1+Q^{-4/r})(1-Q^{-2/r})$ is less than one.
Thus $u^d/12$ is a lower bound for the class size, improved
to $10u^d/21$ at $Q=16$.
Use $h$ from Lemma~\ref{field14}, with the orthogonal corner
factor $u^{m(m-1)/2}$ in odd characteristic and twice this
in even characteristic. The proof in Lemma~\ref{field10}
applies for every $r$, since the equation for each off-diagonal
entry is now trace zero, with $u$ solutions.

For $r=2$ use $(Q,u,t)=(16,4,3)$ separately, then
$(25,5,4)$ for odd squares and $(64,8,7)$ for larger even
squares. For $r\ge3$ use $(27,9,1)$ with a further factor $27$
for the number of field parts at this base. The power comparison
applies as in Lemma~\ref{field14}, since the exponent of $u$
in each term of $h$ is at most $18$ and $5\cdot18<4d$.

Finally let $h_0$ be the same order bound with $u=Q$, $t=1$,
the denominator $Q-1$ omitted and the larger corner allowance
in either orthogonal type. This bounds $|H\cap T|$ since we
may use isometric lifts. For arbitrary $L$ in \textup{$(*)$}
the orbit factor is at least
\[
 \frac{|T|^4}{|\mathrm{Out}(T)|h_0^5}
 \ge\frac{Q^{4d-4}}{5^4 h_0^5}>200
\]
by the comparison at $16$. This argument only uses the
intersections $B_i\cap T$, so it also applies in the presence
of triality. Equations \eqref{holder} and \eqref{number}
give the assertion for $L\le A_0$.
\end{proof}

\begin{proposition}\label{prime8}
For $Q=11,13$ the conclusion of Proposition~\ref{natural8}
holds. In the same notation the orbit factor exceeds $200$
and $M_T(H)$ is less than $0.193$ and $0.019$, respectively.
\end{proposition}
\begin{proof}
There is no field part. Lemma~\ref{uniform11} gives less than
$10^{-6}$ in both families. The orbit estimate of
Proposition~\ref{natural8} holds at each of these two bases as well.

By Lemma~\ref{semiform10wide} the semisimple bounds are
$0.192$ and $0.018$. The result follows by \eqref{holder}
and \eqref{number}.
\end{proof}

\begin{proposition}\label{triality8}
The group $T=\mathrm{P}\Omega_8^+(q)$ satisfies \textup{$(*)$}
for $q\ge11$.
\end{proposition}
\begin{proof}
Let $H\le\Aut(T)$ be solvable. Every prime order element
fixing an outer node belongs to one of the three conjugates
of $A_0$ in Proposition~\ref{natural8}. Intersecting $H$
with each of them bounds the contribution of these elements
by three times the orthogonal estimate of
Propositions~\ref{natural8} and~\ref{prime8}. We give the parabolic argument
also for the smaller fields used below.

Let $\Delta$ be the inner-diagonal group of split type $D_4$.
We use the diagram action on the split adjoint group
\cite[p.~388, (1)]{kt}, choosing the simple root maps
equivariantly, and the ordinary field action.
The remaining prime order elements $x$ have order three and cycle the
outer nodes. Their field part is trivial or has order three.
By \cite[Propositions~3.43 and~3.45, Table~3.10 and
Remark~3.46]{fprII}, $|C_T(x)|\le |G_2(q)|$.
Indeed in the pure graph case the other possibilities are
$\PGL_3(q)$, $\mathrm{PGU}_3(q)$ or a subgroup of $G_2(q)$.
In the graph-field case $C_\Delta(x)\cong{}^3D_4(q^{1/3})$,
of smaller order. Thus for $q\ge11$
\[
 |x^T|\ge |T|/|G_2(q)|=q^{14}(1-q^{-4})^2/(2,q-1)^2>q^{14}/5.
\]

Write $p$ for the defining characteristic and $K=H\cap T$.
First suppose $O_p(K)=1$. Lift $K$ to the full inverse image
in $\GL_8(q)$, including the scalars. Its action on the direct
sum of its composition factors is faithful, since the kernel
is a normal $p$-group and the scalars have order prime to $p$.
For $q\ge11$ we have $|K|\le2187q^8/(q-1)$ by the bound $G(8)$ of
Lemma~\ref{semiform15}. Here each term of the starred bound
has degree at most eight and the maximum at $11$ is $2187\cdot11^8$. There are at most $2\cdot3\cdot4=24$
possible cosets of $T$. Summing the counts before taking
the fifth power within each coset gives at most
\[
 24\left(\frac{2187q^8}{q-1}\right)^5(5/q^{14})^4
 <\begin{cases}
 0.17&q=11,\\
 0.005&q=13,\\
 0.001&q\ge16 .
 \end{cases}
\]

\smallskip\noindent
\emph{An invariant parabolic.}
Suppose $O_p(K)\ne1$. Put $D_0=O_p(K)$ and
$D_{i+1}=O_p(N_T(D_i))$. The sequence is increasing because
$D_i$ is a normal $p$-subgroup of $N_T(D_i)$. Since $K\unlhd H$
and $T\unlhd\Aut(T)$, each term is normalized by $H$. Let $D$
be the stable term, so $D=O_p(N_T(D))$. By Borel--Tits
\cite[Theorem~3.1.3(a)]{brGLS}, there is a proper parabolic $P$
with $D\le U=O_p(P)$ and $N_T(D)\le P$. As $U\unlhd P$,
$N_U(D)$ is a normal $p$-subgroup of $N_T(D)$, so $N_U(D)=D$.
The normalizer condition in the finite $p$-group $U$ implies
$D=U$. Hence $H$ normalizes $P=N_T(U)$.

\smallskip\noindent
\emph{Fixed parabolics.}
Suppose $H$ contains a three-cycle on the outer nodes.
Since $H$ normalizes $P$, it preserves the Levi nodes $J$ of $P$. Thus $J$ consists
of the three outer nodes or the central node, enlarging a
Borel if necessary. Such an enlargement remains $H$-invariant
by uniqueness for each of these two types.
For $x\in H$ of order three cycling the nodes,
$|x^T\cap H|/|x^T|$ is at most the fixed point ratio on
the conjugates of $P$, by transitivity. We multiply the
fourth power of this ratio by the number of such elements in $H$.

With $S=1+q+\cdots+q^5$, the two indices in the order above
are $(q^2+1)^2S$ and $(q+1)^2(q^2+1)^2S$. The first counts
singular planes, and the quotient of the indices follows by
counting Borels in the two Levi groups.

For the central Levi the conjugates correspond to flags of
the three outer types, since $P$ is the intersection of the
three corresponding maximal parabolics. A fixed flag is
determined by its singular point, whose two images under
$x$ and $x^2$ give the maximal singular spaces. There are
$(q^3+1)(q+1)(q^2+1)$ points, so the ratio is at most
\[
 \frac{1}{(q+1)(q^2+1)(q^2+q+1)}<q^{-5}.
\]
The adjoint parabolic has order $q^{11}(q-1)^3|\PGL_2(q)|<q^{17}$.
There are two diagram choices and at most three field choices,
only one for $q<8$. Thus the contribution is less than
$2/q^3$ for $q<8$ and $6/q^3$ otherwise.

For the outer Levi count fixed chambers (full flags).
Above each fixed plane the three outer entries vary independently
on projective lines cycled by $x$. As $x^3=1$, exactly $q+1$
chambers above it are fixed.

Take one fixed chamber as the standard chamber with stabilizer
$B$. Another fixed chamber $gB$ has $g\in BwB$ with $w$
invariant under the diagram cycle. If $s$ is a simple
reflection with $\ell(ws)<\ell(w)$, exactly one change of
entry of type $s$ leads to $BwsB$. Indeed the rank-one
residue $g(B\cup BsB)/B$ has one chamber in $BwsB/B$
and the other $q$ in $BwB/B$ by Bruhat multiplication.
Thus we may change the central entry or, for
an outer descent, all three outer entries together. Indeed
the three reflections commute, so the shortening changes
are independent. Either step preserves fixedness.

These steps shorten the length by one and three respectively
and alternate since the descents just used become ascents.
At most six steps occur. Six require the longest element,
of length twelve, where we always start with the central entry.
Reversing the steps gives at most $q$ choices each time,
also for the outer triple since one entry determines all three.
Thus there are at most
$1+2(q+\cdots+q^5)+q^6=(q+1)S$ fixed chambers.
The fixed plane ratio is therefore at most $(q^2+1)^{-2}$.

The adjoint plane stabilizer has unipotent radical of order
$q^9$. Its Levi group has center of order $q-1$ and quotient
$\PGL_2(q)^3$ (use the simple roots as torus coordinates).
For prescribed diagram and field actions the first two
projective maps determine the third. Each lies in a coset
of a solvable projection of $H\cap\Delta$. For $q\ge4$ each
projection has order at most $m=q(q-1)$, increased to $24$ at $q=5$.
Indeed the point, pair and four-group bounds in the proof
of Proposition~\ref{psl2} give $q(q-1),2(q+1),24$, the last
only in odd characteristic. Thus the contribution is at most
\[
 \frac{c q^9(q-1)m^2}{(q^2+1)^8},
 \qquad c=\begin{cases}
 6 & q\text{ a cube},\\
 2 & \text{otherwise}.
 \end{cases}
\]
This is below $c/q^2$, and we use the displayed expression
at $4,5,8$.
Both estimates are below $0.061$ for $q\ge4$ and $0.016$
for $q\ge16$. Combining the cases gives
\[
 M_T(H)<\max\{3(0.193)+0.17,\ 3(0.019)+0.061,\ 3(0.258)+0.016\}=0.79.
\]
By Propositions~\ref{natural8} and~\ref{prime8} the orbit
factor exceeds $200$. Equations \eqref{holder} and \eqref{number}
give more than $200(1-0.79)=42$ regular orbits.
\end{proof}

\begin{proposition}\label{small8}
Condition \textup{$(*)$} holds for $\mathrm{PSp}_8(q)$ with
$q=2,3,4,5,7,8,9$ and for $\mathrm{P}\Omega_8^\pm(q)$ with
$q=4,5,7,8,9$. It also holds for $\mathrm{P}\Omega_8^-(2)$.
\end{proposition}
\begin{proof}
Let $A_0$ be the group of projective semilinear similarities.
For solvable $H\le A_0$ the table bounds the contributions
to $M_T(H)$ in millionths. A dash indicates a prime field.
In the orthogonal rows with $q\ge4$ we omit spectra consisting
of one pair of distinct roots exchanged by duality, each of
multiplicity four.
\[
\begin{array}{cc|rrr}
 &q&\text{semisimple}&\text{unipotent}&\text{field}\\ \hline
 \mathrm{Sp}&2&306&24367&-\\
 &3&97452&99069&-\\
 &4&1&1617&192\\
 &5&2470&69837&-\\
 &7&1&3&-\\
 &8&1&1&1\\
 &9&1&1&1\\ \hline
 \mathrm O^-&2&291023&298672&-\\
 \mathrm O^\pm&4&1412&184619&30276\\
 &5&118472&34279&-\\
 &7&3243&5&-\\
 &8&1&51&1\\
 &9&1460&1&955
\end{array}
\]

We first justify the omission. Rational exchanged roots give
complementary totally singular four-spaces. For conjugate roots
the hermitian description gives an orthogonal sum of four norm
planes, also of plus type. The element lies in $\Delta$.
In odd characteristic its determinant is the fourth power of
the multiplier. In even characteristic it has odd order and
the linear similarity group modulo $\Delta$ has order two.
The same weight argument covers involutions and odd orders.
Over the algebraic closure take the diagonal torus with vector
weights $\pm\epsilon_i$ for $1\le i\le4$. The simple roots are
$\epsilon_i-\epsilon_{i+1}$ for $i\le3$ and $\epsilon_3+\epsilon_4$.
Cycling the outer nodes sends the orbit of the first fundamental
weight to the orbits of the other two outer fundamental weights,
namely the half-sums of the four signed $\epsilon_i$ of either
parity, since the Weyl group acts by even sign changes and
permutations. Only weight differences matter projectively, and these
belong to the root lattice. After scaling to an isometry the
four coordinates are $a$ or $a^{-1}$ with $a^2\ne1$.
In one parity there are six ways to cancel two exponents against
two, giving the spectrum $1^6,a^2,a^{-2}$ up to scalars.
Thus every omitted $T$-class
is included in another action. For arbitrary solvable
$H\le\Aut(T)$ apply the table to the intersections with the
three node stabilizers, after conjugating each back to $A_0$.
A $T$-class belonging to a node stabilizer lies wholly in it.
Consequently three times the row sum bounds the contribution
of all classes fixing a node, even with this omission.

\smallskip\noindent
\emph{Isometry groups.}
We first give a common order bound for the middle space and
for the triality calculation. Let $g=(2,q-1)$.
For a completely reducible solvable linear group of degree $w$
use the bound $G(w)$ in Lemma~\ref{semiform15}, taking the
maximum of $\prod_i P_{d_i}(q)^{k_i}b_{k_i}$ over decompositions
$\sum_i d_i k_i=w$ into irreducible constituents with $k_i$
primitive blocks of dimension $d_i$. Here $b_k$ bounds the
permutation group, with $b_k=3^{k-1}$ allowed for $k=7,8$.
Take $G(0)=I(0)=1$. For a completely reducible solvable
group preserving a nondegenerate symmetric form in odd
characteristic or alternating form in even characteristic,
use the maximum $I(w)$ of
\[
 G(j)I(w-2j),\qquad b_k V(e,k) I(w-ek),
\]
with positive $j,e,k$ and nonnegative remaining dimensions.
Require $ek$ even in the alternating case. Here
\[
 V(1,k)=\max\{g^2,q-1\}^{\lfloor k/2\rfloor}g^{k\bmod2},
 \qquad V(e,k)=\max\{a_e^k,P_e(q)^{k-1}\}\quad(e>1).
\]
Omit the second entry of the last maximum for $k=1$.
Take $a_e=gP_e(q)/(q-1)$, capped by the larger orthogonal
order in odd characteristic (the ordinary order for odd $e$),
and set $a_e=0$ for odd $e$ in characteristic two.

Indeed a totally isotropic irreducible submodule of dimension
$j$ and its dual quotient contribute at most $G(j)$ to the
order of the group, since the action is completely reducible. Otherwise split off a nondegenerate
irreducible summand with $k$ primitive blocks of dimension $e$.
For lines, scalars in the permutation kernel satisfy $s_i s_j=1$
for every nonzero pairing. Thus a connected component of size
at least two contributes a factor of at most $q-1$ and an isolated
vertex a factor of at most $g$. For $e>1$ the radical on each block is invariant
under its stabilizer. If the blocks are nondegenerate, adjoining
scalars to the induced isometry group increases its order by
at least $(q-1)/g$. Otherwise all blocks are totally isotropic,
and fixing all but one pointwise forces the identity by
nondegeneracy. This proves the recursion. Projective similarities
satisfy the same bound since after adjoining scalars the
multiplier has at most $q-1$ values.

\smallskip\noindent
\emph{A refinement in degree four.}
For $q=4$ and $9$ take $a_4=68$ and $2304$, respectively. After
adjoining scalars, the terms of $P_4(q)$ with $f<4$ in
Lemma~\ref{orders56} give at most $30$ and $9216$ before division
by $(q-1)/g$. For $f=4$ the group lies in $\Gamma\mathrm L_1(q^4)$.
A generator of its multiplication subgroup of isometries has
eigenvalue $\lambda$ conjugate to $\lambda^{-1}$ over $\F_q$.
Thus its order divides $q^2+1$ or $q+1$, giving at most
$4(q^2+1)$ isometries.

\smallskip\noindent
\emph{Semisimple elements.}
At $2$ the calculation of Lemma~\ref{semismall14} applies
with $n=8$. The two binary sums are in \texttt{primary36.py}.

For the remaining rows use the small-field estimates of
Lemma~\ref{semiform10wide}. At $3$ the middle symplectic space
allows only even multiplicities on roots fixed by duality and we also
bound its count by the entire symplectic class size, dividing
the symplectic order by the ordinary centralizer order there.
For involutions over $\F_3$ retain the primitive bounds $392$
in degree four and $52480$ in degree eight from
Lemma~\ref{semismall14}, halving the
latter for unequal multiplicities.
At $4$ bound the orthogonal middle count also by $I(w)$
for the polar form. Its values for $w=0,2,4,6,8$ are
$1,10,216,8190,648000$.

In odd characteristic separate orthogonal reflections
(multiplicities $7,1$) according to the square class of the
nonsingular line. Each $T$-class stays in one part. Normalize
the repeated root to one. The invariant totally singular
space $W$ lies in the fixed hyperplane, and the line projects
to a line of the same square class in $W^\perp/W$. For each
part the middle count is therefore at most
\[
 \frac{q^{w-1}+q^{w/2-1}}2\qquad(w>0),
\]
by dividing the orthogonal order by twice the order in
dimension $w-1$. There is no such reflection for $w=0$.
Use the class lower bound of Lemma~\ref{semiform10wide} for
each part and add the two fifth powers. The orthogonal semisimple
entry at $4$ uses \texttt{roots30.py}. The other semisimple entries
above $2$ use \texttt{eight.py}. For the unipotent column use
\texttt{peel39.py} at $2$ and Lemma~\ref{uniform11} with
\texttt{jordan38.py} for the other fields.

\smallskip\noindent
\emph{Field automorphisms and indices.}
For a field part of prime order $r$ let $v=q^{1/r}$,
$u=q/v$ and $t=v-1$. For $2m+w=8$ use the maximum over $m$
of the following expression as the bound $h$ of
the proof of Lemma~\ref{field14}.
\[
 \max_{\pi\vdash m}\left(u^{e(\pi)}
 \prod_{d\in\pi}\frac{G(d)}{t}\right)
 u^{mw+m(m+\epsilon)/2}\,
 \frac{G(w)}{(q-1)^{\mathbf1_{w>0}}}\,\eta .
\]
Here $e(\pi)=\sum_{i<j}\pi_i\pi_j$, $\epsilon=1$ in the
symplectic case and $-1$ otherwise, and $\eta=2$ for orthogonal
groups in even characteristic and one otherwise.
For orthogonal field elements use the polar flag of
Section~\ref{formsec}. Replace the middle factor by $I(w)$,
since the projective middle maps lie in one coset of the
completely reducible linear image. As in Lemma~\ref{field14},
the normalized lifts on a nonzero middle section cancel
the scalar divisor on the whole space.

We may also take $\eta=1$ here. Indeed the extra factor two
in the corner count of Proposition~\ref{natural8} occurs only
in even characteristic when the quadratic form on $W$ is
$\ell^2$ with $\ell\ne0$. Use the unique isometric lifts.
Then $\ker\ell$ is invariant and on $W/\ker\ell$ the field
part determines the map in the coordinate $\ell$. Choosing
the flag through this kernel saves $G(1)/t=q-1\ge3$ on the
last factor of $W$.

Let $N$ be $|\mathrm{Sp}_8(q)|/g$ or
$|\mathrm O_8^+(q)|/(2g^2)$, respectively, so $|T|\ge N$.
By descent as in \eqref{fieldclass}, the centralizer in $T$
has order at most $c=|\mathrm{Sp}_8(v)|$ or $|\mathrm O_8^-(v)|/2$.
Indeed in the orthogonal case at most half the projective
similarities over the fixed field can belong to $T$ after
extension. In odd characteristic the determinant must equal
the fourth power of the multiplier, and in even characteristic
the Dickson invariant is unchanged by the rank formula.
A reflection in odd characteristic or a symmetry in even
characteristic therefore lies outside $T$.
Thus each nonidentity field part contributes at most
$h^5(c/N)^4$. There are two such parts for $8$ and one for
$4,9$. The field entries are evaluated in \texttt{field30.py}.

For the order bound $h_0$ take $u=q$, $t=1$ in the displayed
maximum with the original middle factor and $\eta$. When $w>0$ we can retain
the denominator $q-1$, since the middle map determines the
multiplier and we count modulo simultaneous scalars. For
$w=0$ the multiplier has at most $q-1$ choices before this
division. Since $|\mathrm{Out}(T)|\le48$ in all rows, the
orbit factor is at least $N^4/(48h_0^5)>1000$. This holds for
all $L$, as $B_i\cap T$ acts on the natural space projectively.

\smallskip\noindent
\emph{Three-cycles on the outer nodes.}
We are left with plus type. Retain $K=H\cap T$ and the two
cases of Proposition~\ref{triality8}. Suppose first that
$O_p(K)=1$. The inverse image of $K$ in $\Omega_8^+(q)$ acts
faithfully on the sum of the composition factors. These
factors can be given a nondegenerate invariant bilinear form.
Indeed split off any nondegenerate irreducible subspace, and
for a totally isotropic irreducible subspace pair it with its
dual quotient and continue on the perpendicular quotient.
The kernel of this action is a normal $p$-group and meets
the scalar kernel trivially. The inverse image contains the
$g$ central scalars, so $|K|\le B=I(8)/g$. There are
at most $2g^2$ relevant $T$-cosets, or three times as many
at $8$. The centralizers listed in Proposition~\ref{triality8}
have order at most $|G_2(q)|$, including $ {}^3D_4(2)$ at $8$.
Thus a bound in this case is
\[
 2g^2(1+2\mathbf1_{q=8}) B^5
 \left(\frac{|G_2(q)|}{N}\right)^4 .
\]
Write $R_{\mathrm{cr}}$ for this bound. For $O_p(K)\ne1$ use
the two parabolic bounds of Proposition~\ref{triality8}.
For each $q$ let $s_q,w_q,f_q$ be the semisimple, unipotent and
field bounds in the orthogonal row, divided by $10^6$.
The three-node covering bounds the sum over elements fixing an
outer node by $3(s_q+w_q+f_q)$. Thus in plus type
\[
 M_T(H)\le 3(s_q+w_q+f_q)+
 \max\left\{R_{\mathrm{cr}},\frac{c}{q^3},
             \frac{cq^9(q-1)m^2}{(q^2+1)^8}\right\},
\]
where $c=6$ for $q=8$ and $c=2$ otherwise, and $m=24$ for
$q=5$ and $m=q(q-1)$ otherwise. Using the three columns of the
table and the completely reducible bounds from \texttt{field30.py}
gives the following upper bounds. The $R_{\mathrm{cr}}$ column
is given in millionths.
\[
\begin{array}{c|r|c}
 q& 10^6 R_{\mathrm{cr}}\text{ (upper bound)} & M_T(H)\text{ (upper bound)}\\ \hline
 4&46&0.681390\\
 5&201627&0.659880\\
 7&1&0.031612\\
 8&1&0.055638\\
 9&1&0.022969
\end{array}
\]
For symplectic and minus type, the sum of the three contributions
in each row is less than $0.8$. Thus $M_T(H)<0.8$ in every case.
For five independently chosen subgroups, \eqref{holder} and
\eqref{number} give more than $1000(1-0.8)>5$ regular orbits.
\end{proof}

\begin{proposition}\label{binaryplus}
The group $T=\mathrm{P}\Omega_8^+(2)$ satisfies \textup{$(*)$}.
\end{proposition}
\begin{proof}
Let $H\le\Aut(T)$ be solvable and write $K=H\cap T$.
For each outer node intersect $H$ with its stabilizer.
In the corresponding natural action the inner involutions
have even rank after subtraction of the identity and the others
have odd rank, by the Dickson invariant. Each inner class occurs
at all three nodes and each outer involution class at just one,
since $\mathrm{Out}(T)\cong S_3$. Thus the involution contribution
is the average over the nodes of $E+3O$, where $E$ and $O$
are the even-rank and odd-rank contributions at that node.

At each node Lemma~\ref{uniform11} gives
\[
 E+3O\le\sum_{s,a}(2-(-1)^s)\frac{h_{s,a}(m)^5}{L_{s,a}^4}<0.345
\]
by \texttt{peel39.py}, including any splitting of types.

Odd prime order elements fixing a node belong to $K$.
The binary orthogonal semisimple bound in
Proposition~\ref{small8} uses the smaller ambient order and
larger centralizers for either sign. Thus the classes fixing
a node contribute less than $0.345+0.292/2=0.491$ to
$W_{T,5}(H)$. For triality, inversion exchanges the two
directions, so it suffices to sum the unweighted terms in one.

If $O_2(K)\ne1$ and triality occurs, use the invariant parabolic of
Proposition~\ref{triality8}. For the outer Levi each of the
first two maps has at most six choices and the center is
trivial. For the central Levi allow the full parabolic.
The respective bounds are
\[
 6^2\cdot2^9/25^4,\qquad 6\cdot2^{11}/105^4,
\]
both below $0.048$.

Suppose $O_2(K)=1$. Every triality element of order three
has $T$-class size at least $|T|/|G_2(2)|=14400$ by
Proposition~\ref{triality8}. We bound their total number in $H$
in one direction by $1080$.

We may assume $K\ne1$. Choose a minimal normal subgroup $E$
of $H$ contained in $K$. It is elementary abelian of order
a power of $r=3,5$ or $7$. Within a $T$-coset, elements
normalizing (centralizing) $E$ form at most one coset of
$N_T(E)$ (respectively $C_T(E)$).
For $r=7$ a nontrivial irreducible summand has dimension
three and occurs with its distinct dual. Hence $E$ is cyclic
and $|N_T(E)|\le6\cdot7\cdot6=252$, allowing the full
orthogonal group on the remaining plane.
For $r=5$ each nontrivial irreducible summand has dimension four and
is self-dual. If $E$ is cyclic, every normalizing element
of order three centralizes it. Then $|C_T(E)|$ is at most
$5|\mathrm O_4^-(2)|=600$ with a fixed four-space and at most
$|\mathrm{GU}_2(4)|=300$ otherwise. If $|E|=25$, the two
independent characters up to Frobenius give centralizer order
$25$ and at most $2\cdot4^2$ actions of $N_T(E)$ on $E$.
Thus $800$ suffices in these cases.

Let $r=3$. The nontrivial irreducible binary modules of $E$
are planes indexed by inverse pairs of characters. Each nontrivial isotypic
component carries a hermitian form over $\F_4$, so it splits
into anisotropic planes. The fixed space has the sign of a sum
of the remaining anisotropic planes. Thus $E$ lies in a group
$A\cong C_3^4$ of independent plane rotations. Conversely every
elementary abelian subgroup of order $81$ containing $E$ arises
this way, since faithfulness requires four independent characters.

Identify $A$ with $\F_3^4$ and let weight count nonzero entries.
By the half-spin weights in Proposition~\ref{small8}, the natural
and two spin fixed dimensions for weights one through four are
\[
 (6,0,0),\quad(4,4,4),\quad(2,2,2),\quad(0,0,6)
\]
up to interchanging the spin entries. Hence a line of weight
one or four cannot itself be $E$ if triality occurs.

Count the possible $A$. In multiplicity two the decomposition
into orthogonal lines is unique since $|\mathrm{GU}_2(2)|=18$.
Likewise $|\mathrm O_4^+(2)|=72=6^2\cdot2$ gives uniqueness
on a fixed four-space. Thus $A$ is unique unless a nontrivial
character pair has multiplicity three. In that case there are
$|\mathrm{GU}_3(2)|/(3^3\cdot6)=4$ choices and $E$ has a unique
line of weight three (where the fourth coordinate vanishes).
Each triality element of order three normalizing $E$ fixes this
line pointwise and normalizes at least one of the four groups $A$.

A triality element of order three normalizing $A$ induces a matrix
$D$ preserving the dot product. Indeed weight one goes to four
and weight two to two, so the columns have norm one and are
pairwise orthogonal. The four distinct character pairs give
$C_T(A)=A$. Even across both directions $D$ determines the coset
modulo $A$, since a diagram cycle cannot centralize $A$.
Cubing in that coset allows at most $|\ker(I+D+D^2)|$ choices.

The dot product has plus type, with $16$ singular lines
(the lines of weight three). Thus $D$ fixes at least one.
At each line the elements of order three are the eight
nonidentity elements of the unipotent radical, since the
Levi group has order eight. For the form $x_1x_4+x_2x_3$
with fixed line $\langle e_1\rangle$ they are
\[
 \begin{pmatrix}1&-b&-a&-ab\\0&1&0&a\\0&0&1&b\\0&0&0&1\end{pmatrix},
 \qquad (a,b)\ne(0,0).
\]
For the dot product, choose the fixed line spanned by
$b_1=(1,1,1,0)^{\mathsf T}$ and take the other basis vectors to be
\[
 b_2=(1,-1,0,1)^{\mathsf T},\qquad
 b_3=(1,-1,0,-1)^{\mathsf T},\qquad
 b_4=(1,1,-1,0)^{\mathsf T}.
\]
The Gram matrix has ones on its antidiagonal and zeros elsewhere.
If $B$ has columns $b_i$, the action in the original coordinates
is $BDB^{-1}$. Signed coordinate permutations preserve weights
and are transitive on the $16$ singular lines. It therefore suffices
at each line to count the matrices at $\langle b_1\rangle$.
Substitution gives four columns of weight four for each of the
four pairs with $ab=0$ and for the two pairs with $a=-b\ne0$.
For the two pairs with $a=b\ne0$, all columns have weight one,
so these pairs are excluded.

For $ab=0$, the fixed plane is totally singular and contains
four lines. Also $(D-I)^2=0$, so $|\ker(I+D+D^2)|=81$.
For $ab\ne0$, the fixed plane is $\langle b_1,ab_2-bb_3\rangle$
and has only one singular line, since $ab_2-bb_3$ is nonsingular
and is orthogonal to $b_1$. Here $I+D+D^2=(D-I)^2$ has rank one,
so the kernel has size $27$. Thus the total for a unique $A$,
counting both directions of the diagram cycle, is at most
$16(4\cdot81/4+2\cdot27)$. Inversion exchanges the directions,
so each contributes at most $1080$. For four choices of $A$,
the prescribed line yields at most $4(4\cdot81+2\cdot27)/2=756$
in each direction, again by inversion.

Consequently $W_{T,5}(H)<0.491+\max\{0.048,1080^5/14400^4\}<0.54$.
The bound $h_0=442368$ in Proposition~\ref{small8} applies to both
signs. By \eqref{number} there are more than
$0.46|T|^4/(6h_0^5)>4100$ regular orbits.
\end{proof}

\section{The families treated directly}
\begin{proposition}\label{families}
Each nonabelian simple group in the following list satisfies $(*)$.
\begin{enumerate}[label=\textup{(\roman*)}]
\item Alternating and sporadic simple groups.
\item All $\PSL_n(q)$ and $\mathrm{PSU}_n(q)$.
\item All simple symplectic and orthogonal groups except
$\mathrm{P}\Omega_8^\pm(3)$.
\item $ {}^2B_2(q)$, $ {}^2G_2(q)'$, $ {}^2F_4(q)'$.
\end{enumerate}
Only nonabelian simple members of the families are included.
Throughout, we identify odd-dimensional orthogonal groups in
even characteristic with the symplectic groups in dimension
one less.

\end{proposition}
\begin{proof}
For alternating groups use Corollary~\ref{prop:alt-five}.
For sporadic socles every triple of solvable subgroups is regular
by \cite[Proposition~4.12]{amb}. Hence the first three cosets
can be chosen with trivial common stabilizer, and the fourth
coset can be chosen arbitrarily. For the Baby Monster the
regularity of the first four entries also follows directly from
\cite[Proposition~4.3 and Lemma~4.10]{amb}. Varying the fifth
coset gives at least five distinct regular orbits as in
Section~\ref{count}.

For the other groups the following table gives the propositions
used, subject to the usual low-dimensional isomorphisms.
In particular $ {}^2G_2(3)'\cong\PSL_2(8)$,
$G_2(2)'\cong\mathrm{PSU}_3(3)$ and $\mathrm{Sp}_4(2)'\cong A_6$.
The six-dimensional orthogonal groups of plus and minus type
give the projective special linear and unitary groups of degree four,
respectively, on passing to the simple quotients.
\begin{center}
\begin{tabular}{ll}
\hline
Family & Propositions\\ \hline
Linear & \ref{psl2}, \ref{psl3}, \ref{psl4}, \ref{linear2}\\
Unitary & \ref{prop:threeunitary}, \ref{psl4}, \ref{psu5}, \ref{unitsix}, \ref{unitarytwo}, \ref{nine}, \ref{forms10}\\
Symplectic and orthogonal, $n\ne8$ & \ref{spfour}, \ref{spsix}, \ref{oddseven}, \ref{nine}, \ref{forms10}\\
Symplectic and orthogonal, $n=8$ & \ref{natural8}, \ref{prime8}, \ref{triality8}, \ref{small8}, \ref{binaryplus}\\
Exceptional groups in the list & \ref{prop:sz}, \ref{prop:ree}\\ \hline
\end{tabular}
\end{center}
\end{proof}
\section{Exceptional groups in a least counterexample}\label{sec:leastexc}

Write $c(B)$ for the number of subgroups of prime order in $B$.

\begin{lemma}\label{excweight}
Suppose $L,B_1,\ldots,B_5$ give a counterexample to $(*)$
and all nonidentity fixed point ratios on the five factors
are at most $1/e$, where $e\ge1$ and $|T|>(4e)^4$.
Every degree is at least $4e$. Fix some coordinates with
common stabilizer $B$, leaving $m$ free. Then
\[
             e^m\le c(B)+4^{1-m}|B|.
\]
In particular $|B|>0.97e^4$ for one fixed coordinate and
$|B|>0.9e^3$ for two.
\end{lemma}
\begin{proof}
Faithfulness gives degree at least four. If the degree were
below $4e$, some nonidentity element of $T$ would fix four
distinct points by orbit-stabilizer, a contradiction.
A random completion has nontrivial stabilizer with probability
at most $c(B)/e^m$, by summing over subgroups of prime order.
The remaining completions form at most four regular $B$-orbits,
since every transporter between completions belongs to $B$.
Thus at most $4|B|$ of the at least $(4e)^m$ completions
are regular. Now use $c(B)<|B|$.
\end{proof}

For $1\le k\le3$ prescribed overgroups in Proposition~\ref{minimal}
write $m=5-k$. Assume $|T|>(4e)^4$. If $S$ satisfies the
hypotheses of Corollary~\ref{perfectlift}, or if $S=1$, then
a counterexample requires
\begin{equation}\label{radmass}
               \tfrac34 e^m<|K|/|S/Z(S)|.
\end{equation}
Indeed, for $S=1$ use Lemma~\ref{excweight} with
$B=\bigcap_{i\le k} B_i\le K$, since $1+4^{1-m}<4/3$.
Otherwise $e^m\le c(R)$, as independent conjugates of the
remaining entries must meet $R$ nontrivially in common by
Corollary~\ref{perfectlift}. Now $|R|\le |K|/|S/Z(S)|$
since $R\cap S=Z(S)$.

We shall use a simple fact about fixed points. Let $F$ be an
endomorphism of a group $U$ with $U^F$ finite, and let $C$ be a
finite $F$-stable central subgroup of $U$. Put
$C_F=\{c^{-1}F(c):c\in C\}$. The map
\[
 \partial\colon (U/C)^F\longrightarrow C/C_F,\qquad
 uC\longmapsto u^{-1}F(u)C_F
\]
is well defined since replacing $u$ by $uc$ changes $u^{-1}F(u)$
by the factor $c^{-1}F(c)$. It is a homomorphism because
$u^{-1}F(u)\in C$ is central. If $\partial(uC)=1$, write
$u^{-1}F(u)=c^{-1}F(c)$ with $c\in C$. Then $uc^{-1}\in U^F$.
Conversely every element of $U^F$ maps into $\ker\partial$.
Since $|C/C_F|=|C^F|$, we have
\[
 |(U/C)^F|=\frac{|U^F|}{|C^F|}\,|\operatorname{im}\partial|,
 \qquad |\operatorname{im}\partial|\mid |C^F|.
\]
In particular $|(U/C)^F|$ divides $|U^F|$, and the image of
$U^F$ in $(U/C)^F$ has abelian quotient. For an $F$-equivariant
central isogeny, apply this to the groups of points over the
algebraic closure. On these points the isogeny is surjective
with finite central kernel.

\begin{lemma}\label{units}
In a counterexample no $B_i$ normalizes a subsystem with two
unitary $A_2$ factors in $F_4(2)$ or three in $ {}^2E_6(2)$.
\end{lemma}
\begin{proof}
Let $H$ be the connected subgroup, $N$ its stabilizer in
$\Aut(T)$ and $n=2,3$, respectively. By
\cite[Examples~1.4, 1.5 and Table~5.1]{lssrank}, $H$ is
a central quotient of $\mathrm{SL}_3^n$ with center of order
three. Thus $|H^F|$ divides $216^n$ by the preceding observation.
In the inner-diagonal group the normalizer modulo $H^F$ has
order two for $n=2$ and permutes the factors as $S_3$ for $n=3$.
Outside the inner-diagonal group there is at most one further
coset, interchanging long and short roots when $n=2$.
Thus $|N|$ divides $2n!\,216^n$.

On the rational points of the adjoint quotient of $H$,
the group $N$ acts through $\Aut(P)\wr S_n$, where
$P=\mathrm{PGU}_3(2)$ has order $216$. Indeed the lifts
commute with $F$. The nine involutions of $P$ correspond to
the nine isotropic lines, since each lifts uniquely to a
transvection and each axis gives one. The action on these lines
is faithful and doubly transitive by the projective frame
criterion and Witt's lemma. Thus $\Aut(P)$ also acts faithfully
on the involutions, as an automorphism fixing them all preserves
the permutation induced by each element. Since $P$ is solvable
of order $2^3 3^3$, its unique minimal normal subgroup is
regular elementary abelian of order nine. Hence $\Aut(P)$
embeds in its normalizer $\mathrm{AGL}_2(3)$.

The kernel on $P^n$ meets $H^F$ in $Z(H)^F$ since $P$ is
centerless. Its image modulo $H^F$ has order at most two by
the factor permutations. Thus each image has at most six lifts,
of which at most three have order three. Indeed, modulo $Z(H)^F$
the kernel is central of order at most two, so two lifts of
the same image with cube one coincide there.

In $\mathrm{AGL}_2(3)$ at most $1+9+12\cdot3=46$ elements
square to one by the identity, negation and the twelve ordered
pairs of eigenlines. At most $9(1+8)=81$ cube to one by the
eight nonidentity unipotent linear parts. On a cycle of length
$l$ the first $l-1$ maps determine the last for an element
of order $l$. Counting in the full wreath product gives
\[
 c(N)\le 6\left(46^n+\binom n2 432\cdot46^{n-2}\right)
 +\tfrac32\left(81^n+2\binom n3 432^2\right).
\]
Thus $c(N)+|N|/64$ is below $28046$ or $4188314$,
respectively, contradicting Lemma~\ref{excweight} with
$e=13,57$ by \cite[Theorem~1]{lls}.
\end{proof}

\begin{lemma}\label{bothTori}
For $E_6(2),{}^2E_6(2)$ and $E_7(2)$ no entry of a
counterexample lies in a torus normalizer from
\cite[Table~5.2]{lssrank}.
\end{lemma}
\begin{proof}
Let $A$ be the rational torus of odd order $s$, and $W$ the
Weyl group. Modulo $A$ the normalizer acts faithfully on the
lattice through $\langle W,-I\rangle$, commuting with Frobenius
$\pm2w$, $w\in W$ (in type $E_6$, $-I$ represents the diagram
coset). Write $Y$ for the image of $B_i$ modulo scalar signs.
Then
\[
 |B_i|\le2s|Y|,\qquad c(B_i)\le(s+1)c(Y)+s+(s-1)/2.
\]
Over the identity allow inversion and prime order subgroups in $A$.
For each prime order subgroup of $Y$ lift a fixed generator.
For odd prime order only one sign is possible. For involutions
the two signs give at most $s+1$ lifts together. Indeed lifts
with the same lattice action differ by an inverted element of
$A$, and the two signs interchange the eigensubgroups
of orders $a,b$ with $ab=s$, so $a+b\le s+1$.

Reduction of the root lattice modulo two, followed by factoring
out the radical, embeds $\langle W,-I\rangle/\{\pm I\}$ in
$\mathrm{Sp}_6(2)$. Indeed the radical is zero in type $E_6$,
and in type $E_7$ it is generated by $\alpha_2+\alpha_5+\alpha_7$ (Bourbaki numbering),
of norm six. Adding this vector changes norms modulo four.
Thus roots equal in the quotient coincide modulo two, hence
are equal or opposite by evenness of the lattice. A kernel
element preserves every root line and is scalar by connectivity.

Solvable subgroups of $\mathrm{Sp}_6(2)$ have order at most
$4608$. In the irreducible case $J_6(2)=1296$ by
Lemma~\ref{orders56}. Otherwise use a nondegenerate plane or
a totally isotropic space of dimension one, two or three.
The stabilizer orders give respective bounds
\[
 6\cdot72,\quad 2^5\cdot72,\quad 2^7\cdot6^2,\quad
 2^6\cdot168/5
\]
using $\mathrm{Sp}_4(2)\cong S_6$ and simplicity of $\GL_3(2)$.

For $ {}^2E_6(2)$ and $E_7(2)$ use $s\le3^7$ and
$c(Y)<|Y|\le4608$. In split $E_6(2)$ the trivial torus is
excluded by \cite[p.~297]{lssrank}, leaving
$|\det(2w-I)|=7^3$. Thus $w^2+w+I=0$ since only $\Phi_3$
among cyclotomic polynomials of degree at most six has value
divisible by seven at two. Hence $Y\le\mathrm{GU}_3(2)$.
Indeed $w$ gives the binary space an $\F_4$-structure and
has adjoint $w^{-1}$, so the symplectic form $b$ determines
a $Y$-invariant Hermitian form $h$ by
$\operatorname{Tr}(a h(u,v))=b(au,v)$ for $a\in\F_4$.
The unitary group has nine involutions by Lemma~\ref{units}
and $3+6\cdot12+648/3^3=99$ solutions of $x^3=1$, counting
scalars, a simple eigenvalue on a nonsingular line with a
double eigenvalue on its complement, and ordered orthogonal
frames. Thus $|Y|\le648$ and $c(Y)\le58$.

In all three cases $c(B_i)+|B_i|/64<e^4$ for $e=13,57,57$
in the order of the statement, contrary to Lemma~\ref{excweight}
and \cite[Theorem~1]{lls}.
\end{proof}

\begin{proposition}\label{leastexc}
Suppose that every nonabelian simple section of every proper
subgroup of $T$ satisfies \textup{$(*)$}. Then $T$ satisfies
\textup{$(*)$} in each of the following cases:
\[
 E_6(q),\quad {}^2E_6(q),\quad F_4(q),\quad E_7(q),\quad E_8(q)\qquad(q\ge2).
\]
\end{proposition}

\begin{proof}
Suppose otherwise and choose $L,B_i$ for which the condition fails.
Proposition~\ref{minimal} applies by the hypothesis on simple sections.
Write $q=p^f$ and $D=\operatorname{Inndiag}(T)$, the group of
inner and diagonal automorphisms. In the order $F_4,E_6,{}^2E_6,E_7,E_8$
define
\[
 b=(2f,2f,2f,f,f),\qquad
 e=(q^4-q^2+1,q^4-q^2+1,q^6-q^3+1,q^6-q^3+1,q^8(q^4-1)),
\]
using the appropriate entry in each list. Thus
$[\Aut(T):D]\le b$, and by \cite[Theorem~1]{lls} the fixed point
ratio of every nonidentity element on every $L/B_i$ is at most $1/e$.

By Lemma~\ref{excweight}, $|B_i|>0.97e^4$ since $|T|>(4e)^4$.
For any intersection $K$ of up to three overgroups as in
Proposition~\ref{minimal}, $c(R(K))\ge e$. Otherwise a random
conjugate of the next entry misses the radical with positive
probability.

\smallskip\noindent\emph{Nonparabolic overgroups.}
Let $B_i\le M<L$ with $M$ maximal. Since $c(R(M))\ge e$
and $|\operatorname{Out}(T)|<e$, we have $R(M)\cap T\ne1$.
Choose a minimal nontrivial $M$-invariant subgroup $E$ of
$R(M)\cap T$. It is elementary abelian and $M=N_L(E)$ by
simplicity of $T$ and maximality of $M$. In particular $E$
lies in $D$, as required in \cite[Theorem~1]{clss}.
We show that $M$ is parabolic.
Suppose it is not. If $M$ normalizes a nontrivial subgroup
of a rational torus in $D$, choose $E$ minimal in that subgroup
among nontrivial $M$-invariant subgroups. Again $M=N_L(E)$,
since $T$ cannot normalize a nontrivial abelian subgroup of $D$.
This choice gives the two cases on p.~22 of \cite{clss}.

First consider the possibilities outside the parabolic and
maximal rank families in \cite[Table~1]{clss}. In type $E_7$
both rows have $q$ odd. The respective nonabelian composition
factors of $M\cap T$ are $D_4(q)$ and $F_4(3)$, the latter
only at $q=3$. Each survives modulo $R(M)\cap T$. Dividing
the orders in the table by these factors and allowing
$[M:M\cap T]\le 2f$ gives
\[
 |R(M)|\le 2f\max\{4\cdot4\cdot6,24\}
 \le192f<q^6-q^3+1=e.
\]
For the remaining rows in the present range we obtain the
following upper bounds, allowing for extensions outside $D$.
\[
\begin{array}{c|c|c}
 T&q& |M|\text{ at most}\\ \hline
 F_4(p)&p\ge5&2\cdot3^3|\operatorname{SL}_3(3)|\\
 E_6^\pm(p)&p\ge5&2\cdot3^6|\operatorname{SL}_3(3)|\\
 E_8(p)&p\text{ odd}&2^{15}|\operatorname{SL}_5(2)|\\
 E_8(p^f)&p\ne2,5,\ f\le2&2\cdot5^3|\operatorname{SL}_3(5)|
\end{array}
\]
Each is below $0.97e^4$, even at the smallest indicated field.

In $ {}^2E_6(2)$ the extra row has normalizer
$\mathrm{PSU}_3(2)\times G_2(2)$ in $T$, giving
$|M|\le6\cdot72\cdot12096<0.97\cdot57^4$.

In the toral case use the action of $L$ on $F$-stable subgroups
of the adjoint algebraic group, by lifts commuting with the
defining Frobenius $F$ as in \cite[p.~297]{lssrank}.
By \cite[p.~22]{clss}, $M$ stabilizes the connected centralizer
of $E$, and the intersection of its rational points with $T$
has normalizer $M$. Hence the algebraic stabilizer in $L$ is
exactly $M$. Choose an $F$-stable connected reductive subgroup
$H$ of maximal rank, of greatest dimension subject to $N_L(H)=M$.
By the theorem on p.~297 of \cite{lssrank}, $H^F\ne1$.
For $N_D(H)$ we use Tables~5.1 and~5.2. No extension structure
of the torus normalizers is needed.

For a torus of rank $r$ we have $|M|\le b(q+1)^r|W|$
since the rational torus has order $|\det(qw-I)|$, with $w$
including the diagram action, and its normalizer in $D$
modulo the torus embeds in the Weyl group $W$. The respective Weyl orders are
$1152,51840,51840,2903040,696729600$.
The bound is below $0.97e^4$ from $q=4,4,3,3,2$ respectively,
by substituting $f\le q/2$ and comparing at the endpoints.
At three in $F_4$ use $f=1$. For split $E_6(3)$ it suffices to
allow torus orders $2^6,13^3$ with quotient orders in $D$
of $51840,648$ respectively. For $F_4(2)$ use
$|M|\le2\cdot7^2\cdot72$. These bounds again suffice, and
Lemma~\ref{bothTori} covers $E_6^\pm(2)$ and $E_7(2)$.

Suppose $H$ has positive semisimple rank. Let $Q_j$ be the
simply connected finite group for each $F$-orbit of simple
components. On an orbit of length $a$ a fixed tuple is determined
by one coordinate fixed by $F^a$. Let $d_j$ be $|Q_j|$ if
solvable and $|Z(Q_j)|$ otherwise, with $d_j=2$ for
$\mathrm{Sp}_4(2)$ since its derived group is $A_6$.

Write $Z=Z(H)^\circ$. The central isogeny from the product of
$Z$ and the simply connected cover of the derived group to $H$
shows that $|H^F|$ divides $|Z^F|\prod_j|Q_j|$ and that the
image of the fixed points has abelian quotient, by the observation
before Lemma~\ref{units}.
The images of the last derived terms of the $Q_j$ therefore
generate a perfect central product $S$ with $H^F/S$ solvable.
Since $D/T$ is abelian, $S\le T$. Consequently
$S$ is the last derived term of $H^F\cap T$ and is normal in $M$.

Apply \eqref{radmass} with $K=B_iS\le M$ and $m=4$.
The quotient $K/S$ is solvable because it is an image of $B_i$.
Since $S\le H^F\cap T$, we have $K\cap D=(B_i\cap D)S$ and
$K\cap H^F=(B_i\cap H^F)S$. Thus $[K:K\cap D]\le b$ and
$[K\cap D:K\cap H^F]=u$, where $u=[B_i\cap D:B_i\cap H^F]$.
It follows that $|K|\le bu|H^F|$. The fixed point divisibility
above bounds $|H^F|$ by $|Z^F|\prod_j |Q_j|$, and
$|S/Z(S)|=\prod_j(|Q_j|/d_j)$. Consequently
\begin{equation}\label{rankestimate}
 \tfrac34 e^4 < b u\, |Z^F|\prod_j d_j.
\end{equation}

The solvable factors $A_1(2),A_1(3),{}^2A_2(2)$ have orders
$6,24,216$ on the simply connected cover. For each nonsolvable
factor of absolute rank $\ell$ we have $d_j\le2^\ell$ by the
center orders and the convention for $\mathrm{Sp}_4(2)$.
Also $|Z^F|\le(q+1)^{\dim Z}$. To bound $u$, use the solvable
image of $B_i\cap D$ in $N_D(H)/H^F$, whose order is given by
the relative Weyl group calculation in
\cite[Lemma~1.2 and Table~5.1]{lssrank}. The quotients for
$F_4$ and $E_6^\pm$ have order at most six. For $E_7(2)$ the
row $\PSL_2(128):7$ is excluded: here $L=D=T$ and $M$ is almost
simple, contrary to $c(R(M))\ge e$. The remaining quotients for
$E_7(2)$ have order at most six. For $E_7(q)$ with $q\ge3$,
the $7A_1$ row has quotient $\mathrm{GL}_3(2)$, where a solvable
subgroup has index at least five. All other quotients there have
order at most seven. For $E_8$ the largest relative quotient is
$\mathrm{AGL}_3(2)$ on the $8A_1$ row, of order $1344$.

After Lemma~\ref{units}, these data give the following bounds.
\[
\begin{array}{c|c|c}
 T&u& |Z^F|\prod_j d_j\\ \hline
 F_4,E_6^\pm &6&\max\{(q+1)^6,768\}\\
 E_7(2)&6&6^7\\
 E_7(q),\ q\ge3&34&\max\{q+1,24\}^7\\
 E_8&1344&\max\{q+1,24\}^8
\end{array}
\]
For the first row, a solvable component leaves no torus.
A single $A_1$ gives at most $24\cdot2^5$, and a unitary
$A_2$ occurs only with $\mathrm{SL}_3(4)$ in split $E_6(2)$
by \cite[Example~1.4]{lssrank}, giving $216\cdot3$.
In $E_7(2)$ the unitary $A_2$ row leaves $A_5$, giving at most
$216\cdot2^5<6^7$. Otherwise each component in characteristic
two contributes at most $6$ per node, including an $A_1(2)$.
For the last two rows the bound $\max\{q+1,24\}$ per node or
torus dimension suffices, since $216\le24^2$. Each row
contradicts \eqref{rankestimate}, using $f=1$ at two and
three and $f\le q/2$ thereafter.

\smallskip\noindent\emph{Parabolic overgroups.}
Choose maximal overgroups $M_i$ of the $B_i$. Each $M_i\cap T$
is a parabolic subgroup. Its type is specified by deleting a single
orbit of nodes under the defining diagram action and the diagram
actions induced by $L$. Indeed, deleting a smaller invariant set
would give a larger proper normalizer. We use Bourbaki numbering,
with node $2$ joined to $4$ in the diagrams of type $E$.

If two types are opposite, conjugate the corresponding parabolics
by elements of $T$ to be opposite. Then $K=M_1\cap M_2$ meets $T$
in their common Levi subgroup. For $F_4$, $ {}^2E_6$ and split
$E_6$ with a diagram action in $L$, all types are self-opposite
and there are at most four, so such a pair always exists.
For $E_7,E_8$ all types are again self-opposite. Thus it remains
to find a common Levi subgroup for three entries when there is no
opposite pair in split $E_6,E_7,E_8$ with no diagram action.

Write $u_i$ for the $i$th fundamental coweight. A vector
in its Weyl orbit specifies a conjugate of the parabolic of type
$i$, with root groups corresponding to roots taking nonnegative
values on that vector. If three such vectors have a positive
linear relation, the three parabolics intersect in the Levi
subgroup for the roots vanishing on all three. To see this, use
the adjoint algebraic group in a faithful representation. The
parabolic for an integral multiple of a coweight preserves the
associated weight filtration. A nonzero matrix entry in a common
weight basis must increase all three weights weakly, so the
relation forces equality in each. The intersection therefore
centralizes the three cocharacters. Conversely their common
centralizer belongs to all three parabolics. It is the Levi
subgroup of the roots vanishing on the generated torus.
Indeed one can take a generic integral combination of the
three vectors with the same vanishing roots. Its centralizer
is a Levi subgroup, generated by the torus and those root
groups. The Weyl group representatives are rational in the
split group and may be taken in $T$, as products of standard
rank-one representatives. Thus the choices are available
independently for the three entries.

Write $j^*$ for the node opposite $j$. With one exception
we use just two nodes $i,j$ and take
\[
                 u_i,\qquad -u_j,\qquad b u_j-a u_i.
\]
If the last vector has dominant representative a positive
multiple of $u_k$, these three types are $i,j^*,k$. The
common Levi diagram is obtained by deleting $i,j$. In
the table $ij(a,b)k$ denotes these data. For example,
$12(2,1)5$ in $E_6$ gives types $1,2,5$ since $2^*=2$
and $u_2-2u_1$ is conjugate to a positive multiple of $u_5$.
\[
\begin{array}{c|l}
 E_6&12(2,1)5,\ 13(1,1)1,\ 15(1,1)2,\ 15(2,1)3,\ 16(1,1)1\\
 E_7&15(1,1)2,\ 17(1,2)6,\ 24(2,1)1,\ 26(1,1)7,\ 35(1,2)4\\
 E_8&12(3,1)3,\ 17(1,1)8,\ 17(1,2)6,\ 23(2,1)7,\\
    &24(5,2)5,\ 35(1,2)4,\ 48(1,3)6,\ 56(1,1)8
\end{array}
\]
In $E_6$ add the triple of type $333$ given by
$u_3,v,-u_3-v$, where $v=u_1+u_2-2u_3+u_6$,
and include all diagram images. Here $v$ is dominant off
node $3$, so the surviving nodes are $4,5$.

For verification, reflect a negative coefficient $x$ by
negating it and adding $x$ to each neighboring coefficient
until all are nonnegative. This gives the stated dominant
rays. It remains to consider the nondecreasing lists of five
nodes not containing $j,j^*$ in distinct positions. Each of these
$64,21,56$ lists, respectively, contains one of the triples
up to permutation (see \texttt{levi.py}).

Finally take $K$ to be the intersection of the chosen $k=2$
or $3$ overgroups. For the common Levi subgroup $H$ we have
$H^F\cap T\le K\cap D\le H^F$ by the root description. For
the same perfect product $S\le H^F\cap T$, the quotient
$(K\cap D)/S$ is a subgroup of the solvable group $H^F/S$, and
$K/(K\cap D)$ is solvable. Thus $K/S$ is solvable. Using
$[K:K\cap D]\le b$ and $|K\cap D|\le |H^F|$ in
\eqref{radmass} gives
\[
 \tfrac34 e^{5-k}<\frac{|K|}{|S/Z(S)|}\le b|Z^F|\prod_j d_j.
\]
For $t$ deleted nodes
the connected center has $(q-1)^t$ rational points in split
type and at most $q^2-1$ in twisted type, using the simple roots
as coordinates on the adjoint torus.

For a pair at most two nodes are deleted. At most one isolated
node remains except for deletion of $3,5$ in $E_6$ or $2,3$
in $F_4$, leaving $A_1^2 A_2$ or $A_1^2$. The $A_2$ on nodes
$2,4$ is split even in twisted type. Thus at $q=2,3$ the right
side is at most
\[
  b(q^2-1)\max\{2^{r-1},\,q(q^2-1)2^{r-2},\,[q(q^2-1)]^2\,3\}<\tfrac34 e^3,
\]
where $r$ is the ambient rank. At $q\ge4$ use $q(q^2-1)2^7<\tfrac34 e^3$.

For a triple we delete two nodes with at most one isolated
node left, or four nodes leaving $A_2$ for $333$ and its image.
Thus for $q=2,3$ the bound is
\[
 \max\{(q-1)^2q(q^2-1)2^{r-3},\,3(q-1)^4\}<\tfrac34 e^2
\]
since $b$ can be replaced by $f=1$ in the absence of diagram
automorphisms. For $q\ge4$ even $q(q-1)^4 2^6<\tfrac34 e^2$.
This proves the proposition. For the polynomial comparisons
in the rank and Levi bounds one may expand the differences
at the lower endpoints, as in \texttt{rank23.py}.
\end{proof}

\begin{proposition}\label{ranktwo}
Under the hypothesis of Proposition~\ref{leastexc} the conclusion
also holds for $G_2(q)$ with $q\ge3$ and $ {}^3D_4(q)$ with $q\ge2$.
\end{proposition}
\begin{proof}
Suppose that $L,B_1,\ldots,B_5$ give a counterexample. For
$q=p^f$ let $a=|\operatorname{Out}(T)|$ and let $1/e$ be the
bound in \cite[Theorem~1, Table~1]{lls}. We have
\[
\begin{array}{c|cc}
 T&a&e\\ \hline
 G_2(q)& f\ (2f\text{ if }p=3)& q^2-q+1\ (52/7\text{ if }q=4)\\
 {}^3D_4(q)&3f&q^4-q^2+1
\end{array}
\]
Write $x=q,q^2$, respectively. Since $|T|>x^{14}/2>(4e)^4$,
Lemma~\ref{excweight} gives $|B_i|>0.97e^4$. Take a maximal
overgroup $M<L$ of $B_i$ and write $U=M\cap T$. As before,
$|R(M)|\ge e>a$, so $R(U)\ne1$.

Use \cite[Tables~8.30, 8.41, 8.42 and 8.51]{bhrd} for $U$,
including the extensions by outer automorphisms. In $G_2(q)$ in
characteristic three, the Borel subgroup that occurs when a graph
automorphism interchanges the two types of maximal parabolics lies
in a parabolic of each type. The almost simple cases, including $G_2(2)\cong\mathrm{PSU}_3(3).2$ when it
occurs, are excluded by $R(U)\ne1$. In $G_2(q)$ the $A_2$ rows give
$\tfrac34 e^4<6a$ by \eqref{radmass} with $S=\operatorname{SL}_3(q)$
or $\operatorname{SU}_3(q)$, a contradiction. Indeed $S$ is the
last derived term of $U$ and $[U:S]|Z(S)|\le6$.

For $x\ge5$, the remaining nonparabolic rows with nontrivial
radical satisfy $|B_i\cap T|\le x^6$. The two rank-one factors
together give at most $x^6$. In $G_2(q)$ the bounds for tori and
$2^3.\operatorname{SL}_3(2)$ are $12(q+1)^2$ and $1344/5$,
respectively, since a solvable subgroup of a nonsolvable group
has index at least five. In triality type use $2q^8(q^2+q+1)$
and $24(q^2+q+1)^2$ for the degree-three and torus rows.
Then $0.97e^4<|B_i|\le ax^6$, contrary to $a\le x/2$ and
$e\ge21x^2/25$ for $x\ge5$.

It remains to check $G_2(3)$, $G_2(4)$ and ${}^3D_4(2)$,
using the maximal-subgroup lists for the simple groups and
for their automorphism groups \cite{atlas8}. In $G_2(3)$, after
the almost simple and $A_2$ rows have been removed, the two
remaining nonparabolic possibilities for $U$ are
$2^3.\operatorname{SL}_3(2)$ and $2^{1+4}:3^2:2$.
Thus $|B_i|\le2\max\{1344/5,576\}<0.97\cdot7^4$.
In $G_2(4)$ the nonparabolic rows are $J_2$,
$\mathrm{PSU}_3(4):2$, $3.\PSL_3(4):2$, $\mathrm{PSU}_3(3):2$,
$A_5\times A_5$ and $\PSL_2(13)$. Only the split $A_2$ row
$3.\PSL_3(4):2$ has a nontrivial radical, and that row has
already been excluded by \eqref{radmass}. In ${}^3D_4(2)$
the row $\mathrm{PSU}_3(3):2$ has trivial radical. Every other
nonparabolic row has order at most $|S_3\times\PSL_2(8)|=3024$,
so $|B_i|\le3\cdot3024<0.97\cdot13^4$.

Hence each $B_i\cap T$ lies in a maximal parabolic of $T$.
Two of these parabolics have the same type and can be made opposite by
$T$ since the relative Weyl group has type $G_2$. This choice
works even if $L$ interchanges types. The corresponding two entries have
common stabilizer $K$ with
\[
 |K|/a\le (q-1)|\operatorname{SL}_2(x^2/q)|<x^5
\]
by the Levi orders (in triality type the other order is
$(q^3-1)|\operatorname{SL}_2(q)|$). For $x\ge5$ this gives
$|K|/e^3<\tfrac12(25/21)^3<0.9$. For the three small fields
the Levi orders give
\[
\begin{array}{c|l|c}
 T & \text{upper bound for }|K| & e\\ \hline
 G_2(3) & 2(3-1)|\operatorname{SL}_2(3)|=96 & 7\\
 G_2(4) & 2(4-1)|\operatorname{SL}_2(4)|=360 & 52/7\\
 {}^3D_4(2) &
 3\max\{(2-1)|\operatorname{SL}_2(8)|,(2^3-1)|\operatorname{SL}_2(2)|\}
 =1512 & 13
\end{array}
\]
Each upper bound is less than $0.9e^3$, contrary to
Lemma~\ref{excweight}.
\end{proof}

\section{The two orthogonal groups over the field of order three}
\label{sec:last}

Let $T=\mathrm P\Omega_8^\epsilon(3)$, let $V$ be the natural space
and let $A_0$ denote the natural group of projective similarities.
The multiplier has two possible values and the scalars
have order two, so $|A_0|=|\mathrm O(V)|$. Hence
$[A_0:T]$ is eight in plus type and four in minus type.
The outer groups have orders $24$ and $4$, respectively
\cite{atlas8}. Thus $[\Aut(T):A_0]\le3$. We first find
four conjugates whose intersection meets $A_0$ trivially.

\subsection*{Two parabolic actions over the field of order three}
For $k=2,3$
write $\mathcal X_k$ for the totally singular $k$-spaces.
Both actions are transitive under $T$, by Witt's lemma and
the determinant and spinor norm on the remaining perpendicular
quotient. In split type $D_4$ use the
simple roots $\epsilon_i-\epsilon_{i+1}$ for $1\le i\le3$ and
$\epsilon_3+\epsilon_4$ in hyperbolic coordinates $e_i,f_i$.
The outer nodes $1,3,4$ correspond respectively to
\[
 \langle e_1\rangle,\qquad
 \langle e_1,e_2,e_3,f_4\rangle,\qquad
 \langle e_1,e_2,e_3,e_4\rangle.
\]
Indeed among the negative simple root groups only the
corresponding one moves the indicated space. These last two
spaces represent the two families of maximal singular spaces.
The split diagram group acts over $\F_3$
\cite[p.~388, (1)]{kt}, permuting the standard parabolics
by their nodes. The three types are distinct under $T$.
The natural group fixes the line type and contains the
interchange of $e_4,f_4$. Since it has index three, it is
exactly the stabilizer of the line type in $\Aut(T)$.

Write $W(H)=W_{T,4}(H)$ for the weighted fourth moment
of Section~\ref{count}.

\begin{proposition}\label{ternary}

If $H\le A_0$ stabilizes a totally singular plane or three-space,
then $W(H)<0.894$.
\end{proposition}
\begin{proof}
Let $b_k=|\mathcal X_k|$ and let $f_k(x)$ count the fixed
$k$-spaces in $\mathcal X_k$. By transitivity, a uniform
$T$-conjugate of $x$ stabilizes the given space with probability
$f_k(x)/b_k$. Thus
\[
 W(H)\le\sum_x\frac{1}{|x|-1}
               \left(\frac{f_k(x)}{b_k}\right)^4
\]
over prime order elements of $A_0$.

The resulting bounds, rounded up in millionths, are
\[
\begin{array}{c|rr|rr}
 \epsilon & b_2 & 10^6 W\ (k=2) & b_3 & 10^6 W\ (k=3)\\\hline
 +&36400&612587&44800&780603\\
 -&29848&637096&22960&893795
\end{array}
\]
Write $L(n,j)$ for the Gaussian coefficient over $\F_3$
and $S(V,j)$ for the number of totally singular $j$-spaces.
Counting successive singular lines in dimension $2a$ of sign
$\eta$ over $\F_q$ gives
\[
 S(V,j)=\prod_{i=0}^{j-1}
 \frac{(q^{a-i}-\eta)(q^{a-i-1}+\eta)}{q^{j-i}-1}.
\]
In dimension $2a+1$ replace the numerator by $q^{2(a-i)}-1$.
Unless specified, $q=3$. Count nondegenerate subspaces by
orthogonal order ratios, using multiplicativity of determinant
square classes and sign $(-1)^a\det V$ in dimension $2a$.

\smallskip\noindent
\emph{Semisimple elements.}
A lift of a projective
involution has square $I$ or $-I$, and multiplier $1$ or $-1$.
For square and multiplier both one, sum over orthogonal
decompositions $V=V_1\perp V_2$ with $1\le\dim V_1\le4$,
giving weight one half when the dimensions agree. The number
fixed is
\[
       \sum_{j=0}^k S(V_1,j)S(V_2,k-j).
\]
Indeed every invariant subspace splits over the two eigenspaces.
For square one and multiplier $-1$ the two spaces are dual
totally singular four-spaces, so the sign is plus. Use
$|\mathrm O(V)|/(2|\GL_4(3)|)$ elements and replace the
product in the sum by $L(4,j)L(4-j,k-j)$, since the second
subspace annihilates the first.

With square $-I$ every invariant subspace has even dimension. For multiplier $-1$
the operator is self-adjoint and defines a four-space over
$\F_9$ with a symmetric form whose trace gives the original
bilinear form. Indeed trace duality recovers the form from
the pairings with all scalar multiples of either argument.
The invariant singular planes are the singular lines for
this form. Its sign equals $\epsilon$. Indeed with
$\F_9=\F_3(i)$ and $i^2=-1$, a diagonal coefficient $a+bi$
gives a trace block of determinant $-4(a^2+b^2)$ in the
basis $1,i$. The four minus signs cancel, and the norm
preserves square classes. Thus there are
$|\mathrm O(V)|/(2|\mathrm O_4^\epsilon(9)|)$ elements.
For multiplier one the same construction gives a hermitian
form. The underlying space has plus type and one uses
$|\mathrm O(V)|/(2|\mathrm{GU}_4(3)|)$ elements with
$(3^4-1)(3^3+1)/8$ fixed planes, by the hermitian line count.
In both cases the order ratios follow by changing bases over
$\F_9$ and counting lifts in opposite pairs.

Every element of prime order $p\ge5$ lies in $T$ and has
a unique isometric lift of order $p$. A fixed singular
plane is fixed pointwise since $p\nmid|\GL_2(3)|$.
The moving space has dimension at least four, as nontrivial
constituents of degree three occur in dual pairs. Hence
$f_2\le8$, the number of singular planes in a split
four-space. A fixed singular three-space cannot be fixed
pointwise, since its dual quotient would also be fixed.
It is therefore irreducible, and occurs together with its
distinct dual, each once. Thus $f_3\le2$. Use at most
$|T|$ elements with weight at most $1/4$.

\smallskip\noindent
\emph{Elements of order three.}
For the isometric lift $x$ of order three let $N=x-x^{-1}$.
Then $N$ is skew-adjoint, $N^3=0$, and $x$ is a polynomial
in $N$, since the linear coefficient of $N$ in terms of
$x-I$ is nonzero. Let $U=\operatorname{im}N$,
$R=U\cap U^\perp$, $r=\dim R$ and $d=\dim U-r$.
The induced map $U^*\cong V/U^\perp\to U$ is invertible
and alternating. Its inverse is a nonsingular alternating
form $A$ on $U$, with $A(Nv,u)=(v,u)$.
Now $N(U)=R^{\perp_A}$ is contained in $R$ since $N^3=0$.
In particular $d\le r$, $r+d$ is even and $2r+d\le8$.
The possibilities for $(r,d)$ are
\[
                 (2,0),\ (4,0),\ (1,1),\ (3,1),\ (2,2).
\]
Choose $R$ totally singular and $U/R$ nondegenerate in
$R^\perp/R$. These determine $U$. The number of choices for
$A$ is two in dimension two and at most
$|\GL_4(3)|/|\mathrm{Sp}_4(3)|=468$ in dimension four.
For $(2,2)$, $R$ is Lagrangian for $A$, so use
$3|\GL_2(3)|=144$ by choosing the cross pairing and the
alternating form on a complement. The data determine $N$.

These data give $N^3=0$ and the isometry $x=I-N-N^2$.
For each type of $U/R$ they form one orthogonal orbit.
Indeed Witt's lemma first identifies the spaces $U$.
Split off a symplectic complement of $R^{\perp_A}$ in $R$.
Lift a fixed basis of $U/R$ orthogonally for $A$ to this
complement, and take the dual basis in $R^{\perp_A}$.
Adding combinations of the dual vectors makes the lifts
mutually orthogonal for $A$. The resulting bases for any two
choices of $A$ correspond by an isometry of $U$, since they
agree modulo its radical. Apply Witt's lemma again.

Write $K=\ker N=U^\perp$, $t_j=S(K,j)$ and
$s=S(\ker N^2,1)-t_1$. Here $K/R$ is the orthogonal complement of
$U/R$ in $R^\perp/R$, and $\ker N^2=(\operatorname{im}N^2)^\perp$
with $\dim\operatorname{im}N^2=d$. For a radical line $D$
use $S(X,j)=S(X/D,j-1)+3^jS(X/D,j)$ by separating spaces
containing $D$. Then
\[
 f_2=t_2+s/3,\qquad
 f_3\le t_3+\frac{cs+S(V,1)-s-t_1}{9},
\]
where $c=\min\{13+3\epsilon,(t_1-1)/3\}$, reduced to four
when $(r,d)=(4,0)$.

Indeed each of the $s$ moving singular lines $\langle v\rangle$
in $\ker N^2$ generates a singular plane $P=\langle v,Nv\rangle$
by skew-adjointness. Each such plane has three moving lines.
In an invariant singular three-space of rank one for $N$ there
are nine moving lines. For each, the space extends $P$ by a
singular line in $P^\perp/P$, giving at most $13+3\epsilon$
choices. This line is represented by a fixed vector, so there
are also at most $(t_1-1)/3$ choices, the number of singular
lines in $K/\langle Nv\rangle$. When $(r,d)=(4,0)$ we have
$K=K^\perp$ and $v\notin K$, so
$(K\cap v^\perp)/\langle Nv\rangle$ has just four lines.
In rank two each of the nine lines outside $\ker N^2$ in the
three-space generates it. See \texttt{planes47.py}.
\end{proof}
\begin{corollary}\label{lastthree}
For a solvable $H\le A_0$ either $W(H)<0.894$ or, after
conjugacy in $\Aut(T)$, one of the following holds.
\begin{enumerate}[label=\textup{(\roman*)}]
\item $H\le A_0$ stabilizes a singular line $D$ and its
action on $D^\perp/D$ preserves no nonzero totally singular
subspace.
\item $H\le A_0$ preserves no nonzero totally singular subspace
of the natural space.
\end{enumerate}
In either case the linear inverse image on the
indicated space is completely reducible.
\end{corollary}
\begin{proof}
By Proposition~\ref{ternary} only dimensions one and four
need consideration. An invariant singular four-space requires plus type.
Since $H\le A_0$ fixes node $1$ and preserves the family of its
invariant maximal singular space, it fixes a second outer node
and hence all three. By Witt's lemma we may take the space,
together with an invariant line in it if specified, to standard
position. For the space alone choose a diagram automorphism
sending its node to $1$. For the flag send its two nodes to
$3,4$. In either case the conjugated group still fixes node $1$,
so it belongs to $A_0$. It normalizes the
resulting parabolics in $T$ and therefore preserves their
spaces, the fixed spaces of the unipotent radicals.
This gives a line in the first case and the intersection
of two maximal spaces, of dimension three, in the second.

Thus for an invariant singular line $D$, any nonzero invariant
totally singular subspace in $D^\perp/D$ gives, directly or
by the flag argument, a case of Proposition~\ref{ternary}.
Complete reducibility follows by splitting off irreducible
submodules, whose radicals must be zero.
\end{proof}

\subsection*{Class sizes}
For linear involutions with square and multiplier both one,
the parameter $i$ will be the smaller multiplicity of the two
roots. The following lower bounds for $T$-class sizes will
suffice.
\[
\begin{array}{c|rrrr}
 i&1&2&3&4\\\hline
 &1080&189540&7960680&9552816
\end{array}
\]
Use the decomposition counts of Proposition~\ref{ternary}.
An eigenspace of dimension at least four supplies centralizing
reflections of both spinor norms, so there is no splitting.
Only $i=4$ allows interchange. For other semisimple lifts
allow two for splitting by the rotation argument in the proof
of Lemma~\ref{semiform15} (valid for $n\ge3$), and two for
interchange for involutions. If both square
and multiplier are $-1$, the bound is
$|\mathrm O_8^\epsilon(3)|/(4|\mathrm O_4^\epsilon(9)|)=9552816$.
Call the roots \emph{paired} when the multiplier is the
negative of the square. This requires plus type, from dual
bases or four perpendicular norm planes. For squares $I$
and $-I$ respectively the bounds are
\[
 \frac{|\mathrm O_8^+(3)|}{4|\GL_4(3)|}=408240,\qquad
 \frac{|\mathrm O_8^+(3)|}{4|\mathrm{GU}_4(3)|}=189540.
\]

For a prime at least five use $2750000000$. Take the unique
isometric lift of that prime order. Nontrivial Frobenius orbits
together with their inverses have degrees four, six or eight,
the degree-four case occurring only at the prime five.
The corresponding moving-space centralizers have orders at
most $10,28,82$ for a single orbit of multiplicity one,
and at most $|\mathrm{GU}_2(9)|=7200$ for a repeated orbit
of degree four. With no fixed space allow two for splitting.
Otherwise the centralizer has order at most $10\cdot1440$
and there is no splitting. Thus in both cases use
$|\mathrm O(V)|/14400>2750000000$.

For order three retain $N,r,d$ from Proposition~\ref{ternary}.
The rank of $x-I$ equals $r+d$. We have
\[
\begin{array}{c|rrrrr}
 (r,d)&(2,0)&(1,1)&(4,0)&(3,1)&(2,2)\\\hline
 |x^T|\ \text{at least}&59696&262080&262080&10483200&10483200
\end{array}
\]
For each isometry type of $U/R$ use the full orthogonal
orbit size in Proposition~\ref{ternary}. The orthogonal
group on a nondegenerate complement of $R$ in $U^\perp$
centralizes the element, since it fixes $U$ pointwise.
The dimension of this complement is $8-2r-d$. In dimension
at least two this gives the full orthogonal quotient and
in dimension one at least the determinant. Thus divide by
$1,1,4,2,4$, respectively, in the displayed order.

\subsection*{Counting on blocks}

On a nondegenerate block let $h$ bound the order of the induced
isometry subgroup. For $p=2,3$ let $P_p(z)$ be the generating
polynomial for the solutions of $x^p=1$ in that subgroup.
The exponent of $z$ is the multiplicity of the eigenvalue $-1$
when $p=2$, and half the rank of $x-I$ when $p=3$. Let $a,b$ bound the counts for each paired type
and for square and multiplier both $-1$, respectively.

For $k$ permuted blocks of dimension $d$, replace $P_p$ by
\[
 \sum_{pj\le k}\frac{k!}{(k-pj)!p^j j!}
       (h^{p-1} z^d)^j P_p^{k-pj}.
\]
On a $p$-cycle the first $p-1$ maps determine the last,
each with at most $h$ choices by the prescribed multiplier.
The cycle gives $d$ regular modules. For $a,b$ use the same
formula with $p=2$, $z=1$ and the corresponding fixed-block
count. For order use $k!h^k$, reducing $k!$ when possible.
Multiply bounds on invariant summands. These are upper bounds
even without perpendicularity.

Here are the initial bounds with coefficients in ascending order.
\[
\begin{array}{c|r|l|l|r|r}
 d&h&P_2&P_3&a&b\\\hline
 1&2&1,1&1&0&0\\
 2&8&1,4,1&1&2&4\\
 3&48&1,9,9,1&1,8&0&0\\
 4&1440&1,30,90,30,1&1,80&24&72
\end{array}
\]
Use the orthogonal orders, nondegenerate negative spaces and
the alternating forms of Proposition~\ref{ternary}.
For $a,b$ count the two paired types and the trace forms
as there (or see \texttt{tern35.py}). In odd dimension a
similarity is an isometry and a square root of $-I$ is impossible.
In dimensions five and seven an irreducible group permutes
lines by Lemma~\ref{oddframe} after rescaling. Its determinant
kernel is nontrivial by irreducibility. Thus use the line row
with order bounds $2^5\cdot20$ and $2^7\cdot42$, respectively.

\begin{lemma}\label{sixlast}
Let $B$ be a solvable group of similarities of a nondegenerate
orthogonal six-space over $\F_3$ preserving no nonzero totally
singular subspace. Its isometry subgroup has order at most
$11520$ and contains at most $128$ elements of order three.
Its involution counts by negative multiplicity
$1,\ldots,6$ are bounded by
\[
             34,\ 211,\ 420,\ 211,\ 34,\ 1.
\]
There are at most $212$ involutions of multiplier $-1$ in $B$.
\end{lemma}
\begin{proof}
Adjoin scalars. Irreducible summands are nondegenerate.
Multiplication over proper partitions of six gives the asserted
isometry bounds, with involution maxima at $4+2$, and at most
$48$ involutions of multiplier $-1$. For order three, evaluate
$P_3$ at one before taking the maximum. The largest value
is $81$, attained at $4+2$ and $3+3$.

In the irreducible imprimitive case take primitive blocks.
Their radicals are invariant under the block stabilizers,
so the blocks are nondegenerate or totally singular. On
nondegenerate blocks use the formula above. Six lines, even
singular ones, give signed permutations preserving pairs or
triples since solvable transitive groups of degree six are
imprimitive. The rows for
dimensions two and three agree with the signed permutation
polynomials, so the same bounds apply, using the middle
coefficient of $P_2$ for involutions of multiplier $-1$ on
singular lines. For pairs and triples respectively we get
\[
\begin{array}{c|l|l}
 h&P_2\text{ through degree three}&P_3(1)\\\hline
3072&1,12,75,184&129\\
4608&1,18,99,212&81
\end{array}
\]

Join totally singular blocks whenever they pair nontrivially.
Each edge gives a perfect pairing. This is immediate for
lines or two blocks. For at most four planes, rank-one
pairings at a block would give an invariant set of one,
two or three kernel lines among its four lines, contrary
to irreducibility or primitivity of the block stabilizer.

Given the multiplier and block permutation, one block map
determines the others along edges. In dimension six the graph
on two or three blocks is connected by transitivity.
For two three-spaces the primitive projection lies in
$\Gamma\mathrm L_1(27)$ of order $78$ by Lemma~\ref{orders56},
since $3\nmid 3^f-1$ forces $e=1$. For three planes use $|\GL_2(3)|=48$.
Hence at most $\max\{2\cdot78,4\cdot48\}=192$ lifts per
multiplier have square one. A reflection would fix all blocks
with its negative line in a singular block. For cube one
there are at most $78$ choices on two blocks. On three planes
there are at most nine in the block kernel by $\GL_2(3)$,
and $2\cdot48$ over three-cycles.

Finally suppose the group is primitive. Use $A,C,F,f,e$
of Lemma~\ref{orders56}. If $e=1$ then $f=6$. A generator
of the multiplication subgroup of isometries has its inverse
among its Frobenius conjugates, so this subgroup has order
at most $\max_{0\le i<6}(3^6-1,3^i+1)=28$. Each field
part and multiplier therefore allow at most $28$ maps.
Only the two field parts of order three can give elements
of order three. Otherwise $e=2$ and $f=1$ or $3$. In the latter
case $A$ would contain an element of order thirteen, whose
two identical irreducible constituents lack their dual.
For $f=1$ the order bound is $48$. In every primitive case
Lemma~\ref{lem:primitive-space} excludes reflections.
\end{proof}

\begin{proposition}\label{linelast}
In case \textup{(i)} of Corollary~\ref{lastthree},
$W(H)<0.553$.
\end{proposition}
\begin{proof}
Normalize each lift to fix a prescribed vector spanning $D$.
The line stabilizer has elementary abelian unipotent radical of order
$3^6$, parametrized by the middle part of the last column.
The diagonal blocks $1,y,\mu$ act on this column by
$\mu^{-1}y$, where $\mu$ is the multiplier. Thus coprime
conjugacy gives at most $3^{\rank(y-\mu I)}$ lifts of a
given prime order other than three over $y$.
For involutions of multiplier one combine middle negative
multiplicities $i$ and $8-i$ when distinct and possible.
For multiplier $-1$ the middle multiplicities are $3,3$.

For order three write the skew-adjoint operator of
Proposition~\ref{ternary} in a Witt decomposition as
\[
 N=\begin{pmatrix}0&-v^*&0\\0&M&v\\0&0&0\end{pmatrix},
 \qquad v^*(u)=(v,u).
\]
If $N$ has rank two and $M\ne0$, then $M$ already has
rank two by skew-adjointness. Hence $v\in\operatorname{im}M$,
giving at most nine choices. For $(r,d)=(4,0)$ we have
$N^2=0$, so $Mv=0$. Here $M\ne0$ since otherwise
$\rank N\le2$. Thus $\dim\ker M\le4$, giving at most
$81$ choices.

Using Lemma~\ref{sixlast} gives the following upper bounds
$a$ on counts and lower bounds $b$ on class sizes.
\[
\begin{array}{c|r|r}
 &a&b\\\hline
 1&3\cdot34&1080\\
 2&9\cdot211+729&189540\\
 3&27\cdot420+243\cdot34&7960680\\
 4&81\cdot211&9552816\\
 \text{paired}&27\cdot212&408240\\
 (2,0),(1,1)&729+9\cdot128&59696\\
 (4,0)&81\cdot128&262080\\
 (3,1),(2,2)&729\cdot128&10483200\\
 \text{prime at least five}&729\cdot11520&2750000000
\end{array}
\]
In the last row use the full isometry subgroup on the middle space.
The sum of $a^4/b^3$, with weights $1$, $1/2$ and $1/4$
for involutions, elements of order three and elements of
larger prime order respectively, is below $0.553$.
\end{proof}

\subsection*{The case without an invariant singular subspace}

\begin{lemma}\label{eightlast}
In case \textup{(ii)} of Corollary~\ref{lastthree}, $W(H)<0.551$.
\end{lemma}
\begin{proof}
Work with the full linear inverse image of $H$.
We use the following projective counts and class bounds.
Each row is a union of $T$-classes. Opposite lifts have the
same square and multiplier, and for odd prime order there
is a unique lift of that order.
\[
\begin{array}{l|r|r}
 &\text{count}&\text{class size at least}\\\hline
 \text{reflections}&64&1080\\
 \text{order three, rank two}&448&59696\\
 i=2,\ \text{paired},\ (4,0)&7680&189540\\
 \text{remaining orders two and three}&60000&7900000\\
 \text{prime at least five}&2100000&2750000000
\end{array}
\]
Writing $u,v$ for the numerical columns, the sum of
$u^4/v^3$ is below
$0.551$ with weights $1/2,1/4$ on the second and last rows
and one elsewhere.

\smallskip\noindent
\emph{Nondegenerate blocks.}
Use the block formula over all proper partitions for reducible
groups and on permuted blocks of size $1,2,4$ otherwise.
For eight lines use $3^7$ for the permutation order.
On a six-dimensional summand use Lemma~\ref{sixlast} with
$a=1080$ and $b=11520$. Indeed the paired type of square
$-I$ occurs only in minus type there and gives at most
$|\mathrm O_6^-(3)|/|\mathrm{GU}_3(3)|=1080$.
The resulting linear bounds are
\[
\begin{array}{l|l|r|r|r}
 P_2\text{ through degree four}&P_3&a&b&h\\\hline
 1,64,1204,7616,14630&1,448,17920&2160&46080&4147200
\end{array}
\]
For $(4,0)$ a three-cycle is impossible since $(x-I)^2=0$.
This also rules out nonidentity signed permutations of order
three. Thus only a six-space or two four-spaces
can contribute, giving
at most $128$ or $16^2$ choices. Indeed on a four-space there
are at most eight singular planes with two alternating forms
each. Divide $a,b,h$ and the middle coefficient of $P_2$ by
two on passing to projective counts. This proves the table
in this case (see \texttt{blocks44.py}).

\smallskip\noindent
\emph{Totally singular blocks.}
If the pairing graph in Lemma~\ref{sixlast} is disconnected,
its components give nondegenerate blocks. Otherwise propagation
bounds the projective order per multiplier by
$\max\{3^7,24\cdot48/2,P_4(3)\}=2304$.
A reflection cannot fix every block since its negative line
would be singular. It must interchange two lines. On eight
lines the projective isometry kernel is trivial, so there are
at most $28$ reflections and $112$ elements of order three
of rank two, since the latter induce a single three-cycle. On four planes
a three-cycle has rank four after subtraction of the identity, leaving at most
$48$ choices of rank two. On two four-spaces a rank-two
element of order three would induce a transvection on one
block by duality, contrary to Lemma~\ref{lem:primitive-space}.

\smallskip\noindent
\emph{Primitive groups.}
Lemma~\ref{lem:primitive-space} excludes the first two rows.
We bound all projective elements of prime order using the
notation and embedding in the proof of Lemma~\ref{orders56}.
For $e<8$ only two cosets of $C$ need be considered, since
the field quotient is cyclic of order dividing eight.
Thus $c_e(3^f-1)$ suffices after division by two. As $ef\mid8$,
this is at most $7680$ unless $e=4$, $f=2$.
In that case the projective image of $A$ is central in the
image of $C$ and cyclic of order dividing four. Each of its
cosets there contains at most two elements of prime order.
Indeed outside the identity coset the prime is the coset
order, and the corresponding power map on the cyclic group
has kernel of size at most two. Allowing four in each coset
outside $C$ gives $(2+4)c_4=6912$.

Finally let $e=8$. Then $f=1$, $C$ is the whole group and
$F$ is extraspecial of order $128$. The quotient $Y=C/F$
fixes no nonzero vector on $F/A$, since its span would lift
to a larger abelian normal subgroup. The multiplier on $F$
factors through $F/A$ and is $Y$-invariant,
so it is trivial by symplectic duality. The adjoint
on the matrix algebra acts on the basis of representatives
of $F/A$ by $x\mapsto x^{-1}=\pm x$. Its fixed space has
dimension $36$ by symmetry of the form. Thus squaring on
$F/A$ has $36$ zeros and gives plus type.

Hence $Y\le\mathrm O_6^+(2)\cong S_8$, using the even-weight
binary eight-tuples modulo constants with quadratic form
half the weight modulo two. Indeed this gives $35$ nonzero
singular vectors and a faithful action of the full order.
No proper nonempty union of orbits has even size, by its
characteristic vector. Transitivity would force a minimal
normal subgroup of $Y$ to be a $2$-group by solvability and
equal orbit lengths dividing eight. Its preimage would be a normal
$2$-group properly containing $F$. Thus the orbits have lengths $1+7$ or $3+5$, so
$Y$ lies in $\mathrm{AGL}_1(7)$ or $S_3\times\mathrm{AGL}_1(5)$.
Thus $|H|\le64\cdot120=7680$.
\end{proof}

\subsection*{Completion of the proof}

\begin{proposition}\label{finalternary}
Both groups $\mathrm P\Omega_8^\pm(3)$ satisfy $(*)$.
\end{proposition}
\begin{proof}
Conjugation by $\Aut(T)$ permutes whole $T$-classes and
preserves their sizes and element orders. Thus $W$ is unchanged
under the conjugations of Corollary~\ref{lastthree}.
Proposition~\ref{linelast} and Lemma~\ref{eightlast} therefore
give $W(H)<0.894$ for every solvable $H\le A_0$.

Order the $X_i=L/B_i$ by increasing size. Since $T$ is transitive
on each $X_i$, H\"older's inequality applied to $B_i\cap A_0$
for $i\le4$ gives a quadruple whose stabilizer $J$ in $L$ meets
$A_0$ trivially. Thus
\[
 |J|\le[\Aut(T):A_0]\le3,\qquad
 |X_5|^4\ge\prod_{i=1}^4|X_i|\ge|T|>1000^4.
\]
If $J=1$, every point of $X_5$ is a regular $J$-orbit. Otherwise
$J$ has prime order at most three. Let $x$ generate $J$.
The normal closure of $x$ in $L$ contains $T$, since $L$ is almost
simple. One can generate this normal closure with at most $48$
conjugates of $x$: at each step choose a conjugate outside the
subgroup already generated, at least doubling its order, and use
$|L|<2^{48}$. The supports of the chosen conjugates cover $X_5$
since the subgroup they generate contains the transitive group
$T$. All the supports have the same size, so $x$ moves at least
$21$ points, as $|X_5|>1000$. Each of these points has trivial
$J$-stabilizer, giving at least seven regular $J$-orbits.
In both cases distinct regular $J$-orbits extend the fixed
quadruple to distinct regular $L$-orbits on the product, since
any transporter between two such completions lies in $J$.
\end{proof}

\section*{Acknowledgment}
OpenAI's ChatGPT was used for mathematical exploration and editorial
assistance. The authors are responsible for the contents of the paper.

\end{document}